\documentclass[12pt,reqno,a4paper]{amsart}
\usepackage[shortlabels]{enumitem}
\usepackage{mathtools,amssymb,mathrsfs,booktabs}
\usepackage{etoolbox}
\usepackage{xcolor}
\definecolor{CitationBurgundy}{HTML}{800020}
\usepackage[unicode,colorlinks,linkcolor=blue,citecolor=CitationBurgundy,urlcolor=blue]{hyperref}
\usepackage{orcidlink,bookmark}
\usepackage{mathptmx}
\usepackage[protrusion=false]{microtype}
\usepackage[T1,OT1]{fontenc}
\allowdisplaybreaks
\DeclareMathVersion{proofheading}
\SetSymbolFont{letters}{proofheading}{OML}{cmm}{b}{it}
\newcommand{\proofheadingfont}{\bfseries\itshape\mathversion{proofheading}}
\NewCommandCopy{\amsproof}{\proof}
\renewcommand{\proof}[1][\proofname]{\amsproof[\proofheadingfont #1]}

\makeatletter
\newcommand{\proofstep}[2]{%
  \if@inlabel
    \leavevmode
  \else
    \par\indent
  \fi
  {\proofheadingfont Step~#1.\enspace #2.}\enspace\ignorespaces}
\makeatother
\DeclareRobustCommand{\sourcelink}[2]{\hyperlink{cite.#1}{#2}}
\newcommand{\R}{\mathbb R}
\newcommand{\OO}{\mathcal Q}
\newcommand{\dist}{\operatorname{dist}}
\theoremstyle{plain}
\numberwithin{equation}{section}
\newtheorem{theorem}{Theorem}[section]
\newtheorem{lemma}[theorem]{Lemma}
\newtheorem{proposition}[theorem]{Proposition}
\newtheorem{corollary}[theorem]{Corollary}
\theoremstyle{definition}
\newtheorem{definition}[theorem]{Definition}
\theoremstyle{remark}
\newtheorem{remark}[theorem]{Remark}

\newcounter{proofstep}
\AddToHook{env/proof/begin}{\setcounter{proofstep}{0}}
\newcommand{\stepinproof}[1]{%
  \stepcounter{proofstep}%
  \proofstep{\theproofstep}{#1}}
\newcommand{\srcnum}[2]{\sourcelink{#1}{#2}}
\DeclareRobustCommand{\gKdVname}{gKdV}
\DeclareRobustCommand{\authorid}[1]{\texorpdfstring{\textsuperscript{\orcidlink{#1}}}{}}
\hypersetup{pdfstartview={},bookmarksdepth=3,
  pdftitle={Dynamics at and below the ground-state mass for the focusing mass-critical gKdV equation},
  pdfauthor={Lei Zhang, Bin Liu, Xiuting Li},
  pdfsubject={Subthreshold scattering and classification at the ground-state mass for the focusing mass-critical gKdV equation}}

\begin{document}
\title[Dynamics of the focusing mass-critical \gKdVname\ equation]{Dynamics at and below
the ground-state mass
for the focusing mass-critical \gKdVname\ equation}
\author[Lei Zhang]{Lei Zhang\authorid{0000-0003-1514-3795}}
\author[Bin Liu]{Bin Liu\authorid{0000-0002-5852-7599}}
\author[Xiuting Li]{Xiuting Li\authorid{0009-0008-5074-0177}}
\address[Lei Zhang and Bin Liu]{School of Mathematics and Statistics,
  Hubei Key Laboratory of Engineering Modeling and Scientific Computing,
  Huazhong University of Science and Technology, Wuhan 430074, Hubei, P.R. China.}
\email{{\nolinkurl{lei_zhang@hust.edu.cn}}}
\email{{\nolinkurl{binliu@mail.hust.edu.cn}}}
\address[Xiuting Li]{College of Informatics,
  Huazhong Agricultural University, Wuhan, Hubei, P.R. China.}
\email{{\nolinkurl{xtingli@mail.hzau.edu.cn}}}
\date{\today}

\begin{abstract}
We study the dynamics of real-valued $L^2$ solutions to the
focusing mass-critical generalized Korteweg--de Vries equation
on the line
\[
 U_t+\partial_x(U_{xx}+U^5)=0.
\]
Below the mass of the ground state $Q$, we establish global
well-posedness and scattering in both time directions, with a
uniform $L_x^5L_t^{10}$ bound for $M(U_0)\le m$ whenever
$m<M(Q)$. At the ground-state mass, we show that, up to
symmetries, the solitary wave $Q(x-t)$ and the minimal-mass
blow-up solution $S$ are the only exceptions to two-sided
scattering. We further prove that $S$ scatters forward, which
in turn yields forward scattering in the exit regime, where
the mass may exceed $M(Q)$.
At the heart of the proof is a new nonlinear virial weight
that couples the cumulative distributions of mass and modified
energy, yielding a coercive virial inequality despite the
indefinite sign of the energy density. Below the threshold,
this inequality rules out nonzero solutions whose orbits are
precompact modulo translations and dilations throughout their
maximal lifespan, while at the threshold we combine it with
the algebraic left tail of $S$ to establish forward scattering
for $S$. To complete the classification at mass $M(Q)$, we
develop a one-sided regularity argument which, combined with
spatial difference quotient estimates, enables us to recover
$H^1$ regularity for solutions that scatter in exactly one time
direction.
\end{abstract}
\maketitle
\setcounter{tocdepth}{1}
\tableofcontents
\clearpage

\section{Introduction}

We study the Cauchy problem for the focusing mass-critical
generalized Korteweg--de Vries (gKdV) equation on the line,
\begin{equation}\label{intro:eq}
 U_t+\partial_x(U_{xx}+U^5)=0, \quad U(t_0)=U_0\in L^2(\R;\R).
\end{equation}
For real or complex $f\in L^2(\R)$ we write
$M(f)=\|f\|_2^2=\int_{\R}|f(x)|^2\,dx$. The real-valued flow
\eqref{intro:eq} preserves mass for $L^2$ data and energy for
$H^1$ data \cite{KPV,KKSV,MMR1}. These conservation laws read
\[
M(U(t))=\int_{\R}U(t,x)^2\,dx=M(U_0),
\]
\[
E(U(t))=\frac12\int_{\R}U_x(t,x)^2\,dx
-\frac16\int_{\R}U(t,x)^6\,dx=E(U_0).
\]
For every $\lambda>0$, the scaling symmetry of \eqref{intro:eq}
maps a solution $U$ to a solution $U_\lambda$ given by
\[
 U_\lambda(t,x)=\lambda^{\frac{1}{2}}U(\lambda^3t,\lambda x), \quad
 M(U_\lambda(t))=M(U(\lambda^3t)).
\]
Since this scaling preserves the $L^2$ norm while allowing
concentration on arbitrarily small spatial scales,
\eqref{intro:eq} is \emph{mass-critical}, with critical Sobolev
index $s_c=0$.

As in the classical Korteweg--de Vries equation for shallow
water waves \cite{KdV}, the balance between nonlinearity and
dispersion gives rise to solitary waves. Substituting
$U(t,x)=Q(x-t)$ into \eqref{intro:eq} and imposing decay at
infinity gives $Q''+Q^5=Q$, whose unique positive even $H^1$
solution is the ground state \cite[pp.~192--193]{KKSV}
\[
 Q(x)=\frac{3^{\frac14}}{\sqrt{\cosh(2x)}}, \quad
 M(Q)=\frac{\sqrt{3}\,\pi}{2}, \quad E(Q)=0.
\]
Scaling gives the solitary waves $Q_c(x-ct)$ with
$Q_c(x)=c^{\frac14}Q(\sqrt{c}\,x)$ and $M(Q_c)=M(Q)$ for $c>0$.
None of these waves scatters, since the Airy dispersive estimate
and a density argument give uniform decay of the local mass of
free solutions on intervals of fixed length as $|t|\to\infty$.

The failure of scattering for solitary waves raises the question
of whether the global existence and two-sided scattering proved
by Kenig~et~al.~\cite{KPV} for small $L^2$ data extend to all
data with $M(U_0)<M(Q)$. For $H^1$ data below this threshold,
the sharp Gagliardo--Nirenberg inequality \cite{Weinstein} and
the conservation laws yield a uniform $H^1$ bound and hence global
existence. This bound does not control how long a solution remains
concentrated, and for general $L^2$ data the energy need not
even be defined. At mass $M(Q)$, a second obstruction to two-sided scattering is
the minimal-mass blow-up solution $S$ constructed by
Martel~et~al.~\cite{MMR2}. Although $S$ concentrates as
$t\downarrow0$, it exists for all $t>0$, raising the question
of whether it scatters as $t\to+\infty$. More generally, one
may ask whether, up to the symmetries of \eqref{intro:eq},
$Q(x-t)$ and $S$ are the only exceptions to two-sided scattering
at the ground-state mass.

Our main results, summarized below, give affirmative answers
to all three questions.
\begin{enumerate}[label=\textup{(\arabic*)},leftmargin=2em,itemsep=2pt]
\item \emph{Rigidity and scattering below $M(Q)$.}
We construct a new nonlinear virial weight coupling the cumulative
distributions of mass and modified energy. The resulting identity
rules out nonzero maximal solutions of mass below $M(Q)$ whose
orbits are precompact in $L^2$ modulo translations and dilations,
proving Conjecture~\srcnum{DG}{2} of Dodson and Gavrus
\cite[p.~\srcnum{DG}{1768}]{DG}. By concentration compactness,
we deduce global well-posedness and two-sided scattering, as
asserted in their Conjecture~\srcnum{DG}{1}. Our
$L_x^5L_t^{10}$ bound, uniform for $M(U_0)\le m$ whenever
$m<M(Q)$, settles the focusing cases of
Conjecture~\srcnum{Tao}{1} of Tao~\cite{Tao} and
Conjecture~\srcnum{KKSV}{1.4} of Killip~et~al.~\cite{KKSV}.

\item \emph{Forward scattering of $S$ and the exit regime.}
We prove that $S$ scatters forward, as conjectured by
Martel~et~al.~\cite[p.~\srcnum{MMR2}{1859}]{MMR2}. Otherwise,
the virial estimate would force the left tail of $S$ to decay
faster than the sharp asymptotics of Combet and Martel~\cite{CM}
allow. By stability, this yields forward scattering in the
exit regime, where the mass may exceed $M(Q)$.

\item \emph{Classification at mass $M(Q)$.}
Using the forward scattering of $S$, we show that a maximal
$L^2$ solution $U$ of this mass is a solitary wave if it scatters
in neither time direction. If $U$ scatters in exactly one direction,
its concentration rate forces the opposite endpoint to be finite.
We then recover $H^1$ regularity and invoke the uniqueness theorem
of Martel~et~al.~\cite{MMR2} to identify $U$ with $S$ up to
symmetries.
\end{enumerate}

\subsection{Main results}

We write $\|f\|_p$ for the $L^p(\R)$ norm and
$(f,g)=\int_{\R} f(x)\overline{g(x)}\,dx$ for the $L^2$ pairing.
We use the unitary Fourier transform with kernel
$(2\pi)^{-\frac12}e^{-ix\xi}$. For nonnegative quantities,
$A\lesssim B$ means $A\le CB$, and $A\asymp B$ means that
both $A\lesssim B$ and $B\lesssim A$. We write $A\sim B$
when $\frac AB\to1$.

For a time interval $J$, we define the spacetime norm
\[
 \|U\|_{\mathcal S(J)}
 :=\|U\|_{L_x^5L_t^{10}(\R\times J)}
 =\left(\int_{\R}\left(\int_J |U(t,x)|^{10}\,dt\right)^{\frac{1}{2}}\,dx\right)^{\frac{1}{5}}.
\]
This norm is invariant under the scaling of \eqref{intro:eq},
$\|U_\lambda\|_{\mathcal S(\lambda^{-3}J)}=\|U\|_{\mathcal S(J)}$,
and governs both the local theory and scattering. We write
$\mathcal U(t)=e^{-t\partial_x^3}$ for the Airy group and equip
$\mathcal X(J)=\mathcal C_b(J;L^2(\R))\cap\mathcal S(J)$ with the sum norm.

\begin{definition}[Strong solution]\label{def:strong}
Let $I$ be an interval containing $t_0$. We call $U$ a
\emph{strong solution} of \eqref{intro:eq} on $I$ with initial
datum $U(t_0)=U_0$ if $U\in\mathcal X(J)$ for every compact
subinterval $J\subset I$ and
\[
 U(t)=\mathcal U(t-t_0)U_0
   -\int_{t_0}^t\mathcal U(t-s)\partial_x\big(U(s)^5\big)\,ds
   \quad(t\in I).
\]
\end{definition}

\begin{definition}[Singular ends and scattering]\label{def:ends}
Let $U$ be a strong solution with maximal lifespan $I=(T_-,T_+)$
and, for $t_0\in I$, set $I_-=(T_-,t_0]$ and $I_+=[t_0,T_+)$.
For either sign, we call the end $T_\pm$ \emph{singular} if
$\|U\|_{\mathcal S(I_\pm)}=\infty$.
When $T_\pm=\pm\infty$, we say that $U$ \emph{scatters} as
$t\to\pm\infty$ if there exists $U_\pm\in L^2(\R)$ such that
$\|U(t)-\mathcal U(t)U_\pm\|_2\to0$.
\end{definition}

Since $U\in\mathcal S(J)$ for every compact subinterval $J\subset I$,
singularity of either end is independent of $t_0$. By the
continuation and scattering criteria
\cite[Theorem~\srcnum{KKSV}{1.3}]{KKSV}, finiteness of
$\|U\|_{\mathcal S(I_+)}$ implies that $T_+=+\infty$ and that
$U$ scatters forward in $L^2$. Conversely, suppose that $U$
scatters forward to $W(t)=\mathcal U(t)U_+$. The Airy estimate
\eqref{red:linear} gives $W\in\mathcal S(\R)$, so for
$J_T=[T,\infty)$ we have
$\|W^5\|_{L_x^1L_t^2(J_T)}=\|W\|_{\mathcal S(J_T)}^5\to0$
as $T\to\infty$. Together with $\|U(T)-W(T)\|_2\to0$, this
allows us to apply long-time stability (Lemma~\ref{red:stab}
with $\widetilde u=W$, $G=W^5$ and $H=0$) to obtain
$\|U\|_{\mathcal S(J_T)}<\infty$ for all sufficiently large $T$
and hence $\|U\|_{\mathcal S(I_+)}<\infty$. Applying the same
argument to $U(-t,-x)$, we conclude that
\[
 \|U\|_{\mathcal S(I)}<\infty
 \quad\Longleftrightarrow\quad
 I=\R\ \text{and } U \text{ scatters in } L^2 \text{ as } t\to\pm\infty .
\]

\medskip
\noindent \textbf{(I) Rigidity and scattering below the threshold.}
By the preceding criterion, scattering below the threshold follows
from an a priori bound $\|U\|_{\mathcal S(I)}\le C_{\mathrm{sc}}(m)$ for all
maximal-lifespan solutions with $M(U)\le m<M(Q)$. Concentration
compactness reduces the proof of this bound to ruling out nonzero
solutions below $M(Q)$ with the following compactness property.

\begin{definition}[Almost periodicity modulo symmetries]\label{def:ap}
For $\lambda>0$ and $z\in\R$, let
\[
 T_{\lambda,z}f(y)=\lambda^{\frac12}f(z+\lambda y),\quad
 T_{\lambda,z}^{-1}f(x)=\lambda^{-\frac12}f\left(\frac{x-z}{\lambda}\right).
\]
A strong solution $U$ on $I$ is
\emph{almost periodic modulo symmetries},
or has a \emph{compact normalized orbit}, if there are functions
$\lambda:I\to(0,\infty)$ and $z:I\to\R$ such that
\[
 \big\{T_{\lambda(t),z(t)}U(t):t\in I\big\}
 \quad\text{is precompact in }L^2(\R).
\]
Here $z(t)$ is the center, $\lambda(t)$ the spatial scale and
$\lambda(t)^{-1}$ the frequency scale, as in
\cite[Definition~\srcnum{KKSV}{1.8} and
Remark~\srcnum{KKSV}{1.10}]{KKSV}.
\end{definition}

For the solitary wave $U(t,x)=Q(x-t)$, the choice $z(t)=t$ and
$\lambda(t)=1$ reduces the normalized orbit to $\{Q\}$.
Our first theorem shows that no nonzero solution of smaller mass
has this compactness property throughout its maximal lifespan.

\begin{theorem}[Rigidity below the ground-state mass]\label{intro:rigidity}
Let $U$ be a strong solution of \eqref{intro:eq} on its maximal
lifespan with $M(U)<M(Q)$. If $U$ is almost periodic modulo
symmetries, then $U=0$.
\end{theorem}

Theorem~\ref{intro:rigidity} dispenses with the continuity of
the scale and center assumed in the definition of almost periodicity
by Dodson and Gavrus \cite[Definition~\srcnum{DG}{1.1}]{DG}.
The argument requires
neither bounds on the scale nor proximity to a solitary wave.

To see how rigidity implies scattering, suppose that the spacetime
norm were unbounded among solutions with $M(U)\le m$ for some
$m<M(Q)$. The reduction of
Killip~et~al.~\cite[Theorem~\srcnum{KKSV}{1.11}]{KKSV}, together
with Dodson's scattering theorem for the focusing mass-critical
nonlinear Schr\"odinger equation \cite{DodsonNLS}, would yield
a nonzero solution of mass at most $m$ with a compact normalized
orbit, contradicting Theorem~\ref{intro:rigidity}. The uniform
bound thus obtained implies global existence and two-sided
scattering by the preceding criterion, while stability yields
continuous dependence on the initial data.

\begin{theorem}[Scattering below the ground-state mass]\label{intro:main}
Fix $0<m<M(Q)$. For every $U_0\in L^2(\R;\R)$ with $M(U_0)\le m$,
the Cauchy problem \eqref{intro:eq} has a unique global solution $U$
satisfying the uniform bound
\begin{equation}\label{intro:goal}
 \|U\|_{\mathcal S(\R)}\le C_{\mathrm{sc}}(m)<\infty .
\end{equation}
The solution map is continuous into $\mathcal X(\R)$, and there
are unique scattering states $U_\pm\in L^2(\R)$ such that
\[
 \lim_{t\to\pm\infty}\|U(t)-\mathcal U(t)U_\pm\|_2=0 .
\]
\end{theorem}

Tao \cite[p.~\srcnum{Tao}{2}]{Tao} proposed a spacetime bound
depending only on the mass for Schwartz solutions on compact
time intervals. As in the formulation of
Killip~et~al.~\cite[p.~\srcnum{KKSV}{194}, (\srcnum{KKSV}{9})]{KKSV},
estimate~\eqref{intro:goal} holds on the whole time axis for
arbitrary $L^2$ data below the threshold.

The solitary wave $Q(x-t)$ shows that the mass restriction in
Theorem~\ref{intro:main} is sharp. Indeed, its forward spacetime
norm is infinite because $\int_0^\infty Q(x-t)^{10}\,dt$ is
bounded away from zero for $x\ge0$. Moreover, as $\rho\uparrow1$,
continuous dependence gives convergence of the solutions with
initial data $\rho Q$ to $Q(x-t)$ in $\mathcal S(J)$ on every
compact interval $J$. It follows that $C_{\mathrm{sc}}(m)\to\infty$ as
$m\uparrow M(Q)$.

\medskip
\noindent \textbf{(II)  Forward scattering of $S$ and the exit regime.}
Martel~et~al.~\cite[Theorem~\srcnum{MMR2}{1.3}]{MMR2} proved that,
up to symmetries, $S\in \mathcal C((0,\infty);H^1(\R))$ is the unique $H^1$
solution of mass $M(Q)$ that blows up in finite time. In the
normalization of Combet and Martel \cite{CM},
\[
 M(S)=M(Q), \quad
 \lim_{t\downarrow0}t\|\partial_x S(t)\|_2=\|Q'\|_2 .
\]
While this asymptotic formula describes concentration at $t=0$,
the next theorem determines the behavior of $S$ as $t\to+\infty$.

\begin{theorem}[Forward scattering at minimal mass]\label{intro:threshold}
For every $t_0>0$, the solution $S$ satisfies
\begin{equation}\label{intro:thresholdnorm}
 \|S\|_{\mathcal S([t_0,\infty))}<\infty .
\end{equation}
Consequently, there is a unique $S_+\in L^2(\R)$ such that
\begin{equation}\label{intro:scatterS}
 \lim_{t\to+\infty}\|S(t)-\mathcal U(t)S_+\|_2=0 .
\end{equation}
\end{theorem}

The forward behavior of $S$ also governs solutions that leave a
small neighborhood of the solitary wave family. For the initial
data specified below, Martel~et~al.%
~\cite[Theorem~\srcnum{MMR2}{1.4}]{MMR2} showed that at the first
exit from a fixed tube around this family, the solution is close
in $L^2$, up to symmetries, to $S(\sigma_*)$ for some $\sigma_*>0$
depending only on the tube.

\begin{definition}[Exit regime \cite{MMR2}]\label{def:exit}
Fix
$0<\alpha_0\ll\alpha^*\ll1$ and let $U$ be a solution with initial data
\[
 U(0)=Q+\varepsilon_0, \quad
 \|\varepsilon_0\|_{H^1}<\alpha_0, \quad
 \int_0^\infty x^{10}\varepsilon_0(x)^2\,dx<1 .
\]
We say that $U$ is in the \emph{Exit} regime if, at some positive
time $t$ in its lifespan,
\[
 \inf_{\lambda>0,\,z\in\R}
 \left\|U(t)-T_{\lambda,z}^{-1}Q\right\|_2
 \ge \alpha^* .
\]
\end{definition}

Since $S$ scatters forward by Theorem~\ref{intro:threshold},
stability transfers this property to solutions whose exit profiles
are sufficiently close to $S(\sigma_*)$, as in
\cite[Corollary~\srcnum{MMR2}{1.5}]{MMR2}. The argument applies
to any sufficiently small exit radius $\alpha^*$.

\begin{corollary}[Scattering in the exit regime]\label{intro:exit}
Fix $\alpha^*>0$ sufficiently small and choose $\alpha_0>0$
sufficiently small depending on $\alpha^*$. If a maximal solution $U$
lies in the \emph{Exit} regime of Definition~\ref{def:exit},
then $U$ exists for all $t\ge0$ and there is a unique
$U_+\in L^2(\R)$ such that
$\|U(t)-\mathcal U(t)U_+\|_2\to0$ as $t\to+\infty$.
\end{corollary}

\medskip
\noindent \textbf{(III) Classification at the threshold.}
Corollary~\ref{intro:exit} allows the mass to exceed $M(Q)$
at the expense of assuming proximity to $Q$ and decay on the
right. At mass $M(Q)$ we can dispense with both assumptions.
By Theorem~\ref{intro:threshold}, $S$ has exactly one singular
end, whereas $Q(x-t)$ has two. Our final theorem shows that,
up to symmetries, these are the only exceptions to two-sided
scattering at the threshold.

\begin{theorem}[Classification at the ground-state mass]\label{th:classification}
Let $U$ be a strong solution of \eqref{intro:eq} on its maximal
lifespan with $M(U)=M(Q)$. Up to space and time translations,
scaling, change of sign and simultaneous reversal of space and time,
exactly one of the following holds.
\begin{enumerate}[label=\textup{(\roman*)},leftmargin=2.3em,itemsep=2pt]
\item $U$ is global, $\|U\|_{\mathcal S(\R)}<\infty$, and $U$
scatters in both time directions.
\item $U(t,x)=Q(x-t)$ for all $t\in\R$.
\item $U$ coincides with $S$ on $(0,\infty)$, blows up at $t=0$
and scatters as $t\to+\infty$.
\end{enumerate}
\end{theorem}

In particular, every global solution of mass $M(Q)$ other than a
solitary wave scatters in both time directions. If a solution of
this mass has exactly one singular end, then that end is finite
and the solution belongs to $H^1$ throughout its lifespan, even
though the theorem assumes only $L^2$ data. In the proof we write
\[
 \OO=\left\{\pm T_{\lambda,z}^{-1}Q
             :\lambda>0,\ z\in\R\right\}
\]
for the set of solitary wave profiles.

\subsection{Main ideas of the proofs}\label{intro:ideas}

Almost periodicity localizes the mass but gives no direct
control of derivatives. We explain how the motion of the
solution yields the regularity needed for a nonlinear virial
argument, and how the same estimates enter the analysis at
the ground-state mass.

\subsubsection{Rigidity below the threshold}\label{intro:ideas-below}
Our first task is to justify the virial argument at the
regularity of the local $L^2$ theory \cite{KPV,KPV00}, without
assuming additional regularity \cite{Farah,FLP,MSWX} or spatial
decay \cite{HN,Segata}. Suppose $U$ has a compact normalized
orbit. For $h>0$ sufficiently small, Lemma~\ref{lem:local-motion}
bounds both the absolute displacement of the center and the
spacetime integral of $|U|^6$ over a step of length $h\lambda(t)^3$
by $C\lambda(t)$. A lower bound for the
displacement in terms of this integral allows us to recover a
derivative on a half-line. The difficulty is to control the
accumulated errors from steps on which the center advances too
little to the right.

We call the initial times of these steps exceptional and
denote their set by $E$. Below the threshold we may regard
every time as exceptional, since it suffices to produce one
regular solution of the same mass. For a compact interval $J$ in an exhaustion of the lifespan,
we consider
\[
 \max_{t\in E\cap J}
 \frac{\dist(t,\partial J)}{\lambda(t)^3}
 \quad(E\cap J\ne\varnothing).
\]
If these maxima stay bounded, the total error on $[p,q]$
is $O((q-p)^{\frac13})$ apart from the last partial step.
If they are unbounded, rescaling at maximizing times bounds the
width from below at exceptional times on expanding intervals.
The corresponding sum is then at most linear in the elapsed
time. In either case we obtain the required displacement
estimate in both time directions, on the original orbit or
on a limiting orbit (Lemma~\ref{lem:time-selection}).

To recover regularity from this displacement estimate, we
separate Airy frequencies according to their velocity $-3\xi^2$
relative to a moving boundary. Using Duhamel's formula from
opposite ends of each time interval, we turn small exterior
mass into a small $L_x^5L_t^{10}$ norm on a cone farther to the
left. To reach the center at time $t_0$, we use the smallness of
the full spacetime norm on a short initial interval. A boundary
starting to the right of the center and moving sufficiently fast
to the left enters the exterior cone before this interval ends
and stays there. The high-frequency estimate then gives $H^1$
regularity on $x<z(t_0)+1$. Reversing space and time together
gives the same conclusion on $x>z(t_0)-1$, so the two estimates
cover the line (Corollary~\ref{cor:cone-reg}). Energy coercivity
then gives a global $H^1$ bound, and a second application of
the same estimates yields a smooth orbit of the original mass,
precompact modulo translations (Proposition~\ref{red:compact}).
For related arguments, see
\cite{Friederich,LM} for gKdV and \cite{KTV,YZL,Zhang} for
nonlinear Schr\"odinger equations.

Even for smooth solutions, the focusing sign presents a further
difficulty. The energy density changes sign, and the velocities
of the centers of mass and energy need not satisfy the ordering
used in the defocusing case \cite{Tao,KS,Steinerberger,DodsonKdV}.
To replace the energy density by a nonnegative one, consider a
smooth solution with $M(U)\le M(Q)$ and $E(U)>0$. We set
$u=c_*U$ with $c_*=(\frac43)^{\frac14}$ and dilate so that
$M(u)=\mathcal E(u)=\ell\le\pi$, where
$\mathcal E(u)=\int_{\R}(4u_\xi^2-u^6)\,d\xi$. Writing $\xi$ for
the spatial variable and setting $\delta=\frac{\pi-\ell}{2}$, we define
\[
 \pi x(t,\xi)=\delta+\int_{-\infty}^{\xi}u(t,\zeta)^2\,d\zeta,\quad
 \pi a(t,\xi)=\delta+\int_{-\infty}^{\xi}Z(t,\zeta)^2\,d\zeta,
\]
where $Z=2u_\xi-u^3\cot(\pi x)$ for $0<x<1$ and $Z=0$ at
$x=0,1$. In the mass coordinate of Benguria and
Loss \cite{BL}, completing the square as in \cite{RS} gives
\[
 4u_\xi^2-u^6=Z^2+\partial_\xi\bigl(u^4\cot(\pi x)\bigr),
 \quad \int_{\R}Z^2\,d\xi=\int_{\R}u^2\,d\xi .
\]
Thus $x$ and $a$ represent the cumulative mass and modified
energy, and when the first moments are finite, the integral of
$a-x$ compares their centers. To retain this comparison without
assuming finite moments, we seek a weight $H$ that agrees with
$a-x$ to first order along the diagonal and tends to zero as
$x\to0,1$ uniformly in $a$. A weight of the form $W(x)(a-x)$
cannot meet both requirements, since the first forces $W\equiv1$.

Near $x=0$, the model weight $H_0=2(\sqrt{ax}-x)$ reduces the
leading part of the virial density to a single square
(Lemma~\ref{chart:flatpos}). On the hyperplane where this square
vanishes, the higher-order terms must therefore supply the
coercivity. To treat both ends simultaneously, we replace
$\frac{a}{x}$ by $r^{-2}$, where
\[
 r=\bigl(1+\pi(a-x)\cot(\pi x)\bigr)^{-\frac12}
\]
is invariant under $(x,a)\mapsto(1-x,1-a)$. Adding a cubic
correction gives the weight in \eqref{chart:weights},
\[
 H(x,a)=\frac{2r(a-x)}{1+r}
       +\frac{\pi^2(a-x)^3(3-r)}{6}\left(\frac{r}{1+r}\right)^6 .
\]
The correction preserves both $H_a(x,x)=1$ and the uniform bound
$|H(x,a)|\lesssim\sqrt{\min\{x,1-x\}}$ (Lemma~\ref{endpoint:flux}).
For related multipliers based on cumulative mass, see \cite{LY,Yang}.

To control the term $-12\cot(\pi x)uZ^3$ of indefinite sign in
the equation for $4\pi a_t$, we choose the cubic correction
together with the flux $\Phi$. Lemma~\ref{dir:identity} and
Proposition~\ref{chart:bound} then yield the local virial identity
and the accompanying lower bound
\[
 4\pi\partial_t H(x,a)=\mathcal B+\partial_\xi\Phi,\quad
 \mathcal B\gtrsim_I Z^6+u^2(a-x)^2
 \quad\text{for }x\in I\Subset(0,1).
\]
When $\ell<\pi$, the mass coordinate $x$ stays in
$\bigl[\frac{\delta}{\pi},1-\frac{\delta}{\pi}\bigr]$, while
compactness modulo translations keeps a fixed fraction of
$\int_{\R}Z(t,\xi)^2\,d\xi$ in an interval of bounded length
about the center. Since the center is Lipschitz, we may choose
$V>0$ so that for all sufficiently large $T$,
\[
 \int_0^T\!\int_{-2VT}^{2VT}\mathcal B(t,\xi)\,d\xi\,dt\gtrsim T .
\]
The boundary terms on the same rectangle are $o(T)$, giving
the contradiction needed for rigidity
(Proposition~\ref{dir:rigidity}).

\subsubsection{Forward scattering at minimal mass}\label{intro:ideas-threshold}
If $S$ failed to scatter forward, it would have two singular ends
and hence a compact normalized orbit by Theorem~\ref{intro:main}
and Lemma~\ref{end:compact}. The concentration compactness argument
\cite{KM,KKSV,Shao} reaches the threshold because a real
oscillatory profile of mass $m_j$ gives rise to a standard
focusing Schr\"odinger envelope of mass
$\sqrt{\frac56}\,m_j\le\sqrt{\frac56}\,M(Q)<M(Q)$
(Remark~\ref{rem:osc-mass} and Lemma~\ref{pack:lemma}).

Since $E(S)>0$, we may rescale $S$ as above to obtain $u$ with
$M(u)=\mathcal E(u)=\pi$. Although the energy no longer controls
the gradient at this mass, we still have
$\mathcal E(T_{\lambda(t),z(t)}u(t))=\pi\lambda(t)^2$.
By compactness and the sharp Gagliardo--Nirenberg inequality,
every $L^2$ limit of these profiles as $\lambda(t)\to0$
belongs to $c_*\OO$. We choose the center $Y$ by averaging
interior mass quantiles and call a time $t$ exceptional if
\[
 Y(t+h\lambda(t)^3)-Y(t)\le\nu\lambda(t)
\]
for fixed small $h,\nu>0$. Since solitary waves advance at a
positive speed, the width is bounded below at exceptional
times. The sum of the widths over the corresponding full steps
is therefore controlled by the elapsed time. Inserting this
bound into \eqref{eq:step-drift} gives
\[
 Y(q)-Y(p)\ge c\int_p^q\!\int_{\R}|u(t,\xi)|^6\,d\xi\,dt
      -C\big(\lambda(q)+q-p\big)\quad(p<q).
\]
The estimates on moving half-lines then yield uniform exterior
regularity and an upper bound on $\lambda$
(Lemma~\ref{endpoint:motion}).
Here the weights involve the singular factor
$\cot(\pi x)$. The exterior estimates control the flux near
$x=0,1$, and a cutoff in the mass coordinate allows us to pass
to the limit in the local identity (Lemma~\ref{endpoint:flux}).

At the threshold the lower bound on $\mathcal B$ degenerates
at the ends of the mass interval. We therefore restrict
attention to the interval of uniformly bounded length
containing the middle half of the mass. If this interval carries
little modified energy, then $a$ varies too little to track $x$,
so the integral of $u^2(a-x)^2$ is bounded below. Otherwise,
H\"older's inequality gives a lower bound for the integral of
$Z^6$. In either case, Lemma~\ref{endpoint:bulk} yields
\[
 J_t=\bigl\{\xi:\tfrac{1}{4}\le x(t,\xi)\le\tfrac{3}{4}\bigr\},\quad
 \int_{J_t}\mathcal B(t,\xi)\,d\xi
 \gtrsim\min\{1,|J_t|^{-2}\}\gtrsim1 .
\]

On any sufficiently long interval of length $T$ over which
the net displacement of $Y$ is at most $4T$, the displacement
bound applied to each subinterval confines $Y$ to a region of
length $O(T)$. The boundary terms are then $o(T)$.
The preceding lower bound thus forces $Y(t+s)-Y(t)\ge4s-C$ for
$s\ge0$. This rightward motion allows us to integrate the local
mass law on a widening strip behind $Y$
(Proposition~\ref{endpoint:decay}). The resulting estimate and
the asymptotics of Combet and Martel \cite{CM} at a fixed small
time $\tau>0$ are incompatible as $R\to\infty$, since
\[
 \sup_{t>0}\int_{-\infty}^{Y(t)-R}u(t,\xi)^2\,d\xi=o(R^{-2}),\quad
 \int_{-\infty}^{Y(\tau)-R}u(\tau,\xi)^2\,d\xi\sim cR^{-2},\quad c>0 .
\]
This contradiction proves forward scattering of $S$. For other
uses of algebraic tails, see \cite{MMR3,MP,CMmulti}.

\subsubsection{Classification at the threshold}\label{intro:ideas-classification}
At mass $M(Q)$, the limiting solution obtained at a singular end
has two singular ends and a compact normalized orbit
(Lemmas~\ref{lem:critical} and~\ref{end:compact}). If this
solution belongs to $H^1$, it must be global, since uniqueness
of minimal-mass blow-up \cite{MMR2} and forward scattering of $S$
exclude a finite end. If its energy were positive, we could
iterate the tail estimate in both time directions to bound
the boundary terms uniformly, contradicting the linear growth
of the virial integral. The energy must therefore vanish, which
forces the solution to be a solitary wave.

For a general compact normalized orbit at mass $M(Q)$, we
apply Lemma~\ref{lem:time-selection} with the exceptional set
just defined by the motion of $Y$. By continuity of the flow
and of the center, no limit of the normalized profiles at
exceptional times can be a solitary wave. A regular limiting
profile furnished by the lemma would therefore contradict
Proposition~\ref{prop:H}. This yields $H^1$ regularity on
the original orbit and hence rigidity
(Proposition~\ref{prop:L}). In particular, every solution of
mass $M(Q)$ approaches the solitary wave family in $L^2$ at
each singular end (Corollary~\ref{cor:approach}).

It remains to treat solutions with a single singular end,
which we may take to be the backward end. After fixing the sign,
we write $T_{\lambda,z}U(t)=Q+\varepsilon(s)$ with
$dt=\lambda^3\,ds$. Convergence of the normalized profiles
to $Q$ rules out exceptional steps near this end. The half-line
estimates then give regularity ahead of the wave. By exploiting
the one-sided decay of the Airy kernel in the Duhamel formula,
we obtain exponential decay up to the logarithmic distance
at which we cut off $\varepsilon$. We can thus use the
exponential weight of Pego and Weinstein \cite{PW} to isolate
the contribution of the neutral mode $P$ of
Martel~et~al.~\cite{MMR1}. Mass conservation fixes the sign of
its coefficient $b$, and Proposition~\ref{prop:mod} gives
\[
 b=\frac{(\varepsilon,Q)}{(P,Q)}
   =-\frac{\|\varepsilon\|_2^2}{2(P,Q)}<0,\quad
 b_s=-2b^2+O(|b|^{\frac{11}{4}}),\quad
 \lambda(s)\asymp |s|^{-\frac{1}{2}}\quad(s\to-\infty).
\]
The integrability of $\lambda^3$ at $-\infty$ gives a finite
blow-up time. To recover finite energy, we subtract the
contribution of $bP$ in physical variables, thereby canceling
the leading modulation terms. Although $P$ has a nonzero limit
at $-\infty$, its derivative decays exponentially. For each
fixed nonzero increment, the spatial difference quotient of
the corrected perturbation thus has zero $L^2$ trace at the
singular time. The spatial derivative of the resulting error
belongs to $L_t^1L_x^2$, while the perturbation is small in
the critical spacetime norm. Together these estimates give
a bound uniform in the increment and hence $H^1$ regularity.
The uniqueness theorem of
Martel~et~al.~\cite{MMR2} then identifies $U$ with $S$ up to
symmetries.

\subsection{Organization}\label{intro:organization}

Sections~\ref{red:section} and~\ref{dir:section} provide the
compactness reduction and the coercive virial inequality used in
Section~\ref{end:section} to prove rigidity and scattering below
$M(Q)$. In Section~\ref{endpoint:section} we prove that $S$
scatters forward and deduce scattering in the exit regime.
Sections~\ref{sec:threshold-rigidity} and~\ref{sec:approach}
complete the classification at mass $M(Q)$.
Appendix~\ref{app:compactness} proves compactness of critical
sequences, and Appendix~\ref{cert:section} verifies the positivity
of the bordered minors.

\section{Reduction to a smooth orbit at bounded scale}\label{red:section}

The virial argument for Theorem~\ref{intro:rigidity} requires
more regularity than almost periodicity in $L^2$ provides.
With $c_*=\bigl(\frac{4}{3}\bigr)^{\frac14}$, the change of
amplitude $u=c_*U$ transforms \eqref{intro:eq} into
\begin{equation}\label{red:eq}
 u_t+\partial_x\big(u_{xx}+\tfrac34u^5\big)=0 .
\end{equation}
This change preserves the maximal lifespan and gives
$M(u)=c_*^2M(U)$, so that $M(c_*Q)=\pi$. For $U\in H^1(\R)$,
the corresponding energy is
\[
 \mathcal E(u):=4\|u_x\|_2^2-\|u\|_6^6=8c_*^2E(U).
\]
Since multiplication by $c_*$ commutes with translations and
dilations, $U$ is almost periodic modulo symmetries on an
interval $J$ if and only if
\begin{equation}\label{red:profile}
 T_{\lambda(t),z(t)}u(t)\in\mathcal K\quad(t\in J),
\end{equation}
for some $\lambda:J\to(0,\infty)$, $z:J\to\R$ and some compact
set $\mathcal K\subset L^2(\R)$.

The main result of this section is the following reduction,
which allows us to replace $u$ by a smooth global solution of
the same mass whose orbit is precompact in every $H^k$ modulo
translations alone.

\begin{proposition}[Reduction to a smooth compact orbit]\label{red:compact}
Let $u$ be a maximal-lifespan solution of \eqref{red:eq} with
$M(u)=\ell\in(0,\pi)$ and a compact normalized orbit. Then there
exist a global solution $v$ of the same equation with $M(v)=\ell$
and a Lipschitz function $z_v:\R\to\R$ such that
\[
 \{v(t,z_v(t)+\cdot):t\in\R\}
 \quad\text{is precompact in }H^k(\R)\quad\text{for every }k\ge0 .
\]
\end{proposition}

Building on the rescaling argument of Dodson~\cite{DodsonKdV},
we select a time $t_0$ from which we can control the displacement
of the center in both time directions, passing to a rescaled
limit if necessary. Combining the resulting estimates on moving
half-lines then gives $v(t_0)\in H^1(\R)$. Since $\ell<\pi$,
conservation and coercivity of the energy yield a uniform $H^1$
bound, allowing us to apply the half-line estimates at arbitrary
times and obtain uniform bounds in every $H^k$.

\subsection{Local theory and preliminary estimates}

For a time interval $J$, set $\mathcal Y(J)=L_x^1L_t^2(J)$.
If $f$ solves $(\partial_t+\partial_x^3)f=\partial_xG+H$ on $J$,
then for any $t_0\in J$ we have
\begin{equation}\label{red:linear}
 \|f\|_{\mathcal X(J)}
 +\|\partial_x f\|_{L^\infty_x L^2_t(J)}
 +\||\partial_x|^{\frac16}f\|_{L^6_{t,x}(J)}
 \lesssim \|f(t_0)\|_2+\|G\|_{\mathcal Y(J)}
 +\|H\|_{L_t^1L_x^2(J)}
\end{equation}
with a constant independent of $J$ and $t_0$. For $H=0$ this
follows from Kato's smoothing estimate \cite{Kato} and the
Airy estimates of Kenig~et~al.~\cite{KPV91,KPV}
(see \cite[Lemma~\srcnum{KKSV}{2.1}]{KKSV}). The homogeneous
estimate and Minkowski's inequality give the last term, and
the Duhamel integral extends by density to the indicated
source spaces.

Together with H\"older's inequality
\begin{equation}\label{red:prod}
 \left\|\prod_{i=1}^5 v_i\right\|_{\mathcal Y(J)}
 \le \prod_{i=1}^5\|v_i\|_{\mathcal S(J)} ,
\end{equation}
estimate~\eqref{red:linear} yields local well-posedness in
$L^2$ by contraction on intervals where the free evolution is
small in $\mathcal S$. A finite covering argument gives a common
existence interval for data in any compact subset of $L^2$,
while iteration yields continuous dependence in $\mathcal X$
on compact subintervals of the lifespan. We also use the
continuation criterion recalled after Definition~\ref{def:ends}.

Let $(J_i)_{i=1}^m$ be a partition of $J$ into subintervals,
where $m$ is a positive integer or $\infty$. Minkowski's
integral inequality in $\ell^2$ and the triangle inequality give
\[
 \left(\sum_{i=1}^m\|G\|_{\mathcal Y(J_i)}^2\right)^{\frac12}
 \le \|G\|_{\mathcal Y(J)}
 \le \sum_{i=1}^m\|G\|_{\mathcal Y(J_i)} .
\]
Taking $G=|f|^5$ and using
$\||f|^5\|_{\mathcal Y(J)}=\|f\|_{\mathcal S(J)}^5$, we obtain
\begin{equation}\label{red:subdivision}
 \left(\sum_{i=1}^m\|f\|_{\mathcal S(J_i)}^{10}\right)^{\frac12}
 \le \|f\|_{\mathcal S(J)}^5
 \le \sum_{i=1}^m\|f\|_{\mathcal S(J_i)}^5 .
\end{equation}
Both left-hand inequalities hold whenever the $J_i\subset J$
have disjoint interiors, even if they do not cover $J$.

In the analysis of moving half-lines in Subsection~\ref{sec:cone},
the transition region of a frequency cutoff shrinks as the two
boundary speeds approach one another. The following lemma uses
the subdivision bounds above to show that the projected Airy
estimates remain uniform in this limit.

\begin{lemma}[Uniform projected Airy estimates]\label{lem:projected}
Let $P$ have Fourier symbol $\sigma\in\mathcal C_c^\infty(\R)$
with $0\le\sigma\le1$, and let $P_\sharp=P$ or $1-P$. For any
compact interval $J=[p,q]$, $s_0\in\{p,q\}$, $f\in L^2(\R)$
and $G\in\mathcal Y(J)$,
\begin{equation}\label{eq:projected}
 \begin{aligned}
  \|P_\sharp\mathcal U(s-s_0)f\|_{\mathcal X(J)}
  &\le C\|f\|_2,\\
  \left\|P_\sharp\int_{s_0}^s\mathcal U(s-r)\partial_xG(r)\,dr
  \right\|_{\mathcal X(J)}
  &\le C\|G\|_{\mathcal Y(J)},
 \end{aligned}
\end{equation}
where $C$ is independent of $\sigma$, $J$ and $s_0$.
\end{lemma}

\begin{proof}
Since $P_\sharp$ commutes with the Airy group and is a contraction
on $L^2$, \eqref{red:linear} gives the first estimate and the
$\mathcal C(J;L^2)$ bound for the projected integral $u$.
For fixed $P_\sharp$, the best constant $A$ in
$\|u\|_{\mathcal S(J)}\le A\|G\|_{\mathcal Y(J)}$ over all $J$
and both endpoints is finite by \eqref{red:linear} and the
integrability of the kernel of $P$.

To bound $A$ uniformly, split $J$ at $s_*$ into adjacent
intervals $J_1,J_2$ with $s_0\in J_1$ and equal $\mathcal Y$
norms of $G$. Such a point exists by continuity, and the subdivision
bound for $\mathcal Y$ gives $\|G\|_{\mathcal Y(J_i)}\le
2^{-\frac12}\|G\|_{\mathcal Y(J)}$ for $i=1,2$.
On $J_2$ we write
\[
 u(s)=\mathcal U(s-s_*)u(s_*)+
 P_\sharp\int_{s_*}^s\mathcal U(s-r)\partial_xG(r)\,dr .
\]
The free evolution has $\mathcal S(J_2)$ norm at most
$C\|u(s_*)\|_2\lesssim\|G\|_{\mathcal Y(J)}$.
Applying \eqref{red:subdivision} to the two integrals based
at $s_0$ and $s_*$ on $J_1$ and $J_2$, respectively, gives
\[
 \|u\|_{\mathcal S(J)}
 \le A\left(\sum_{i=1}^2\|G\|_{\mathcal Y(J_i)}^5\right)^{\frac15}
      +C\|G\|_{\mathcal Y(J)}
 \le\bigl(2^{-\frac3{10}}A+C\bigr)\|G\|_{\mathcal Y(J)} .
\]
Hence $A\le 2^{-\frac3{10}}A+C$, proving the uniform bound.
\end{proof}

The first inequality in \eqref{red:subdivision} controls the
number of iterations of the local perturbation argument, yielding
stability constants that depend only on the spacetime bound for
the approximate solution.

\begin{lemma}[Stability]\label{red:stab}
Fix $\kappa\in\bigl\{-1,1,\frac{3}{4}\bigr\}$. On an interval $J$,
let $\widetilde u\in \mathcal C(J;L_x^2)$ satisfy, in the Duhamel sense,
\[
 (\partial_t+\partial_x^3)\widetilde u+
 \kappa\partial_x(\widetilde u^5)=\partial_x G+H,
  \quad \|\widetilde u\|_{\mathcal S(J)}\le B .
\]
There are constants $\eta(B)>0$ and $C_{\mathrm{st}}(B)<\infty$ such that if
$p\in J$ and
\[
 \gamma=\|f-\widetilde u(p)\|_2+
 \|G\|_{\mathcal Y(J)}+\|H\|_{L_t^1L_x^2(J)}\le\eta(B),
\]
then the exact solution $u$ with $u(p)=f$ exists throughout $J$ and
$\|u-\widetilde u\|_{\mathcal X(J)}\le C_{\mathrm{st}}(B)\gamma$.
\end{lemma}

\begin{proof}
We first estimate the difference $h=u-\widetilde u$ on a compact
interval $J'$, taking either endpoint $p'$ as the initial time.
Suppose that $\|\widetilde u\|_{\mathcal S(J')}\le\epsilon$ and set
\[
 \gamma'=\|(u-\widetilde u)(p')\|_2+\|G\|_{\mathcal Y(J')}
              +\|H\|_{L_t^1L_x^2(J')}.
\]
Since the nonlinear term in the equation for $h$ is the spatial
derivative of $-\kappa((\widetilde u+h)^5-\widetilde u^5)$,
the image of zero under the Duhamel map has $\mathcal X(J')$
norm at most $C\gamma'$. Factoring the difference of two fifth
powers and using \eqref{red:linear} and \eqref{red:prod}, we
bound the Lipschitz constant of the map by
$C(\epsilon^4+\rho^4)$ on the ball of radius $\rho$ in
$\mathcal X(J')$. Choosing first $\epsilon$ and then $\gamma'$
sufficiently small makes this constant at most $\frac12$ for
$\rho=2C\gamma'$, so the map is a contraction of the ball into
itself.

Now fix a compact subinterval containing $p$ and subdivide it
in both directions from $p$, starting a new interval whenever
the $\mathcal S$ norm of $\widetilde u$ reaches $\epsilon$.
By \eqref{red:subdivision} this produces at most
$1+\bigl(\frac{B}{\epsilon}\bigr)^{10}$ intervals in each
direction. The bound at the end of each interval gives
$\gamma'_{\rm next}\le2C\gamma'+\gamma$ on the next one.
Since the initial $\gamma'$ is at most $\gamma$, all the
errors are $O_B(\gamma)$ and hence small enough for the
contraction argument provided $\eta(B)$ is sufficiently small.
The second bound in \eqref{red:subdivision} combines the local
estimates with a constant independent of the compact subinterval,
so the result on $J$ follows by exhaustion and uniqueness.
\end{proof}

In the compactness argument below, we initially control the
gradient of the limiting solution at only one time. The next
lemma shows that below the threshold this suffices to obtain a
global solution with a uniform gradient bound.

\begin{lemma}[Persistence of regularity and energy coercivity]\label{red:persistence}
Every maximal-lifespan solution $u$ of \eqref{red:eq} on $I$
conserves mass. If $u(p)\in H^k(\R)$ for some $p\in I$ and some
integer $k\ge1$, then $u\in\mathcal C(I;H^k)$, the energy
$\mathcal E(u)$ is conserved, and the solution depends continuously
on the data in $H^k$ on compact subintervals of $I$.
If in addition $M(u)<\pi$, then $I=\R$ and
$\sup_{t\in\R}\|u(t)\|_{H^1}<\infty$.
\end{lemma}

\begin{proof}
Fix $p\in I$ and a compact interval $J\subset I$ containing $p$.
As in the proof of Lemma~\ref{red:stab}, subdivide $J$ in both
directions from $p$ into finitely many intervals $K$ on which
$\|u\|_{\mathcal S(K)}$ is small. By \eqref{red:linear} and
\eqref{red:prod}, the nonlinear part of the Duhamel map is a
continuous polynomial on $\mathcal X(K)$ whose derivative at $u$
has operator norm at most $C\|u\|_{\mathcal S(K)}^4<1$. The
implicit function theorem applied to the integral equation
therefore gives smooth dependence on the data at either endpoint
of $K$. Since endpoint evaluation is bounded from $\mathcal X(K)$
to $L^2$, iteration yields a smooth solution map $f\mapsto u_f$
from an $L^2$ neighborhood of $u(p)$ into $\mathcal X(J)$,
where $u_f(p)=f$.

If $f$ also belongs to $H^k$, then $h\mapsto\tau_h f=f(\cdot+h)$
is a $\mathcal C^k$ curve in $L^2$ with $j$th derivative
$\partial_x^j f$ at $h=0$ for $1\le j\le k$. Since uniqueness
gives $u_{\tau_h f}=\tau_h u_f$ for small $h$, differentiation
in the sense of distributions yields
\[
 \partial_x^j u_f
 =\left.\frac{d^j}{dh^j}u_{\tau_h f}\right|_{h=0}
 \in\mathcal X(J),\quad 0\le j\le k .
\]
By the chain rule, each derivative on the right depends
continuously on $f$ in $H^k$, proving both persistence and
continuous dependence in $\mathcal C(J;H^k)$. Integration by
parts for smooth solutions on $J$ and approximation of the data
in $L^2$ and $H^1$ yield conservation of mass and energy,
respectively.

By Weinstein's sharp Gagliardo--Nirenberg inequality
\cite{Weinstein}, every $f\in H^1(\R)$ of mass $\ell$ satisfies
\begin{equation}\label{red:coercive}
 \mathcal E(f)\ge 4\left(1-\frac{\ell^2}{\pi^2}\right)\|f_x\|_2^2 .
\end{equation}
Thus, if $u(p)\in H^1$ and $M(u)<\pi$, the conservation laws give
$B:=\sup_{t\in I}\|u(t)\|_{H^1}<\infty$. Taking $G=0$ and
$H=-\frac34\partial_x(u^5)$ in \eqref{red:linear} and using
$H^1(\R)\hookrightarrow L^\infty(\R)$, we obtain
\[
 \|u\|_{\mathcal S(J)}
 \lesssim \|u(p)\|_2+\|\partial_x(u^5)\|_{L_t^1L_x^2(J)}
 \lesssim \|u(p)\|_2+|J|B^5 .
\]
If either endpoint of $I$ were finite, this estimate would give
a finite $\mathcal S$ norm up to that endpoint by monotone
convergence. The continuation criterion thus gives $I=\R$.
\end{proof}

\subsection{Local constancy and displacement estimates}\label{sec:local-motion}

To recover regularity on a half-line, we shall need a lower
bound for the displacement of the center in terms of
\[
 \mathcal J_w(p,q)=\int_p^q\!\int_{\R}|w(t,x)|^6\,dx\,dt
 \quad(p\le q).
\]
On a step of length $h\lambda(p)^3$ with $h$ small, this
integral is $O(\lambda(p))$. Hence the displacement controls
it whenever the center advances by a fixed fraction of the width.

\begin{lemma}[Local constancy and displacement estimates]\label{lem:local-motion}
Let $w$ solve $w_t+(w_{xx}+\kappa w^5)_x=0$,
$\kappa\in\{1,\frac34\}$, on its maximal lifespan $I$ with
positive mass and a compact normalized orbit. There exist locally
Lipschitz parameters $\lambda,z$ as in Definition~\ref{def:ap}
and $\delta>0$ with the following properties.
\begin{enumerate}[label=\textup{(\roman*)},leftmargin=2.3em,itemsep=2pt]
\item For each $p\in I$, the interval
$J_p=[p-\delta\lambda(p)^3,p+\delta\lambda(p)^3]$ lies in $I$ and
\begin{equation}\label{red:constancy}
 \lambda(t)\asymp\lambda(p),\quad
 |z(t)-z(p)|\lesssim\lambda(p)\quad(t\in J_p).
\end{equation}
Moreover,
\begin{equation}\label{eq:local}
 |(\lambda^3)'|\lesssim1,\quad |z'|\lesssim\lambda^{-2},\quad
 \mathcal J_w(r,s)\lesssim\lambda(p),
\end{equation}
with the first two bounds valid a.e. on $I$ and the third for $[r,s]\subset J_p$.

\item Let $Y:I\to\R$ satisfy $|Y-z|\le B\lambda$. Suppose that
for some $\nu>0$, $0<h\le\delta$ and a relatively closed set
$E\subset I$,
\[
 Y(t+h\lambda(t)^3)-Y(t)\ge\nu\lambda(t)\quad(t\in I\setminus E).
\]
Starting at $t_0=p$, partition $[p,q]\Subset I$ into full steps
$t_{i+1}=t_i+h\lambda(t_i)^3\le q$ and a possible final partial
step. We call a step exceptional if $t_i\in E$. If there are
$m\ge0$ full steps, then
\begin{equation}\label{eq:step-drift}
 Y(q)-Y(p)\ge c\mathcal J_w(p,q)
 -C\biggl(\lambda(q)+\sum_{\substack{0\le i<m\\t_i\in E}}\lambda(t_i)\biggr),
\end{equation}
where $c,C>0$ depend only on $\nu,B$ and the compact set of
normalized profiles.
\end{enumerate}
\end{lemma}

\begin{proof}
Let $I_0\subseteq I$ be an interval on which the profiles
$f_t=T_{\lambda(t),z(t)}w(t)$ have compact closure $\mathcal K$
in $L^2$. By the local theory on $\mathcal K$, the rescaled
solutions
\[
 v_p(\tau)=T_{\lambda(p),z(p)}w(p+\lambda(p)^3\tau),\quad p\in I_0,
\]
form a precompact set in $\mathcal X([-\delta,\delta])$ for
some $\delta>0$ independent of $p$. Thus $J_p\subset I$,
and for $t=p+\lambda(p)^3\tau\in J_p\cap I_0$ we have
\[
 v_p(\tau)=T_{\rho,y}^{-1}f_t,
 \quad \rho=\frac{\lambda(t)}{\lambda(p)},\quad
 y=\frac{z(t)-z(p)}{\lambda(p)} .
\]
If $(\rho,y)$ escaped every compact subset of $(0,\infty)\times\R$,
the right-hand side would converge weakly to zero. Indeed, for
bounded, compactly supported profiles and test functions the
pairing is $O(\min\{\rho^{\frac12},\rho^{-\frac12}\})$ and
vanishes for large $|y|$ when $\rho\asymp1$. The claim follows
by density, unitarity and compactness of $\mathcal K$. Since
the values $v_p(\tau)$ form a precompact set of fixed positive
mass, this properness argument gives \eqref{red:constancy} on
$J_p\cap I_0$.

The uniform $\mathcal S$ bound for $v_p$, scaling and
\eqref{red:linear} with $G=-\kappa w^5$ give
\begin{equation}\label{red:local}
 \|w\|_{\mathcal X(J_p)}
 +\|\partial_x w\|_{L_x^\infty L_t^2(J_p)}\lesssim1 .
\end{equation}
For any compact interval $J$ and $f\in\mathcal X(J)$ with
$\partial_x f\in L_x^\infty L_t^2(J)$, the function
$F(x)=\|f(\cdot,x)\|_{L_t^2(J)}$ lies in $L^2(\R)$. By the
fundamental theorem of calculus in $L_t^2(J)$, $F$ has a Lipschitz
representative with $\|F'\|_\infty\le\|\partial_x f\|_{L_x^\infty L_t^2(J)}$.
It therefore vanishes at infinity, and integration of $(F^3)'$ gives
\[
 \|F\|_\infty^3\le 3\|F\|_2^2\|F'\|_\infty
 \le 3|J|\|f\|_{L_t^\infty L_x^2(J)}^2
          \|\partial_x f\|_{L_x^\infty L_t^2(J)} .
\]
H\"older's inequality in time now yields
\begin{equation}\label{red:sixth-power}
 \|f\|_{L^6_{t,x}(J)}^6
 \le \|f\|_{\mathcal S(J)}^5\|F\|_\infty
 \lesssim |J|^{\frac13}\|f\|_{\mathcal S(J)}^5
 \|f\|_{L_t^\infty L_x^2(J)}^{\frac23}
 \|\partial_x f\|_{L_x^\infty L_t^2(J)}^{\frac13}.
\end{equation}
Combining this with \eqref{red:local}, we obtain
$\mathcal J_w(r,s)\lesssim |J_p|^{\frac13}\lesssim\lambda(p)$
whenever $[r,s]\subset J_p$.

Taking $I_0=I$, we partition $I$ in both directions from a fixed
time by steps of length $\delta\lambda(p)^3$ from the current
point $p$. By \eqref{red:constancy}, $\lambda$ is bounded away
from zero on compact subintervals, so the partition points can
accumulate only at the endpoints. The increments of $\lambda^3$
and $z$ are $O(\lambda(p)^3)$ and $O(\lambda(p))$, respectively,
so linear interpolation gives the derivative bounds in
\eqref{eq:local}. The new width is comparable to the original
one and the centers differ by $O(\lambda(p))$ on each step.
Hence the new profiles remain precompact and the local estimates
still hold, possibly with a smaller $\delta$.

For \textup{(ii)}, \eqref{eq:local} gives
$\mathcal J_w(t_i,t_{i+1})\le A\lambda(t_i)$ uniformly in $i,h$.
With $c=\frac{\nu}{A}$, every full step satisfies
\[
 Y(t_{i+1})-Y(t_i)\ge c\mathcal J_w(t_i,t_{i+1})
                      -C\lambda(t_i)\mathbf1_E(t_i).
\]
For $t_i\notin E$ this follows from the assumed advance of $Y$,
while on an exceptional step \eqref{red:constancy} and
$|Y-z|\le B\lambda$ give
$|Y(t_{i+1})-Y(t_i)|\lesssim_B\lambda(t_i)$.
On the final partial step, \eqref{red:constancy} and \eqref{eq:local}
likewise give
\[
 |Y(q)-Y(t_m)|+\mathcal J_w(t_m,q)
 \lesssim_B\lambda(t_m)\lesssim_B\lambda(q).
\]
Since $\inf_{[p,q]}\lambda>0$, the partition is finite and
summation gives \eqref{eq:step-drift}.
\end{proof}

For the half-line estimates in Subsection~\ref{sec:cone}, it
suffices that the error in \eqref{eq:step-drift} grow at most
linearly in $q-p$. In Subsection~\ref{sec:select} we use time
selection to control the sum over exceptional steps, passing
to a rescaled limit when necessary.

\subsection{Exterior estimates on moving half-lines}\label{sec:cone}

Our aim is to recover $H^k$ regularity at the initial time on
any prescribed left half-line (Corollary~\ref{cor:cone-reg}).
Throughout this subsection $w$ is a strong solution of
$w_s+(w_{xx}+\kappa w^5)_x=0$, $\kappa\in\{1,\frac34\}$, on
$I=[0,S_*)$, $0<S_*\le\infty$, with $\|w(s)\|_2\le M_0$.
We assume no Sobolev regularity beyond $L^2$. Simultaneous
reversal of space and time gives the corresponding estimates
on right half-lines from the backward evolution.

For an affine boundary $l$, the part of the nonlinear source
to its right enters our estimates through the quantity
\[
 \mathcal P(l)=\int_I\!\int_{l(r)}^\infty
 \frac{|w(r,y)|^5}{(1+r)^4(1+y-l(r))^4}\,dy\,dr .
\]
Given control of this quantity, we first convert small mass
to the left of a moving boundary into a small $\mathcal S$ norm
on a narrower cone. We then use the direction of propagation of
high Airy frequencies to recover derivatives at $s=0$.
Lemma~\ref{lem:cone-source} supplies the required bound on
$\mathcal P(l)$ from the displacement of the center.

\begin{lemma}[Smallness on exterior cones]\label{red:exterior}
Fix $0<a_0<a_1$ and $C_0>0$. For $D\ge1$ put $F(s)=D+s$.
For $a_0\le b\le a_1$ set
\[
 l_b(s)=-bF(s),\quad
 H_b(s)=\|\mathbf1_{x<l_b(s)}w(s)\|_2,\quad
 X_b(J)=\|\mathbf1_{x<l_b(s)}w\|_{\mathcal S(J)}.
\]
Assume $\sup_{a_0\le b\le a_1}\mathcal P(l_b)\le C_0$.
For every $\epsilon>0$ there exist $\eta>0$ and $D_*\ge1$,
depending only on $\epsilon,M_0,a_0,a_1,C_0$, such that
\[
 \sup_I H_{a_0}\le\eta,\quad D\ge D_*
 \quad\Longrightarrow\quad X_{a_1}(I)\le\epsilon .
\]
\end{lemma}

\begin{proof}
Let $J=[p,q]\subset I$ be compact and $a_0\le b<a\le a_1$.
With $\gamma=\frac{a-b}{a}$ and $d\mu(s)=(1+s)^{-20}\,ds$,
we claim that
\begin{equation}\label{eq:cone-mixed}
 X_a(J)\le C\big(H_b(p)+H_b(q)+X_b(J)^5\big)
       + C\gamma^{-26}D^{-1}\mu(J)^{\frac1{10}},
\end{equation}
where $C$ depends only on $M_0,a_0,a_1,C_0$. Only the last
term deteriorates as $b\uparrow a$.

The two endpoint terms arise from the Airy group velocity
$-3\xi^2$. A ray starting to the right of $l_b$ cannot reach
the left of $l_a$ in forward time if $3\xi^2<a$ or in backward
time if $3\xi^2>b$. We therefore propagate low frequencies
forward from $p$ and high frequencies backward from $q$.
Rescaling a fixed smooth transition, choose $\sigma$ decreasing
from one to zero as $3\xi^2$ runs from $b+\frac{a-b}{3}$ to
$a-\frac{a-b}{3}$. With $P=\sigma(-i\partial_x)$, Duhamel's
formula gives
\[
 \begin{aligned}
 w(s)={}&P\mathcal U(s-p)w(p)+(1-P)\mathcal U(s-q)w(q)\\
 &-\kappa P\int_p^s\mathcal U(s-r)\partial_x(w^5)(r)\,dr
  +\kappa(1-P)\int_s^q\mathcal U(s-r)\partial_x(w^5)(r)\,dr .
 \end{aligned}
\]
Split the endpoint data and $w^5$ at the corresponding values
of $l_b$ before differentiating the source. On the left,
the data have $L^2$ norms $H_b(p)$ and $H_b(q)$, while the
source has $\mathcal Y(J)$ norm $X_b(J)^5$. Lemma~\ref{lem:projected}
gives the first term in \eqref{eq:cone-mixed} uniformly in the
transition width.

To estimate the contributions from the right of $l_b$, write
$x=-aF(s)-d$ and $y=-bF(r)+v$ with $d,v\ge0$.
For $\phi=(x-y)\xi+(s-r)\xi^3$ we have
\[
 -\partial_\xi\phi=d+v+
 \begin{cases}
 (a-b)F(r)+(a-3\xi^2)(s-r),& r\le s,\\
 (a-b)F(s)+(3\xi^2-b)(r-s),& r\ge s .
 \end{cases}
\]
In the first case $a-3\xi^2\ge\frac{a-b}{3}$ on the support
of $\sigma$, while in the second $3\xi^2-b\gtrsim
\gamma\langle\xi\rangle^2$ on the support of $1-\sigma$, where
$\langle\xi\rangle=(1+\xi^2)^{\frac12}$. Thus, writing
$B=d+v+2D+s+r$, we obtain in both cases
\begin{equation}\label{red:phase}
 -\partial_\xi\phi\gtrsim\gamma A,\quad
 A=B+\langle\xi\rangle^2|s-r|.
\end{equation}

Fix $\chi\in\mathcal C_c^\infty(\R)$ with $0\le\chi\le1$,
equal to one on $[-1,1]$ and supported in $[-2,2]$.
For the kernel with $i=0,1$ spatial derivatives, insert an upper
cutoff at $L\ge1$. Up to a constant of modulus one, the amplitude is
$m_i(\xi)=\xi^i\chi(\frac{\xi}{L})\sigma_\sharp(\xi)$,
where $\sigma_\sharp=\sigma$ for forward propagation and
$\sigma_\sharp=1-\sigma$ for backward propagation.
On the support of $m_i$ we have, uniformly in $L$,
\[
 |\partial_\xi^j m_i|\lesssim_j\gamma^{-j}\langle\xi\rangle^{i-j},
 \quad
 \left|\partial_\xi^j\Bigl(\frac1{\partial_\xi\phi}\Bigr)\right|
 \lesssim_j\gamma^{-1-j} A^{-1}\langle\xi\rangle^{-j}.
\]
Indeed, the transition of $\sigma$ lies in a bounded frequency
range, and $|\partial_\xi^{j+1}\phi|\lesssim_j
A\langle\xi\rangle^{-j}$ for $j\ge1$. Each integration by
parts introduces one factor of $(\partial_\xi\phi)^{-1}$
and one derivative. Thus after $n$ integrations the integrand
is bounded by
$C_n\gamma^{-2n}A^{-n}\langle\xi\rangle^{i-n}$.
Taking $n=13$ and integrating in $\xi$ bounds the kernel by
\[
 C\gamma^{-26}B^{-13}
 \lesssim\gamma^{-26}D^{-1}
 (1+s)^{-2}(1+|x|)^{-2}(1+r)^{-4}(1+v)^{-4},
\]
since $|x|=aF(s)+d$. For fixed $L$ the kernel formulas follow
by density from $\mathcal Y(J)\subset L^1(J\times\R)$. Strong
convergence of the cutoff on $L^2$ and $\mathcal Y(J)$ allows
us to let $L\to\infty$ in $\mathcal X(J)$ by \eqref{eq:projected}.

The last two weights give a bound of $CM_0$ for the data by
Cauchy--Schwarz and $\mathcal P(l_b)$ for the source. Taking
the $\mathcal S(J)$ norm of $(1+s)^{-2}(1+|x|)^{-2}$ gives
the factor $\mu(J)^{\frac1{10}}$ in \eqref{eq:cone-mixed}.

To offset the loss as $b\uparrow a$, we bisect in $\mu$-measure
while widening the cone. Decreasing $\epsilon$ if necessary,
assume $2C\epsilon^5<\frac\epsilon2$. Choose $\eta$ so that
$2C\eta\le\frac\epsilon4$ and suppose $\sup_I H_{a_0}\le\eta$.
If $X_{a_1}(J_0)\ge\epsilon$
on a compact $J_0\subset I$, we construct nested intervals
$J_j\subset J_0$ satisfying
\[
 \mu(J_j)=2^{-j}\mu(J_0),\quad X_{\beta_j}(J_j)\ge\epsilon,
 \quad \beta_j=a_0+\frac{a_1-a_0}{j+1}.
\]
Given $J_j$, apply \eqref{eq:cone-mixed} with $a=\beta_j$
and $b=\beta_{j+1}$. Since $\gamma^{-1}\lesssim(j+1)^2$ and
$\mu(I)\le1$, the last term is bounded by
$CD^{-1}(j+1)^{52}2^{-\frac j{10}}$, hence by $\frac\epsilon4$
uniformly in $j$ for $D\ge D_*$ sufficiently large. The endpoint
terms contribute at most $2C\eta\le\frac\epsilon4$, so
\[
 X_b(J_j)^5\ge\frac{\epsilon}{2C}>2\epsilon^5.
\]
Bisecting $J_j$ in $\mu$-measure and using \eqref{red:subdivision},
we find a half $J_{j+1}$ on which $X_b(J_{j+1})\ge\epsilon$.

Since the density of $\mu$ is bounded away from zero on $J_0$,
we have $|J_j|\to0$. Absolute continuity then gives
$\|w\|_{\mathcal S(J_j)}\to0$, a contradiction. The assertion
follows by exhaustion of $I$.
\end{proof}

We next use the small critical norm to recover derivatives at
$s=0$. For frequencies with $3\xi^2$ larger than the boundary
speed, we estimate the solution by evolving backward from a
later time. The weak limit below removes the free evolution.
It is essential that the smallness threshold be independent of
the speed, since a small initial width will require a fast
boundary.

\begin{lemma}[High frequencies on a moving half-line]\label{lem:cone-hf}
Assume that
\begin{equation}\label{eq:cone-weak}
 \mathcal U(-q)w(q)\rightharpoonup0\quad\hbox{in }L^2
 \quad(q\uparrow S_*).
\end{equation}
Let $R\in\R$, $H,J_1\ge\frac{1}{8}$ and $W\ge 2J_1+1$. For $0\le d\le2$ set
\[
 L_d(s)=R+dH-(W-dJ_1)s, \quad
 \Gamma_d=\{(s,x)\mid s\in I,\ x<L_d(s)\}.
\]
Assume $P_*=\sup_{0\le d\le2}\mathcal P(L_d)<\infty$.
For each integer $k\ge0$ there are constants $\epsilon_k>0$ and
$C_k>0$, depending only on $k$, $M_0$ and the fixed cutoff, such that
\[
 \|\mathbf1_{\Gamma_2}w\|_{\mathcal S(I)}\le\epsilon_k
 \quad\Longrightarrow\quad
 \|w(0)\|_{H^k(x<R-\frac18)}
 \le C_k(1+W+P_*)^{C_k}.
\]
In particular, neither constant depends on $R,H,J_1,W,P_*$ or $S_*$.
\end{lemma}

\begin{proof}
With $\chi$ as in the proof of Lemma~\ref{red:exterior}, let
$P_{\le N}$ be the Fourier multiplier with symbol $\chi(\frac{\xi}{N})$
and set $P_{>N}=1-P_{\le N}$. For $\epsilon=\epsilon_k\le1$ we assume
$\|\mathbf1_{\Gamma_2}w\|_{\mathcal S(I)}\le\epsilon$ and set
\[
 B_N(d)=\|\mathbf1_{\Gamma_d}P_{>N}w\|_{\mathcal X(I)}
 \quad(0\le d\le1).
\]
The gap between $\Gamma_1$ and $\Gamma_2$ allows us to
control the low frequencies on $\Gamma_1$.
The uniform $L^1$ bound on the kernel of $P_{\le N}$ gives
$\|P_{\le N}(\mathbf1_{\Gamma_2}w)\|_{\mathcal S(I)}\lesssim\epsilon$.
For $0\le d\le1$ and $x=L_d(s)-z$ with $z\ge0$, the distance
to the complement of $\Gamma_2$ at time $s$ is
$(2-d)(H+J_1s)+z\ge\frac{1+s+z}{8}$. By Cauchy--Schwarz
and kernel decay, the contribution from this complement is
at most $C_j N^{-j}(1+s+z)^{-4}$ for every $j\ge1$ and $N\ge1$.

To take the mixed norm in fixed coordinates, use
$|x-L_d(0)|\le Ws+z$ to write
\[
 (1+s+z)^{-4}\le (1+s)^{-2}
 \left(1+\frac{|x-L_d(0)|}{1+W}\right)^{-2}.
\]
The right-hand side has $\mathcal X(I)$ norm
$O((1+W)^{\frac12})$ uniformly in the intercept. Taking $j=1$
and using the mass bound for $P_{>N}w$, we obtain
$B_N(d)\lesssim(1+W)^{\frac12}$ for $N\ge1$ and, for a
sufficiently large fixed $C_*$,
\[
 \|\mathbf1_{\Gamma_1}P_{\le\frac{N}{16}}w\|_{\mathcal S(I)}
 \lesssim\epsilon
 \quad\text{if}\quad N\ge N_*=C_*\epsilon^{-1}\sqrt{1+W}.
\]
We take $C_*$ large enough that $N_*\ge\max(16,\sqrt{2W})$.

We use this smallness to obtain a recurrence for $B_N$ on
nested cones. For $0\le d<d'\le1$ put $g=d'-d$. We claim
that for $N\ge N_*$ and every integer $m\ge1$,
\begin{equation}\label{eq:cone-rec}
 B_N(d)\le C\epsilon^4 B_{\frac{N}{16}}(d')
   +C_m(1+W)^{\frac12}(1+P_*)g^{-m-12}N^{-m}.
\end{equation}
To prove this, apply $P_{>N}$ to Duhamel's formula backward from
$q<S_*$. Before restricting in space, we may replace $w^5$ by
$G=w^5-(P_{\le\frac{N}{16}}w)^5$, since the subtracted term
has Fourier support in $[-\frac{5N}{8},\frac{5N}{8}]$, where
$P_{>N}$ vanishes, and its derivative lies in
$\mathcal C([0,q];L^2)$ by Bernstein's inequality.
On $\Gamma_{d'}\subset\Gamma_1$, both $w$ and
$P_{\le\frac{N}{16}}w$ have $\mathcal S(I)$ norm $O(\epsilon)$.
Factoring the difference of fifth powers and applying
\eqref{red:prod}, we obtain
\[
 \|\mathbf1_{\Gamma_{d'}}G\|_{\mathcal Y(I)}
 \lesssim\epsilon^4
 \|\mathbf1_{\Gamma_{d'}}P_{>\frac{N}{16}}w\|_{\mathcal S(I)}
 \le C\epsilon^4 B_{\frac{N}{16}}(d').
\]
Lemma~\ref{lem:projected} with $s_0=q$ gives the first term
in \eqref{eq:cone-rec}.

For the remaining source write $x=L_d(s)-z$, $y=L_{d'}(r)+v$
with $r\ge s$ and $z,v\ge0$. On the support of $P_{>N}$ we have
$|\xi|\ge N\ge\sqrt{2W}$, so the phase in \eqref{red:phase} satisfies
\[
 \begin{aligned}
 -\partial_\xi\phi
 &=z+v+g(H+J_1s)+(3\xi^2-W+d'J_1)(r-s)\\
 &\gtrsim z+v+g(1+s)+\xi^2(r-s)=:A .
 \end{aligned}
\]
Here $A\ge g(1+r+z+v)$, and the symbol of $P_{>N}$ has derivatives
of order $j$ bounded by $C_j|\xi|^{-j}$. As in the proof of
Lemma~\ref{red:exterior}, we insert an upper frequency cutoff
and integrate by parts $n=m+12$ times, now with $\gamma=1$.
This bounds the differentiated kernel by
\[
 C_n\int_{|\xi|\ge N}|\xi|^{1-n}A^{-n}\,d\xi
 \lesssim_n \frac{g^{-n}N^{2-n}}
 {(1+s+z)^4(1+r)^4(1+v)^4}.
\]
The integral of $|G|$ against the last two weights is at most
$P_*+CN^{\frac32}$, since $|w|^5$ contributes
$\mathcal P(L_{d'})$ and
$\|P_{\le\frac{N}{16}}w(r)\|_5^5\lesssim N^{\frac32}$ by
Bernstein's inequality. With $n=m+12$, the factor $N^{2-n}$
absorbs this loss, and the bound for $(1+s+z)^{-4}$ in fixed
coordinates gives the second term in \eqref{eq:cone-rec}.
For fixed $q<S_*$ we have $G\in\mathcal Y([0,q])$, so
\eqref{eq:projected} allows us to remove the upper cutoff
on $[0,q]$.

The free evolution drops out in the weak limit as
$q\uparrow S_*$. Indeed, for $0<T<q$ the map
\[
 f\longmapsto\mathbf1_{\Gamma_d}P_{>N}\mathcal U(\cdot)f
\]
is bounded from $L^2$ to $\mathcal X([0,T])$ by \eqref{eq:projected},
since the moving half-line projections are strongly continuous
on $L^2$. Applying this map to $\mathcal U(-q)w(q)$, we see
from \eqref{eq:cone-weak} that the free term converges weakly
to zero in $\mathcal X([0,T])$. The estimates for the Duhamel
term are uniform in $q$, so weak lower semicontinuity followed
by exhaustion as $T\uparrow S_*$ gives \eqref{eq:cone-rec}.

To iterate \eqref{eq:cone-rec}, we set $m=k+2$ and compensate
for the loss $g^{-m-12}$ by introducing the weighted supremum
\[
 D_N=N^m\sup_{0\le d<1}(1-d)^{m+12}B_N(d).
\]
The uniform bound $B_N(d)\lesssim(1+W)^{\frac12}$ ensures
that $D_N$ is finite for each $N\ge1$. Choosing
$d'=\frac{1+d}{2}$ gives $g=1-d'=\frac{1-d}{2}$, so
\eqref{eq:cone-rec} yields
\[
 D_N\le 2^{m+12}16^m C\epsilon^4 D_{\frac{N}{16}}
          +C_m(1+W)^{\frac12}(1+P_*)\quad(N\ge N_*).
\]
Choose $\epsilon_k$ so that the coefficient of $D_{\frac{N}{16}}$
is at most $\frac12$, independently of $W$ and $P_*$.
Since $N_*\ge16$, iteration stops at a frequency in $[1,N_*)$,
where $D_N\lesssim N_*^m(1+W)^{\frac12}$. Taking $d=0$ and
$s=0$ yields
\[
 \|\mathbf1_{x<R}P_{>N}w(0)\|_2
 \le C_k(1+W+P_*)^{C_k}N^{-m}\quad(N\ge1).
\]

For dyadic $N\ge2$, the identity
$\Delta_N=P_{\le 2N}-P_{\le N}=\Delta_NP_{>\frac N2}$ allows us to
use this decay on the smaller half-line $x<R-\frac18$.
The kernel of $\Delta_N$ is $NK(Nx)$ with $K$ Schwartz.
Splitting $P_{>\frac N2}w(0)$ at $R$ and using the gap $\frac18$
for the input on the right, we obtain by Young's inequality,
for $0\le i\le k$,
\[
 \|\partial_x^i\Delta_N w(0)\|_{L^2(x<R-\frac18)}
 \lesssim_k N^i\|\mathbf1_{x<R}P_{>\frac N2}w(0)\|_2
 +M_0N^i\int_{|y|\ge\frac N8}|K^{(i)}(y)|\,dy .
\]
Since $i-m\le-2$ and $K$ is Schwartz, both terms are summable
over dyadic $N\ge2$. Thus the series in the $L^2$ decomposition
\[
 w(0)=P_{\le 2}w(0)+\sum_{j=1}^{\infty}\Delta_{2^j}w(0)
\]
converges absolutely in $H^k(x<R-\frac18)$. Bernstein's
inequality for $P_{\le 2}w(0)$ now gives the desired bound.
\end{proof}

It remains to control $\mathcal P(l)$ in terms of the motion
of the center. We use the localized mass identity of
Martel~et~al.~\cite{MMR1} to estimate the nonlinearity on
moving strips of small mass. For a smooth bounded weight
$\varphi$ with $\varphi_x$ compactly supported in space locally
uniformly in time, we have in distributions
\begin{equation}\label{eq:mass}
 \frac{d}{ds}\int_{\R}\varphi w^2\,dx
 =\int_{\R}(\varphi_s+\varphi_{xxx})w^2\,dx
  +\int_{\R}\varphi_x\left(-3w_x^2+\frac{5\kappa}{3}w^6\right)\,dx .
\end{equation}
For smooth solutions this follows by integration by parts.
On any compact $J\subset I$, the local theory and
Lemma~\ref{red:persistence} give smooth solutions
$w_n\to w$ in $\mathcal X(J)$. By \eqref{red:prod} the fifth
powers converge in $\mathcal Y(J)$, so the smoothing estimate
\eqref{red:linear} gives $\partial_x(w_n-w)\to0$ in
$L_x^\infty L_s^2(J)$. Thus $w_n\to w$ in $L_s^2(J;H^1(K))$
for every bounded interval $K$ and, by \eqref{red:sixth-power},
in $L^6(J\times\R)$. This justifies passage to the limit in
both terms of the flux in \eqref{eq:mass}.

The displacement bound below allows an error depending on
the initial width and growing linearly in time. The resulting
estimate for the source is uniform in the initial width.

\begin{lemma}[Weighted source estimate]\label{lem:cone-source}
On $I=[0,S_*)$ let $l(r)=A-Wr$, $W\ge1$, and $A_+=\max(A,0)$.
Suppose that
$T_{\lambda(r),z(r)}w(r)$ ranges over a fixed
compact subset of $L^2$ and, with $\lambda_0=\lambda(0)$,
\begin{equation}\label{eq:cone-width}
 \lambda(r)\le C(\lambda_0+r^{\frac13})\quad(r\in I).
\end{equation}
If, for some $c>0$,
\begin{equation}\label{eq:cone-action}
 z(r)\ge c\mathcal J_w(0,r)-C(1+\lambda_0+r)\quad(r\in I),
\end{equation}
then $\mathcal P(l)\le C'(1+A_++W)$, where $C'$ is independent
of $\lambda_0$ and $S_*$.
\end{lemma}

\begin{proof}
We first remove the dependence on $\lambda_0$. By the local
theory on the compact set of normalized data, there is a
uniform $\delta_0>0$ such that $\|w\|_{\mathcal S(I_0)}\lesssim1$
on $I_0=I\cap[0,\delta_0\lambda_0^3]$. Cauchy--Schwarz in time
bounds the contribution of $I_0$ to $\mathcal P(l)$ by
$\|(1+r)^{-4}\|_{L^2(0,\infty)}\|w\|_{\mathcal S(I_0)}^5\lesssim1$.
On $I\setminus I_0$ we have $\lambda_0\lesssim r^{\frac13}$,
so \eqref{eq:cone-width} and \eqref{eq:cone-action} give
\[
 \lambda(r)\lesssim r^{\frac13},\quad
 z(r)\ge c\mathcal J_w(0,r)-C'(1+r).
\]

We next estimate $w$ on unit strips moving with $l$.
For any translate $a(r)=l(r)+k$ and any time interval
$J\subset I$ of length at most one, we claim that for a
sufficiently small fixed $\delta>0$,
\begin{equation}\label{eq:cone-strip}
 \sup_{r\in J}\int_{a(r)-1}^{a(r)+2}w(r,y)^2\,dy\le\delta
 \quad\Longrightarrow\quad
 \int_J\!\int_{a(r)}^{a(r)+1}|w(r,y)|^6\,dy\,dr\lesssim 1+W .
\end{equation}
Choose $\zeta\in\mathcal C_c^\infty(-1,2)$ equal to one on
$[0,1]$ and write $\zeta_a(r,y)=\zeta(y-a(r))$. For the weight
$\varphi(r,y)=\int_{-\infty}^{y-a(r)}\zeta(\eta)^2\,d\eta$ we have
$\varphi_y=\zeta_a^2$ and $\varphi_r=W\zeta_a^2$.
For compact $J$, \eqref{eq:mass} and the mass bound give
\[
 3\int_J\!\int_{\R}\zeta_a^2 w_y^2\,dy\,dr
 \le C(1+W)+\frac{5\kappa}{3}\int_J\!\int_{\R}\zeta_a^2 w^6\,dy\,dr .
\]
For a.e. $r\in J$, we integrate $(\zeta_a w^2)_y$ and apply
Cauchy--Schwarz to obtain
$\|\zeta_a w^2\|_\infty\le C\delta+2\sqrt{\delta}\|\zeta_a w_y\|_2$.
It follows that
\[
 \int_{\R}\zeta_a^2 w^6\,dy\le\delta\|\zeta_a w^2\|_\infty^2
 \lesssim\delta^3+\delta^2\int_{\R}\zeta_a^2 w_y^2\,dy .
\]
For $\delta$ small we can absorb the gradient term uniformly
in $W$, which proves \eqref{eq:cone-strip} by exhaustion.

For integers $j,k\ge0$ consider the strip
\[
 r\in [j,j+1)\cap(I\setminus I_0),\quad
 l(r)+k\le y<l(r)+k+1 .
\]
Set $D_{jk}=1+j+A_++k$. As long as
$\mathcal J_w(0,r)\le K D_{jk}$, the integral of $|w|^6$ over
this part of the strip is at most $K D_{jk}$ by monotonicity.
On the remaining time interval the bounds above give
\[
 \lambda(r)\lesssim D_{jk},\quad
 z(r)-(A_++k+2)\ge(cK-C_1)D_{jk}.
\]
By tightness we may fix $K$ so large that the mass to the left
of $A_++k+2$ is at most $\delta$ throughout this interval.
Since $l(r)+k+2\le A_++k+2$, \eqref{eq:cone-strip} bounds the
remaining integral by $C(1+W)$. Since each strip has area at most one, we may use
$|w|^5\le1+|w|^6$ and sum with the weights in $\mathcal P(l)$
to obtain
\[
 \mathcal P(l)\lesssim 1+
 \sum_{j=0}^{\infty}\sum_{k=0}^{\infty}
 \frac{D_{jk}+W}{(1+j)^4(1+k)^4}
 \lesssim 1+A_++W .\qedhere
\]
\end{proof}

We can now recover regularity on a half-line at $s=0$.
Far to the left of the center the bound is uniform in the
initial width. To reach any prescribed point we increase the
boundary speed, keeping track of the resulting dependence on
the width and on the position of the point.

\begin{corollary}[Consequences of the cone estimates]\label{cor:cone-reg}
On $I=[0,S_*)$ assume the hypotheses of
Lemma~\ref{lem:cone-source}. Suppose also that $z(0)=0$ and,
if $S_*<\infty$, that $\lambda(q)\to0$ as $q\uparrow S_*$.
For each integer $k\ge0$ the following estimates are uniform
once the compact set of profiles and the constants in the
hypotheses are fixed.
\begin{enumerate}
\item There is $C_k$ independent of $\lambda_0$ such that
\[
 \|w(0)\|_{H^k(x<-C_k(1+\lambda_0))}\le C_k .
\]
\item For all $R\ge0$,
\[
 \|w(0)\|_{H^k(x<R)}
 \le C_k(1+R+\lambda_0^{-1})^{C_k}.
\]
In particular, for fixed $R$ the bound is uniform for $\lambda_0\ge1$.
\end{enumerate}
\end{corollary}

\begin{proof}
We first check \eqref{eq:cone-weak}. Given $\eta>0$, tightness
confines $w(q)$ up to an $L^2$ error of at most $\eta$ to an
interval of length $C_\eta\lambda(q)$. For any Schwartz function
$\varphi$, unitarity, Cauchy--Schwarz and Airy decay yield
\[
 \big|(w(q),\mathcal U(q)\varphi)\big|
 \le\eta\|\varphi\|_2+
 C_{\eta,\varphi}\lambda(q)^{\frac12}q^{-\frac13}.
\]
The last term tends to zero by \eqref{eq:cone-width} if
$S_*=\infty$ and by the endpoint hypothesis otherwise.
Letting $\eta\downarrow0$ and using density gives \eqref{eq:cone-weak}.

Fix $k$ and take $\epsilon_k$ from Lemma~\ref{lem:cone-hf}
before choosing the boundary speeds. For the first assertion
put $D=D_0(1+\lambda_0)$ with $D_0\ge1$ and $F(s)=D+s$.
Choose $a_0>2C+1$ with $C$ as in \eqref{eq:cone-action} and set
$a_1=a_0+1$. For $a_0\le b\le a_1+2$ the line $-bF$ has
negative intercept and bounded speed, so Lemma~\ref{lem:cone-source}
gives $\mathcal P(-bF)\le C_0$ independently of $D_0,\lambda_0$.
Moreover, \eqref{eq:cone-width} and \eqref{eq:cone-action} give
\[
 \frac{z(s)+a_0F(s)}{\lambda(s)}
 \gtrsim \frac{D_0(1+\lambda_0)+s}{\lambda_0+s^{\frac13}}
 \gtrsim D_0^{\frac23},
\]
where the last inequality follows by splitting at $s=D_0$.
By tightness we can therefore fix $D_0$ large enough,
independently of $\lambda_0$, to apply Lemma~\ref{red:exterior}
with $\epsilon=\frac{\epsilon_k}{2}$. This gives
$X_{a_1}(I)\le\frac{\epsilon_k}{2}$. Taking $L_d=-(a_1+2-d)F$
in Lemma~\ref{lem:cone-hf}, we obtain a uniform bound on
$x<-(a_1+2)D-\frac18$, as required.

To prove the second assertion, we start the boundary to the
right of $R$ and move it into the preceding cone while the
full spacetime norm is still small. By the local theory on the
compact set of normalized data, we can fix $\delta>0$ independently
of $R,\lambda_0$ so that
$\|w\|_{\mathcal S([0,\delta\lambda_0^3]\cap I)}
\le\frac{\epsilon_k}{2}$. Set
\[
 L_d(s)=R+1+d-(W-d)s,\quad
 W=3+a_1+\frac{R+3+a_1D}{\delta\lambda_0^3}.
\]
Then $L_2(s)\le-a_1F(s)$ for $s\ge\delta\lambda_0^3$, so
$\|\mathbf1_{\Gamma_2}w\|_{\mathcal S(I)}\le\epsilon_k$.
Since $W\lesssim(1+R)(1+\lambda_0^{-3})$ and
$P_*\lesssim1+R+W$ by Lemma~\ref{lem:cone-source}, the result
follows from Lemma~\ref{lem:cone-hf} and $L_0(0)-\frac18>R$.
\end{proof}

\subsection{Time selection and recovery of regularity}\label{sec:select}

Applying Corollary~\ref{cor:cone-reg} forward and backward in
time gives a regularity criterion in terms of the displacement
of the center. Let $v$ be a maximal solution in either
normalization with a compact normalized orbit, center $y$ and
width $b$, and suppose that $b^3$ is Lipschitz. Fix $t_0$ in
the lifespan and assume that for some $c,C>0$,
\begin{equation}\label{eq:two-sided-drift}
 y(q)-y(p)\ge c\mathcal J_v(p,q)-C\big(1+b(p)+b(q)+q-p\big)
 \quad(p<q,\ t_0\in\{p,q\}).
\end{equation}
Then for every integer $m\ge1$,
\[
 \|v(t_0)\|_{H^m}\le C_m\big(1+b(t_0)^{-1}\big)^{C_m},
\]
where $C_m$ depends only on $m,c,C$, the compact set of profiles
and the Lipschitz constant of $b^3$.

Indeed, for $\sigma=\pm1$ consider
$v(t_0+\sigma s,y(t_0)+\sigma x)$ on its forward lifespan. The bound
$b(t_0+\sigma s)\lesssim b(t_0)+s^{\frac13}$ gives
\eqref{eq:cone-width} and reduces \eqref{eq:two-sided-drift}
to \eqref{eq:cone-action} for the center $\sigma(y(t_0+\sigma s)-y(t_0))$.
At a finite endpoint the width tends to zero by the uniform
local existence time for the normalized data. Part~2 of Corollary~\ref{cor:cone-reg}
with $R=1$ gives the stated bound on each of the half-lines
$x<y(t_0)+1$ and $x>y(t_0)-1$, which we combine by a smooth
partition of unity.

To deduce \eqref{eq:two-sided-drift} from \eqref{eq:step-drift},
it remains to control the sum of the widths at exceptional
steps. Since a full step of width $\lambda$ lasts $h\lambda^3$,
a positive lower bound on these widths makes the sum at most
linear in the elapsed time. We obtain the required control
either on the given orbit or by rescaling at exceptional times.

\begin{lemma}[Time selection]\label{lem:time-selection}
Let $w$ be a maximal solution of positive mass on $I=(T_-,T_+)$
with a compact normalized orbit, in either normalization.
Choose $\lambda,z$ as in Lemma~\ref{lem:local-motion} and
suppose that $Y$ and $E$ satisfy the hypotheses of part~\textup{(ii)}
of that lemma for some $\nu>0$ and $0<h\le\delta$. Then at least
one of the following holds.
\begin{enumerate}[label=\textup{(\roman*)},leftmargin=2.3em,itemsep=2pt]
\item $w(t)\in H^1(\R)$ for every $t\in I$.
\item There are $t_n\in E$ such that $T_{\lambda(t_n),z(t_n)}w(t_n)$
converges in $L^2$ to some $f\in H^1(\R)$ whose maximal solution
has a compact normalized orbit.
\end{enumerate}
\end{lemma}

\begin{proof}
For an interval $J$ write $d_J(t)=\dist(t,\partial J)$, with
$d_{\R}\equiv\infty$. Suppose first that
\begin{equation}\label{eq:exceptional-scale}
 d_I(t)\lesssim\lambda(t)^3\quad(t\in E).
\end{equation}
For $[p,q]\Subset I$, let $I_i=[t_i,t_{i+1}]$, $0\le i<m$,
be the full steps in Lemma~\ref{lem:local-motion}\textup{(ii)}.
If $t_i\in E$, then $d_I(r)\le d_I(t_i)+|I_i|\lesssim\lambda(t_i)^3$
for $r\in I_i$. Since $|I_i|=h\lambda(t_i)^3$, we obtain
\[
 \sum_{\substack{0\le i<m\\t_i\in E}}\lambda(t_i)
 \lesssim\sum_{\substack{0\le i<m\\t_i\in E}}\int_{I_i}d_I(r)^{-\frac23}\,dr
 \le\int_p^q d_I(r)^{-\frac23}\,dr
 \lesssim(q-p)^{\frac13}.
\]
The last inequality follows by integrating from each finite
endpoint separately. If $I=\R$, \eqref{eq:exceptional-scale}
forces $E=\varnothing$. Replacing $Y$ by $z$ in
\eqref{eq:step-drift} costs at most $B(\lambda(p)+\lambda(q))$,
so \eqref{eq:two-sided-drift} holds at every $t_0\in I$,
proving \textup{(i)}.

If \eqref{eq:exceptional-scale} fails, we rescale at exceptional
times. Choose compact intervals $J_n\uparrow I$ with
$E\cap J_n\ne\varnothing$. Since $E$ is relatively closed and
$\lambda$ is continuous, we may choose $t_n\in E\cap J_n$
so that, with $\mu_n=\lambda(t_n)$,
\begin{equation}\label{red:selection}
 L_n:=\frac{d_{J_n}(t_n)}{\mu_n^3}
   =\max_{t\in E\cap J_n}\frac{d_{J_n}(t)}{\lambda(t)^3}
   \longrightarrow\infty .
\end{equation}
Indeed, each fixed $t\in E$ belongs to $J_n$ for all large $n$,
and $d_{J_n}(t)\to d_I(t)$, so the divergence follows from the
failure of \eqref{eq:exceptional-scale}. Set $\tau_n(s)=t_n+\mu_n^3s$ and
\[
 v_n(s)=T_{\mu_n,z(t_n)}w(\tau_n(s)),\quad
 b_n(s)=\frac{\lambda(\tau_n(s))}{\mu_n},\quad
 y_n(s)=\frac{z(\tau_n(s))-z(t_n)}{\mu_n}.
\]
For $|s|\le\frac{L_n}{2}$ we have
$d_{J_n}(\tau_n(s))\ge\frac12d_{J_n}(t_n)$. Thus \eqref{red:selection}
gives $b_n(s)^3\ge\frac12$ whenever $\tau_n(s)\in E$.
For $[p,q]\subset[-\frac{L_n}{2},\frac{L_n}{2}]$, start at
$s_0=p$ and take $m_n$ full steps $s_{i+1}=s_i+h b_n(s_i)^3\le q$.
Then
\[
 \sum_{\substack{0\le i<m_n\\\tau_n(s_i)\in E}}b_n(s_i)
 \le 2^{\frac23}\sum_{i=0}^{m_n-1} b_n(s_i)^3
 \le \frac{2^{\frac23}}{h}(q-p).
\]
Both the displacement and the sixth-power integral scale by
$\mu_n^{-1}$. Applying \eqref{eq:step-drift} on
$[\tau_n(p),\tau_n(q)]$ and using $|Y-z|\le B\lambda$ yields
\[
 y_n(q)-y_n(p)\ge c\mathcal J_{v_n}(p,q)
                 -C\big(b_n(p)+b_n(q)+q-p\big)
\]
with constants independent of $n$.

The normalized orbit of $w$ has compact closure $\mathcal K$,
so after passing to a subsequence we have $v_n(0)\to f$ in
$L^2$. Let $v$ be the maximal solution with $v(0)=f$ and fix a
compact interval $J$ containing zero in its lifespan.
By Lemma~\ref{red:stab}, $v_n\to v$ in $\mathcal X(J)$.
As in the proof of \eqref{eq:mass}, \eqref{red:linear} and
\eqref{red:prod} applied to the difference equation give
$\partial_x(v_n-v)\to0$ in $L_x^\infty L_s^2(J)$, whence
$v_n\to v$ in $L^6(J\times\R)$ by \eqref{red:sixth-power}.

Since $v_n\to v$ uniformly on $J$ in $L^2$ and
$T_{b_n(s),y_n(s)}v_n(s)\in\mathcal K$, properness at positive
mass bounds $b_n$, $b_n^{-1}$ and $y_n$ uniformly on $J$.
The rescaled bounds \eqref{eq:local} now give equicontinuity.
A diagonal extraction yields locally uniform limits $b>0,y$
with $b^3$ Lipschitz and $T_{b(s),y(s)}v(s)\in\mathcal K$.
Passing to the limit in the displacement estimate on each
such $J$ gives \eqref{eq:two-sided-drift} at $t_0=0$.
Hence $f\in H^1$, proving \textup{(ii)}.
\end{proof}

The restriction $t_n\in E$ in \textup{(ii)} will be essential
at the threshold in Section~\ref{sec:threshold-rigidity}.
For Proposition~\ref{red:compact}, either alternative suffices
since we need only a regular solution of the prescribed mass.

\begin{proof}[Proof of Proposition~\ref{red:compact}]
Apply Lemma~\ref{lem:time-selection} to $u$ with $Y=z$ and
$E=I$. Let $v=u$ in case~\textup{(i)} and let $v$ be the
solution with datum $f$ in case~\textup{(ii)}. In either case
$v$ has a compact normalized orbit and belongs to $H^1$ at
some time. Since the symmetries are $L^2$ isometries and the
limit in \textup{(ii)} is strong in $L^2$, we have $M(v)=\ell<\pi$.
Lemma~\ref{red:persistence} therefore gives global existence
and a uniform $H^1$ bound.

Choose $\lambda,z$ for $v$ as in Lemma~\ref{lem:local-motion}.
By tightness and Sobolev embedding, for some fixed $A>0$,
\[
 \frac{\ell}{2}\le\int_{|x-z(t)|\le A\lambda(t)}v(t,x)^2\,dx
 \le 2A\lambda(t)\|v(t)\|_\infty^2\lesssim\lambda(t).
\]
Thus $\inf_t\lambda(t)>0$, so \eqref{eq:local} makes $z$
Lipschitz. Since $\sup_t\|v(t)\|_6<\infty$, we obtain
\begin{equation}\label{red:directions}
 |z(q)-z(p)|+\mathcal J_v(p,q)\lesssim q-p\quad(p<q).
\end{equation}
Since \eqref{red:directions} implies \eqref{eq:two-sided-drift}
uniformly in $t_0$, the regularity criterion above and the lower
bound on $\lambda$ yield $\sup_t\|v(t)\|_{H^m}<\infty$ for
every integer $m\ge1$.

To bound the width from above, put $f_t=T_{\lambda(t),z(t)}v(t)$.
By \eqref{red:coercive}, Plancherel and Cauchy--Schwarz, for
each $\rho>0$,
\[
 0<\frac{\mathcal E(v)}{4}\le\|v_x(t)\|_2^2
 \le \ell\rho^2+\|v_{xx}(t)\|_2
     \|\mathbf1_{|\eta|>\lambda(t)\rho}\widehat f_t(\eta)\|_2 .
\]
Fix $\rho$ so small that $\ell\rho^2<\frac18\mathcal E(v)$.
By the uniform $H^2$ bound and Fourier tightness of the
normalized profiles, the last term tends to zero along any
sequence with $\lambda(t)\to\infty$, a contradiction.

Since $\lambda$ ranges in a compact subinterval of $(0,\infty)$,
undoing the dilations gives precompactness of
$\{v(t,z(t)+\cdot):t\in\R\}$ in $L^2$. Interpolation with the
uniform $H^m$ bound for any integer $m>k$ gives precompactness
in $H^k$ for every $k\ge0$, as required with $z_v=z$.
\end{proof}

\section{A coercive virial inequality in cumulative coordinates}\label{dir:section}

To exclude the compact orbit furnished by Proposition~\ref{red:compact}, we
compare the cumulative distributions of mass and modified energy.
The local virial identity for these two quantities reduces rigidity
to a pointwise lower bound for a quadratic polynomial
(Proposition~\ref{dir:rigidity}). The weights we construct yield a
stronger bound that also applies at the ground-state mass
(Proposition~\ref{chart:bound}).

\subsection{The local virial identity and the rigidity criterion}

Let $u$ be a global solution of \eqref{red:eq} of mass
$0<\ell<\pi$ whose orbit is precompact in every $H^k$ modulo
translation by a Lipschitz center $y(t)$. We use $\xi$ for the
spatial variable and reserve $x$ for the mass coordinate.
Since $\mathcal E(u)>0$ by \eqref{red:coercive}, we may apply
the mass-preserving dilation
$u_\lambda(t,\xi)=\lambda^{\frac12}u(\lambda^3t,\lambda\xi)$
with $\lambda=\sqrt{\frac{\ell}{\mathcal E(u)}}$. As
$\mathcal E(u_\lambda)=\lambda^2\mathcal E(u)$, we may assume
\begin{equation}\label{dir:normalization}
 \int_{\R}u(t,\xi)^2\,d\xi
 =\int_{\R}\bigl(4u_\xi(t,\xi)^2-u(t,\xi)^6\bigr)\,d\xi=\ell.
\end{equation}
The rescaled orbit is precompact modulo translation by
$\lambda^{-1}y(\lambda^3t)$, which we again denote by $y(t)$.
By \eqref{red:eq} and continuity in every $H^k$, we have
$u\in\mathcal C^1(\R;H^k)$ for each integer $k\ge0$.

To write the energy density as a square modulo a spatial derivative,
set $\delta=\frac{\pi-\ell}{2}$ and define
\begin{align}
 \theta(t,\xi)=\delta+\int_{-\infty}^{\xi}u(t,\zeta)^2\,d\zeta,
 \quad
 \alpha(t,\xi)=\delta+\int_{-\infty}^{\xi} Z(t,\zeta)^2\,d\zeta.
 \label{dir:coordinates}
\end{align}
Here $Z=2u_\xi-u^3\cot\theta$. Expanding the square and using
$\theta_\xi=u^2$ gives
\begin{equation}\label{dir:energy}
 Z^2=4u_\xi^2-u^6-\partial_\xi\big((\cot\theta)u^4\big).
\end{equation}
As $\delta\le\theta\le\pi-\delta$ and $u$ vanishes at infinity,
the derivative integrates to zero. Hence $\int_{\R}Z^2\,d\xi=\ell$,
and the cumulative coordinates $x=\frac{\theta}{\pi}$ and
$a=\frac{\alpha}{\pi}$ have the same limit at each end of the
line and satisfy
\begin{equation}\label{dir:rectangle}
 (x,a)\in\mathcal R_\ell:=\left[\frac{\delta}{\pi},1-\frac{\delta}{\pi}\right]^2\Subset(0,1)^2 .
\end{equation}

To compute the time derivatives of these coordinates, write
$T=\pi\cot(\pi x)$, $D=\pi^2+T^2$ and $R=u_{\xi\xi}+\tfrac34u^5$.
The local conservation laws for $u_t=-R_\xi$, with the mass
identity integrated from $-\infty$ to $\xi$, give
\begin{align}
 4\theta_t=-8u u_{\xi\xi}+4u_\xi^2-5u^6,\quad 
 \partial_t(4u_\xi^2-u^6)=\partial_\xi(4R^2-8u_\xi R_\xi).
 \label{dir:conservation}
\end{align}
The densities are $\mathcal C^1$ in time with values in $L^1$,
and the fluxes vanish at $-\infty$ by Sobolev embedding.
We may therefore integrate \eqref{dir:energy} in space and use
\eqref{dir:conservation} to obtain
\[
 \begin{aligned}
 \alpha(t,\xi)&=\delta+\int_{-\infty}^{\xi}
    \bigl(4u_\zeta(t,\zeta)^2-u(t,\zeta)^6\bigr)\,d\zeta
    -u(t,\xi)^4\cot\theta(t,\xi),\\
 4\alpha_t&=16R^2-16Z R_\xi+\frac{4D}{\pi^2}u^4\theta_t .
 \end{aligned}
\]
For $c=\cot\theta$ and $d_0=1+c^2=\frac{D}{\pi^2}$, the relations
$2u_\xi=Z+cu^3$ and $c_\xi=-d_0u^2$ give
\begin{align*}
 2R&=Z_\xi+\tfrac32 cu^2Z+\tfrac12d_0u^5,\\
 2R_\xi&=Z_{\xi\xi}+\tfrac32cu^2 Z_\xi+\tfrac32cuZ^2
    +(\tfrac54d_0-\tfrac32)u^4Z+\tfrac14cd_0\,u^7.
\end{align*}
Substitution in $4\alpha_t$ cancels the terms $12cu^2ZZ_\xi$
and $4d_0u^5Z_\xi$ from $16R^2$ against those from $-16ZR_\xi$
and $4d_0u^4\theta_t$, respectively. The terms in $u^7Z$ and
$u^{10}$ also cancel, leaving $9c^2-10d_0+12+d_0=3$ as the
coefficient of $u^4Z^2$. Rewriting
$4Z_\xi^2-8ZZ_{\xi\xi}=12Z_\xi^2-4\partial_\xi^2(Z^2)$, we obtain
\begin{align}
 4\theta_t&=-4u Z_\xi+Z^2-\frac{4T}{\pi}u^3Z-\frac{D}{\pi^2}u^6,\notag\\
 4\alpha_t&=12Z_\xi^2+3u^4Z^2-\frac{12T}{\pi}uZ^3-4\partial_\xi^2(Z^2).
 \label{dir:time}
\end{align}

To control the term in $uZ^3$, which has no definite sign, we
seek a weight $H(x,a)$ and a flux $\Phi$ for which
$4\pi\partial_t H-\partial_\xi\Phi\ge0$. Since $x_\xi=\frac{u^2}{\pi}$,
we can use $x$ as a local coordinate wherever $u\ne0$ and set
\begin{align}
 \partial_*&=\frac{\pi}{u^2}\partial_\xi, \quad
 L=\frac{uZ}{\pi}, \quad v=\partial_*a=\frac{Z^2}{u^2}, \quad z=vL,
 \notag\\*
 p&=\partial_*(a-2L)=-\frac{2Z_\xi}{u}-TL, \quad
 I_u=\frac{u^4}{\pi^2}.
 \label{dir:variables}
\end{align}
Here $\partial_*x=1$ and $zL=\frac{Z^4}{\pi^2}\ge0$. This sign
condition is the only constraint on $(p,z,L)$ that we use in
estimating the virial density.

For smooth real weights $H,G,K,\mathfrak m$ on $(0,1)^2$, set
$w=H_a$ and define
\begin{align}
 \mathcal A(x,a;p,z,L)
 ={}&3w p^2-(4w_a+2\mathfrak{m})pz+(6Tw-4w_x-K)pL+(3H_x+G_a)p\notag\\
 &+\mathfrak{m}_a z^2+(-4Tw_a+K_a+\mathfrak{m}_x-2T\mathfrak{m})zL\notag\\
 &+(4Dw-4Tw_x+K_x)L^2+(-12Tw-2G_{aa}-2H_{xa}+K)z\notag\\
 &+(-2TH_x-2G_{ax}-2H_{xx}+2DH)L+G_x .
 \label{dir:poly}
\end{align}
To cancel the terms proportional to $v$ and $I_u$ alone in
$4\pi\partial_t H$, we set
\begin{align}
 \Omega&=G-2(G_a+H_x)L+KL^2+\mathfrak{m}\frac{Z^4}{\pi^2}+DH I_u,\notag\\
 \Phi&=-4w\,\partial_\xi(Z^2)-\pi\Omega .
 \label{dir:flux}
\end{align}

The following identity relates the sign of the virial density
to that of the polynomial \eqref{dir:poly}.

\begin{lemma}\label{dir:identity}
For every such choice of weights,
\begin{equation}\label{dir:virial}
 4\pi\partial_t H=u^2\mathcal A(x,a;p,z,L)+\partial_\xi\Phi .
\end{equation}
Here $u^2\mathcal A$ is understood by continuous extension at zeros of $u$.
\end{lemma}

\begin{proof}
Where $u\ne0$, we use \eqref{dir:time} in
$4\pi\partial_t H=4H_x\theta_t+4w\alpha_t$ and absorb the
second derivative of $Z^2$ into the flux by writing
\[
 -4w\,\partial_\xi^2(Z^2)
 =\partial_\xi\big(-4w\,\partial_\xi(Z^2)\big)
   +4w_\xi\,\partial_\xi(Z^2).
\]
After subtracting the divergence and dividing by $u^2$, we use
$2Z_\xi=-u(p+TL)$ and $\pi w_\xi=u^2(w_x+vw_a)$ to obtain
\begin{align*}
 &3wp^2+\big(3Dw-4T(w_x+vw_a)\big)L^2
   +\big(6Tw-4(w_x+vw_a)\big)pL\\
 &\hspace{18mm} -12Twz+H_x(2p+v-2TL-DI_u).
\end{align*}
The remaining contribution to
$u^{-2}(4\pi\partial_t H-\partial_\xi\Phi)$ is $\partial_*\Omega$.
Using \eqref{dir:variables} together with
$\partial_*I_u=2L+2TI_u$ and $D_x=-2TD$, we find
\[
 2\partial_*L=v-p, \quad
 \partial_*\left(\frac{Z^4}{\pi^2}\right)=-2z(p+TL), \quad
 \partial_*(DI_u)=2DL, \quad vI_u=L^2 .
\]
Applying $\partial_*F=F_x+vF_a$ to each weight gives
\begin{align*}
 \partial_*\Omega={}&G_x+vG_a-(G_a+H_x)(v-p)
     -2(G_{ax}+H_{xx})L-2(G_{aa}+H_{xa})z\\
 &+K_xL^2+K_a zL+K(z-pL)
     +\mathfrak{m}_x zL+\mathfrak{m}_a z^2-2\mathfrak{m}z(p+TL)\\
 &+2DHL+DH_x I_u+Dw L^2.
\end{align*}
The terms $-H_x v$ and $DH_x I_u$ cancel their counterparts
above, and collecting powers of $p$, $z=vL$ and $L$ gives
\eqref{dir:poly}.

To pass through the zeros of $u$, we homogenize $\mathcal A$ by
setting
\[
 \mathcal A^{\rm h}_{x,a}(p,z,L,h)
 =h^2\mathcal A(x,a;\frac{p}{h},\frac{z}{h},\frac{L}{h})
  \quad(h\ne0)
\]
and extending the right-hand side polynomially to $h=0$.
With $L=\frac{uZ}{\pi}$ defined everywhere, let
\begin{equation}\label{dir:extended}
 \mathcal B(t,\xi)=\mathcal A^{\rm h}_{x,a}
   \left(-2Z_\xi-TuL,\ \frac{Z^3}{\pi},\ uL,\ u\right).
\end{equation}
Where $u\ne0$, the four arguments are $(up,uz,uL,u)$, so
$\mathcal B=u^2\mathcal A$. By continuity, \eqref{dir:virial}
with $\mathcal B$ in place of $u^2\mathcal A$ holds on the closure
of this set at each fixed time. In the interior of the zero set,
$u$ and all its spatial derivatives vanish, and
\eqref{dir:time}, \eqref{dir:flux} and \eqref{dir:extended} give
$\partial_t H=\partial_\xi\Phi=\mathcal B=0$.
\end{proof}

Since $uz=\frac{Z^3}{\pi}$ wherever $u\ne0$, the bound
$\mathcal A\gtrsim_\ell z^2$ gives $\mathcal B\gtrsim_\ell Z^6$.
Compactness then forces the spacetime integral of $\mathcal B$
near $y(t)$ to grow at least linearly in time, whereas the
boundary terms in \eqref{dir:virial} are sublinear if $H$ and
$G$ vanish on the diagonal.

\begin{proposition}\label{dir:rigidity}
Fix $0<\ell<\pi$. Suppose $H(x,x)=G(x,x)=0$ and that on
$\mathcal R_\ell$ one has
\begin{equation}\label{dir:lower}
 \mathcal A(x,a;p,z,L)\ge c_\ell z^2 \quad(zL\ge0)
\end{equation}
for some $c_\ell>0$, which may tend to zero as $\ell\uparrow\pi$.
Then no solution of mass $\ell$ satisfies the conclusion of
Proposition~\ref{red:compact}.
\end{proposition}

\begin{proof}
Suppose such a solution exists and normalize it as in
\eqref{dir:normalization}. On the mass shell $M(u)=\ell$,
the map $u\mapsto\theta$ is continuous from $H^3$ to
$W^{2,\infty}$ by \eqref{dir:coordinates} and Sobolev embedding.
Since $\theta$ stays in $[\delta,\pi-\delta]$, the map
$u\mapsto Z$ is continuous from $H^3$ to $H^2$ and commutes
with translations.

Precompactness and the embedding $H^1(\R)\subset\mathcal C_0(\R)$
therefore give uniform decay of $u,Z,Z_\xi$ as
$|\xi-y(t)|\to\infty$. The same holds for $a-x$, since
$u^2$ and $Z^2$ are uniformly tight about $y(t)$ and
\[
 \pi(a-x)=\int_{-\infty}^{\xi}\bigl(Z(t,\zeta)^2-u(t,\zeta)^2\bigr)\,d\zeta
          =\int_{\xi}^\infty\bigl(u(t,\zeta)^2-Z(t,\zeta)^2\bigr)\,d\zeta .
\]
As $H$ and $G$ vanish on the diagonal, \eqref{dir:flux} gives
\begin{equation}\label{dir:tails}
 e(\rho):=\sup_{\substack{t\in\R\\|\xi-y(t)|>\rho}}
 \bigl(|H(x,a)|+|\Phi(t,\xi)|\bigr)
 \longrightarrow0 \quad(\rho\to\infty).
\end{equation}

On the cone $zL\ge0$, homogenizing \eqref{dir:lower} gives
$\mathcal A^{\rm h}_{x,a}(p,z,L,h)\ge c_\ell z^2$, including
$h=0$ by continuity. The second and third arguments in
\eqref{dir:extended} have product $\frac{u^2Z^4}{\pi^2}\ge0$,
so $\mathcal B\ge c_\ell\frac{Z^6}{\pi^2}$ everywhere.
By tightness we can fix $r_0>0$ so that
$I_t=[y(t)-r_0,y(t)+r_0]$ contains at least half the total
modified energy for every $t$. H\"older's inequality then gives
\begin{equation}\label{dir:bulk}
 \int_{I_t}\mathcal B\,d\xi
 \ge\frac{c_\ell}{\pi^2|I_t|^2}
       \left(\int_{I_t}Z^2\,d\xi\right)^3
 \ge\frac{c_\ell\ell^3}{32\pi^2r_0^2}=:c_0>0 .
\end{equation}

Translate so that $y(0)=0$ and fix $V\ge1$ with $|y(t)|\le V|t|$.
For $\tau$ sufficiently large, the interval $[-B,B]$ with
$B=2V\tau$ contains $I_t$ for every $0\le t\le\tau$, and both
endpoints lie at distance greater than $\sqrt{\tau}$ from $y(t)$.
Integrating \eqref{dir:virial} over $[0,\tau]\times[-B,B]$ and using
\eqref{dir:bulk} and $\mathcal B\ge0$, we obtain
\[
 c_0\tau\le 4\pi\left[\int_{-B}^B H(x,a)\,d\xi\right]_{t=0}^{t=\tau}
             -\int_0^\tau[\Phi(t,\xi)]_{\xi=-B}^{\xi=B}\,dt .
\]
At $t=0,\tau$ we use boundedness of $H$ for
$|\xi-y(t)|\le\sqrt{\tau}$ and \eqref{dir:tails} elsewhere.
Applying \eqref{dir:tails} also at $\xi=\pm B$ gives
$c_0\tau\lesssim\sqrt{\tau}+\tau e(\sqrt{\tau})=o(\tau)$,
a contradiction.
\end{proof}

\subsection{Construction of the virial weights}\label{chart:section}

Proposition~\ref{dir:rigidity} requires only control of $z^2$.
At the threshold the middle half of the mass may carry little
modified energy, in which case $x$ increases by $\frac12$ while
$a$ changes little. To control $a-x$ as well, we seek weights
such that for $x\in I\Subset(0,1)$, $0\le a\le1$ and $zL\ge0$,
\begin{equation}\label{chart:middle}
 \mathcal A(x,a;p,z,L)\gtrsim_I (p-1)^2+z^2+L^2+(a-x)^2.
\end{equation}
By \eqref{dir:extended}, this yields the bound
$\mathcal B\gtrsim_I Z^6+u^2(a-x)^2$ used in Lemma~\ref{endpoint:bulk}.

Recall that $\theta=\pi x$ and $\alpha=\pi a$, and put
$d=\alpha-\theta$. To identify the leading terms near $\theta=0$,
we replace $\cot\theta$ and $\csc^2\theta$ in \eqref{dir:poly}
by $\frac1\theta$ and $\frac1{\theta^2}$, respectively. For
$x,a>0$ we set $\rho=\frac ax$ and seek weights of the form
\[
 (\pi H,\pi G,\tfrac K\pi,\tfrac{\mathfrak m}\pi)
 =\left(\theta f,\theta g,\frac{k_0}{\theta},\frac{m_0}{\theta}\right),
  \quad w_0=f', \quad f(1)=g(1)=0 ,
\]
where primes denote differentiation in $\rho$. On the diagonal
$\rho=1$ with $z=L=0$, the term $(p-1)^2$ in
\eqref{chart:middle} suggests the square $3w_0(p-h)^2$ after
homogenization. For general $\rho>0$ we prescribe the square
\[
  3w_0\left(p+\frac za+\frac Lx-\rho h\right)^2 .
\]
Matching the coefficients of $pz,pL,ph$ in the homogenized
form of \eqref{dir:poly} gives
\[
 m_0=-2w_0'-\frac{3w_0}{\rho}, \quad k_0=4\rho w_0',
  \quad g=-3\rho f.
\]
Matching the coefficient of $z^2$ further requires
$m_0'=\frac{3w_0}{\rho^2}$, or equivalently $2\rho w_0''+3w_0'=0$.
Among the solutions $c_1+c_2\rho^{-\frac12}$, the normalization
$w_0(1)=1$ and decay at infinity select
\[
 w_0=\rho^{-\frac12},\quad f=2(\sqrt{\rho}-1),\quad
 k_0=-2\rho^{-\frac12},\quad m_0=-2\rho^{-\frac32}.
\]
Thus the model weight is
\[
 H_0(x,a)=2(\sqrt{ax}-x)=\frac{2(a-x)}{1+\sqrt{\rho}}.
\]
Lemma~\ref{chart:flatpos} verifies that the remaining coefficients
give the prescribed square.

To treat both endpoints at once, we use the symmetry of
\eqref{dir:poly}. Since $T$ is odd and $D$ is even about
$x=\frac12$, replacing each $F\in\{H,G,K,\mathfrak m\}$ by
$-F(1-x,1-a)$ sends
$\mathcal A(x,a;p,z,L)$ to $\mathcal A(1-x,1-a;p,-z,-L)$.
We therefore replace $\rho$ by the reflection-invariant quantity
\[
 \tau=1+d\cot\theta,\quad r=\tau^{-\frac12},
\]
where $r$ is the parameter in Subsection~\ref{intro:ideas-below}.
For bounded $\rho$ we have $\tau=\rho+O(\theta^2)$ as
$\theta\downarrow0$. To verify that $\tau>0$ for $0<\theta<\pi$
and $0\le\alpha\le\pi$, note first that $\tau=1$ if $d=0$.
For $t=|d|>0$ we have $\theta\le\pi-t$ if $d>0$ and
$\theta\ge t$ if $d<0$. In either case monotonicity of the
cotangent gives $\tau\ge1-t\cot t>0$, since
$(\sin t-t\cos t)'=t\sin t>0$ on $(0,\pi)$.

In the model, $\theta f=\frac{2d}{1+\sqrt{\rho}}$ and
$\theta g=-3\rho\theta f$. Replacing $\rho$ by $\tau$ gives
$dF_0$ and $dP_0$, respectively, where
\[
 b=\frac{1}{1+r},\quad F_0=2rb,\quad P_0=-\frac{6b}{r}.
\]
The model square vanishes on a hyperplane, so coercivity there
must come from the higher-order terms. With $s=d^2$ and
$y=d\cot\theta$, the identity $d^2\csc^2\theta=y^2+s$ suggests corrections
linear in $s$ to $F,P,\frac{dK}{\pi}$ and
$\frac{d\mathfrak m}{\pi}$. We therefore set
\begin{equation}\label{chart:weights}
 \begin{aligned}
 \pi H&=dF,& \pi G&=dP,& F&=F_0+sF_1,& P&=P_0+sP_1,\\
 \frac K\pi&=-2r\cot\theta+dr^3 K_1,&
 \frac{\mathfrak m}\pi&=-2r^3\cot\theta+dr^5 \mathfrak m_1 .
 \end{aligned}
\end{equation}
Without the corrections, the form can be negative even for
$zL>0$. Indeed, setting $F_1=P_1=K_1=\mathfrak m_1=0$ and taking
$\theta=\frac\pi2$, $d=1$, $p=1$ and $\pi z=4$ gives
$\mathcal A=6(\pi L)^2+\tfrac12\pi L-1$, which equals
$-\frac12$ at $\pi L=\frac14$.

We choose $F_1$ so that the coefficient $3w$ of $p^2$ stays
positive. Differentiating $dF$ at fixed $\theta$ and using
$d\partial_{\alpha} r=\frac12(r^3-r)$ gives
\[
 w=r+s\left(3F_1+\tfrac12(r^3-r)F_1'\right).
\]
Here primes denote differentiation in $r$. Near $r=0$ a leading
term of order $r^6$ exploits the cancellation
$3r^6+\frac12(r^3-r)(r^6)'=3r^8$. For large $r$ the relevant bound is $sr^2\le3$
by \eqref{chart:region} below. Along $\alpha=0$ we have $sr^2\to3$
as $\theta\downarrow0$, since $1-\theta\cot\theta\sim\frac13\theta^2$. Thus a linear
term in $F_1$ contributes to $w$ at the same order as the
leading term $r$ along this boundary.

Interpolating between these regimes, we take
$F_1=r^6(f_0+f_\infty r)(1+r)^{-6}$. Along $\alpha=0$ we then have
$\frac{w}{r}\to1+\frac32f_\infty$ as $\theta\downarrow0$. Choosing
$f_\infty=-\frac16$ makes this limit $\frac34$, and
$f_0=\frac12$ gives the same lower bound throughout the region
by the estimate
\[
 \frac{w}{r}
 =1+\frac{sr^6(19-6r-r^2)}{12(1+r)^6}
 \ge 1-\frac{sr^2}{12}\ge\frac34,
\]
where the first inequality follows from
$(1+r)^6\ge r^4(r^2+6r-19)$.

With $F_1$ fixed, we determine $\mathfrak m_1$ by prescribing
the coefficient of the rescaled $z^2$ term on the hyperplane
where the model square vanishes (Subsection~\ref{chart:proof}).
The behavior along $\alpha=0$ as $\theta\downarrow0$ guides the choice of
$K_1$ and $P_1$ (Subsection~\ref{cert:proof}). We use the profiles
\begin{equation}\label{chart:profiles}
\begin{aligned}
 F_1&=\frac{r^6(3-r)}{6(1+r)^6},&
 P_1&=r^3b^4\left(\frac32-5b+2b^2\right),\\
 K_1&=-\frac{1+b}{6}+\frac{b^2}{5}(64-119b+54b^2),&
 \mathfrak m_1&=\frac{1+7r-18r^2+42r^3+r^4-r^5}{4(1+r)^5}.
\end{aligned}
\end{equation}
These weights are smooth on $(0,1)\times[0,1]$ and satisfy
$H(x,x)=G(x,x)=0$, with $H_a(x,x)=1$ preserved by the cubic
correction. Since $w\ge\frac34r$, we can complete the square in
$p$ and estimate the remainder in terms of $z,L$ and $d$.

\begin{proposition}\label{chart:bound}
For the weights \eqref{chart:weights}--\eqref{chart:profiles} we have
$w=H_a\ge\frac34r$.
For each compact interval $I\subset(0,1)$ there is a
$\gamma_I>0$ such that for $x\in I$, $0\le a\le1$ and $zL\ge0$,
\begin{equation}\label{chart:form}
 \begin{aligned}
 \mathcal A(x,a;p,z,L)&\ge 3w(p+\Pi)^2+
       \gamma_I r\big(r^4\pi^2z^2+\pi^2 L^2+d^2\big),\\
 \Pi&=\frac{3H_x+G_a-(4w_a+2\mathfrak m)z+(6Tw-4w_x-K)L}{6w}.
 \end{aligned}
\end{equation}
Consequently \eqref{chart:middle} holds, and so does
\eqref{dir:lower} on every $\mathcal R_\ell$ with $\ell<\pi$.
\end{proposition}

\subsection{Proof of the coercive virial inequality}\label{chart:proof}

For $d\ne0$, we isolate the square arising in the homogeneous
model and use the curvature terms to control the directions
in which it vanishes. This reduces Proposition~\ref{chart:bound}
to the positivity of three quadratic forms on a cone, with
the case $d=0$ following by continuity.

\proofstep{1}{The square structure of the homogeneous model}
For $d\ne0$ put
\[
 \mathbf v=\left(\frac{\pi r^2z}{d},\frac{\pi L}{d},h\right)^{\mathsf T},\quad
 D_r=\operatorname{diag}(r^{-2},1,1),\quad
 Z_0=(y,y,-\tau)^{\mathsf T}.
\]
The cone condition $zL\ge0$ becomes $v_1v_2\ge0$. We regard
$y$ and $s$ as independent and expand in $s$ at fixed
$r,p,\mathbf v$. In this expansion, setting $s=0$ extracts
the constant term while keeping $r$ arbitrary. On functions of
$(y,s)$ the operators $d\partial_{\alpha}$ and $d\partial_{\theta}$ act as
\[
 D_{\alpha}=y\partial_y+2s\partial_s, \quad
 D_{\theta}=-(y\tau+s)\partial_y-2s\partial_s, \quad
 \partial_y=-\tfrac12r^3\partial_r.
\]
Writing $k=\frac{dK}{\pi}$ and $m=\frac{d\mathfrak m}{\pi}$, we have
\[
 w=(1+D_{\alpha})F, \quad H_x=(D_{\theta}-1)F, \quad G_a=(1+D_{\alpha})P.
\]
Substituting the weights into \eqref{dir:poly} and using
$d^2\csc^2\theta=y^2+s$, we obtain
\begin{equation}\label{chart:full}
 \mathcal A^{\rm h}_{x,a}(p,z,L,h)
  =3wp^2+2p\,V^{\mathsf T}D_r\mathbf v
                  +\mathbf v^{\mathsf T}D_r E D_r\mathbf v ,
\end{equation}
where
\[
 V=\left(-2D_{\alpha}w-m,\ -2D_{\theta}w+3yw-\tfrac12k,\ \tfrac12(3H_x+G_a)\right)^{\mathsf T}
\]
and the symmetric matrix $E$ has entries
\begin{equation}\label{chart:entries}
\begin{aligned}
 E_{11}&=(D_{\alpha}-1)m,& E_{33}&=(D_{\theta}-1)P,\\
 E_{13}&=-D_{\alpha}(G_a+H_x)+\tfrac12 k-6yw,&
 E_{22}&=-4yD_{\theta}w+4(y^2+s)w+(D_{\theta}+1)k,\\
 E_{23}&=-yH_x-D_{\theta}(G_a+H_x)+(y^2+s)F .
\end{aligned}
\end{equation}
The remaining entry is determined by
$2E_{12}=-4yD_{\alpha}w+(D_{\alpha}-1)k+(D_{\theta}+1-2y)m$.

In the homogeneous model with $a>0$, we have $y=\frac{d}{\theta}$ and $\tau=\rho$,
so $r^2=\rho^{-1}$ and
\[
 p+Z_0^{\mathsf T}\mathbf v=p+\frac za+\frac Lx-\rho h .
\]
The next lemma identifies the constant term in \eqref{chart:full}
with the square prescribed in Subsection~\ref{chart:section}.

\begin{lemma}\label{chart:flatpos}
The constant term in $s$ of \eqref{chart:full}, at fixed $r,p,\mathbf v$,
is $3r(p+Z_0^{\mathsf T}\mathbf v)^2$.
\end{lemma}

\begin{proof}
At $s=0$ we have $D_{\theta}=-\tau D_{\alpha}$ and $D_{\alpha} r=-\frac12yr^3$,
and the profiles reduce to $k=-2ry$, $m=-2r^3y$ and $P=-3\tau F$.
Differentiating $yF=2(r^{-1}-1)$ yields $D_{\alpha}(yF)=yr$. It follows
that $w=r$, $H_x=yF-\tau r$ and $G_a=-3yF-3\tau r$, with the identities
at $y=0$ understood by continuity.

In particular, $G_a+H_x=-2yF-4\tau r$ and
$D_{\alpha}(\tau r)=\tfrac12yr$, so $D_{\alpha}(G_a+H_x)=-4yr$. Substitution
in \eqref{chart:entries} gives $E_{13}=-3yr$ and
$E_{23}=-3y\tau r$. Together with the remaining entries this yields
\[
 D_r V=3r Z_0,\quad D_r E D_r=3rZ_0Z_0^{\mathsf T},
\]
which gives the asserted square in \eqref{chart:full}.
\end{proof}

\proofstep{2}{Curvature corrections and reduction to positivity on a cone}
The square in Lemma~\ref{chart:flatpos} vanishes on the hyperplane
$p+Z_0^{\mathsf T}\mathbf v=0$. To factor out $s$ while
allowing $p$ to vary freely, we write for $s>0$
\[
 p=-Z_0^{\mathsf T}\mathbf v+sp_*,
 \quad \mathbf Y=(p_*,\mathbf v^{\mathsf T})^{\mathsf T}.
\]
Substitution in \eqref{chart:full} gives
\begin{equation}\label{chart:complete}
 \mathcal A^{\rm h}_{x,a}(p,z,L,h)=rs\mathbf Y^{\mathsf T}\mathcal M(s)\mathbf Y, \quad
 \mathcal M(s)=\frac1r\begin{pmatrix}
  3sw & W^{\mathsf T}\\ W & s^{-1}R
 \end{pmatrix},
\end{equation}
where
\[
 W=D_r V-3wZ_0, \quad
 R=D_r E D_r-D_rVZ_0^{\mathsf T}-Z_0V^{\mathsf T}D_r+3wZ_0Z_0^{\mathsf T}.
\]
By Lemma~\ref{chart:flatpos}, $W(0)=R(0)=0$. Since $D_{\alpha}$
does not increase the degree in $s$ and $D_{\theta}$ raises it
by at most one, the degrees of $w,V,E$ are at most $1,2,3$,
respectively. Thus $\mathcal M$ is a matrix polynomial of degree
at most two in $s$, with zero first row and column at $s=0$.

For $h=1$ we have
\[
 rs|\mathbf v|^2=r\bigl(r^4\pi^2z^2+\pi^2L^2+d^2\bigr).
\]
For the lower bound in \eqref{chart:form} it therefore suffices to prove
\[
 \mathbf Y^{\mathsf T}\mathcal M(s)\mathbf Y\ge\gamma_I|\mathbf v|^2
 \quad (v_1v_2\ge0,\ x\in I).
\]

The coefficient of $v_1^2$ determines our choice of
$\mathfrak m_1$. Numbering the rows and columns of $\mathcal M$
from $0$ to $3$, we have
\[
 rs\mathcal M_{11}=r^{-4}E_{11}-2yr^{-2}V_1+3y^2w .
\]
The constant term on the right vanishes by Lemma~\ref{chart:flatpos}.
Substituting $m=-2r^3y+sr^5\mathfrak m_1$ and
$w=r+s(3F_1+y\partial_y F_1)$ and collecting coefficients of $s$
gives
\[
 \begin{aligned}
 \mathcal M_{11}
 &=r^2\frac{d}{dr}\left[\frac{r^2-1}{2r}
       \big(\mathfrak m_1-\mathcal L F_1\big)\right],\\
 \mathcal L F_1
 &=\frac{1-r^2}{r^5}
   \left(2r(1-r^2)F_1'-(11+r^2)F_1\right).
 \end{aligned}
\]
This entry is independent of $s$, $K_1$ and $P_1$. Prescribing
$\mathcal M_{11}=\frac18(1+r^2)$ and integrating from $1$ to $r$,
we obtain by regularity at $r=1$
\[
 \frac{r^2-1}{2r}\big(\mathfrak m_1-\mathcal L F_1\big)
 =\frac18\left(r-\frac1r\right),\quad
 \mathfrak m_1=\frac14+\mathcal L F_1 .
\]
For the family in Subsection~\ref{chart:section} this gives
$\mathfrak m_1=\frac14+f_0r+O(r^2)$ at zero and
$\mathfrak m_1=\frac14+3f_\infty+O(r^{-1})$ at infinity.
Taking $f_0=\frac12$ and $f_\infty=-\frac16$ recovers
$\mathfrak m_1$ in \eqref{chart:profiles}.

To exploit the quadratic dependence on $s$, we use the bound
\begin{equation}\label{chart:region}
 0\le s\le s_*(r):=\frac{15\tau}{5+\tau}=\frac{15}{1+5r^2}.
\end{equation}
The choice of $s_*$ comes from the boundary $\alpha=0$, where
$s=\theta^2$ and $\tau=1-\theta\cot\theta=\frac{s}{3}+\frac{s^2}{45}+O(s^3)$
as $\theta\downarrow0$. The rational function $\frac{5s}{15-s}$
agrees with this expansion through order $s^2$.

Since $\tau\ge1-t\cot t$ for $t=|d|>0$, it suffices to prove
$1-t\cot t\ge\frac{5t^2}{15-t^2}$ on $(0,\pi)$. Clearing
denominators reduces this to $b_1(t)\ge0$, where
\[
 b_1(t)=(15-6t^2)\sin t-t(15-t^2)\cos t,\quad
 b_2(t)=(3-t^2)\sin t-3t\cos t.
\]
Both functions vanish at zero, and $b_1'=tb_2$,
$b_2'=t(\sin t-t\cos t)>0$ on $(0,\pi)$. This proves
\eqref{chart:region}, which is immediate for $d=0$.

With $\vartheta=\frac{s}{s_*(r)}\in[0,1]$, the Bernstein
expansion gives the convex combination
\begin{equation}\label{chart:bern}
 \begin{aligned}
 \mathcal M(s)&=(1-\vartheta)^2A_0+2\vartheta(1-\vartheta)A_1+\vartheta^2A_2,\\
 A_0&=\mathcal M(0),\quad
 A_1=\mathcal M(0)+\frac{s_*}{2}\partial_s\mathcal M(0),\quad
 A_2=\mathcal M(s_*).
 \end{aligned}
\end{equation}
Thus it suffices to prove positivity on the cone for each of
the three forms separately. We do this in Subsection~\ref{cert:proof}
by minimizing over the variables unconstrained by $v_1v_2\ge0$.

\begin{lemma}\label{cert:positive}
For each $r>0$, the forms $A_1,A_2$ are strictly positive on
nonzero vectors $\mathbf Y$ with $v_1v_2\ge0$. The same holds for $A_0$
after deleting its zero row and column.
\end{lemma}

\begin{proof}[\indent Step~3.\enspace Conclusion of the proof of Proposition~\ref{chart:bound}]
\phantomsection\label{chart:conclusion}%
For $x\in I\Subset(0,1)$ and $a\in[0,1]$, the parameter $r$
ranges over a compact subset of $(0,\infty)$. By continuity in
$r$ and compactness of the intersection of the cone with the
unit sphere, Lemma~\ref{cert:positive} gives a uniform lower
bound $\gamma_I|\mathbf Y|^2$ for $A_1,A_2$. For $A_0$ the
same argument on the unit sphere in the $\mathbf v$ variables
gives $\gamma_I|\mathbf v|^2$, after decreasing $\gamma_I$ if
necessary. Taking the convex combination \eqref{chart:bern} yields
$\mathbf Y^{\mathsf T}\mathcal M(s)\mathbf Y\ge\gamma_I|\mathbf v|^2$.

For $d\ne0$ and $h=1$, varying $p_*$ with $\mathbf v$ fixed
covers all $p\in\R$. Hence \eqref{chart:complete} yields
\[
 \min_p\mathcal A(x,a;p,z,L)
 \ge\gamma_I rs|\mathbf v|^2
 =\gamma_I r(r^4\pi^2 z^2+\pi^2L^2+d^2).
\]
By \eqref{dir:poly}, $\mathcal A$ exceeds its minimum in $p$
by $3w(p+\Pi)^2$. This proves \eqref{chart:form} for $d\ne0$
and hence, by continuity in the original variables, also for $d=0$.

On the diagonal $w=1$, $H_x=-1$ and $G_a=-3$, so $\Pi=-1$
when $z=L=0$. As $\Pi$ is affine in $z,L$ with smooth
coefficients on $I\times[0,1]$, we have
\[
 |p-1|\le |p+\Pi|+C_I\big(|a-x|+|z|+|L|\big).
\]
Since $w$ and $r$ are bounded away from zero on this set,
\eqref{chart:form} gives \eqref{chart:middle}. Taking
$I=[\frac{\delta}{\pi},1-\frac{\delta}{\pi}]$ yields
\eqref{dir:lower} for every $\ell<\pi$.
\end{proof}

\subsection{Positivity on the cone}\label{cert:proof}

The behavior of $A_2$ as $r\to\infty$ explains the leading
terms of $K_1$ and $P_1$ in \eqref{chart:profiles}. Along
$\alpha=0$ the expansion used in \eqref{chart:region} gives
$s_*(r)=s+O(s^3)$ as $\theta\downarrow0$, so this bound is
asymptotically sharp. Keeping $F_1$ and $\mathfrak m_1$ fixed,
we consider rational profiles with expansions
\[
 K_1=\kappa_0+\frac{\kappa_1}{r}+O(r^{-2}),\quad
 P_1=\frac{p_\infty}{r}+O(r^{-2}).
\]
Since the cone contains the subspace $v_1=0$, positivity of
$A_2$ there is necessary. To compare the $p_*$ and $v_2$ terms
on the same scale, set
\[
 \mathbf Y_r=\left(r\lambda,0,\frac{\mu}{r},\nu\right)^{\mathsf T},
 \quad \mathfrak q_r(\lambda,\mu,\nu)=\mathbf Y_r^{\mathsf T}A_2\mathbf Y_r .
\]
For $\nu=0$ we need the entries governing $p_*v_2$ and $v_2^2$.
By \eqref{chart:entries} and \eqref{chart:complete} these reduce to
\[
 W_2=-2D_{\theta}w-\tfrac12 k,\quad
 R_{22}=(y^2+4s)w+(D_{\theta}+\tau)k .
\]
In the variables $r$ and $\beta=sr^2$, the two differential
operators take the form
\[
 \begin{aligned}
 D_{\alpha}&=\tfrac12(r^3-r)\partial_r
       +\beta(1+r^2)\partial_\beta,\\
 D_{\theta}&=\tfrac12(\beta-1+r^{-2})r\partial_r
       +\beta(\beta-3+r^{-2})\partial_\beta .
 \end{aligned}
\]
We apply these operators before restricting to $s=s_*$, where
$\beta=3+O(r^{-2})$. In particular,
\[
 w=\tfrac34r+O(r^{-1}),\quad
 k=(2+3\kappa_0)r+3\kappa_1+O(r^{-1}),
\]
and the corresponding derivatives satisfy
$D_{\theta}w=\frac34r+O(r^{-1})$ and
$D_{\theta}k=(2+3\kappa_0)r+O(r^{-1})$. With
$\Delta=\kappa_0+\frac16$, we obtain for fixed $\lambda,\mu$
\[
 \mathfrak q_r(\lambda,\mu,0)
 =\frac34(3\lambda-\mu)^2-\Delta\mu(3\lambda-\mu)
    -\frac{3\kappa_1}{r}\lambda\mu+O(r^{-2}).
\]
The limiting form has determinant $-\frac94\Delta^2$.
Its nonnegativity therefore forces $\kappa_0=-\frac16$ within
this class of profiles.

On the null line $3\lambda=\mu$ of the limiting square, the
coupling to $h$ enters at the next order. Evaluating
$H_x=(D_\theta-1)F$ and $G_a=(1+D_\alpha)P$ at $s=s_*$ gives
$H_x=-2+\frac5r+O(r^{-2})$ and
$G_a=6-\frac{18+3p_\infty}{2r}+O(r^{-2})$. Substitution in
\eqref{chart:complete} yields
\[
 r^2(A_2)_{03}=\tfrac34(7-p_\infty)+O(r^{-1}),\quad
 (A_2)_{23}=-\tfrac14(1+3p_\infty)+O(r^{-1}).
\]
Since $r(A_2)_{33}=6+O(r^{-1})$, it follows that
\[
 r\mathfrak q_r\left(\frac{\mu}{3},\mu,\nu\right)
 =-\kappa_1\mu^2+2\left(\frac32-p_\infty\right)\mu\nu+6\nu^2
   +O(r^{-1}).
\]
We choose $p_\infty=\frac32$ to cancel the mixed term and
$\kappa_1=-\frac16$ to make the two diagonal coefficients
positive and reciprocal. These are the leading coefficients
in \eqref{chart:profiles}, since $b=r^{-1}+O(r^{-2})$.

For the profiles in \eqref{chart:profiles}, we now minimize each
form in the unconstrained variables. Since $v_1v_2\ge0$, it will
suffice to prove that all three coefficients of the resulting
quadratic form in $v_1,v_2$ are positive.

\begin{proof}[Proof of Lemma~\ref{cert:positive}]
Fix $j\in\{0,1,2\}$, omitting $p_*$ and the corresponding zero
row and column of $A_0$ when $j=0$. For fixed $v_1,v_2$, the
free variables are $\eta=h$ if $j=0$ and
$\eta=(p_*,h)^{\mathsf T}$ if $j=1,2$. Write
\[
 B_j=A_j[I_j,I_j],\quad I_0=(3),\quad I_1=I_2=(0,3).
\]
For $1\le k\le l\le2$, let
\[
 D^{(j)}_{kl}=\det A_j[(I_j,k),(I_j,l)],
\]
where $k$ and $l$ are appended to the ordered list $I_j$.
Appendix~\ref{cert:section} shows that all nine minors are strictly
positive for $r>0$ by clearing denominators and completing squares
in the four polynomials with coefficients of both signs.

We first use $D^{(j)}_{11}>0$ to justify the minimization.
The restriction to $v_2=0$ has determinant $D^{(j)}_{11}$ and,
in the order $(0,1,3)$, its matrix tends as $r\downarrow0$ to
\[
 \begin{pmatrix}
  \frac{45j}{2}&0&0\\
  0&\frac18&-\frac4{15}\\
  0&-\frac4{15}&\frac32
 \end{pmatrix},
\]
with the first row and column omitted for $j=0$. This follows
by substituting $b=(1+r)^{-1}$ in \eqref{chart:complete} and
\eqref{chart:bern} and taking the constant terms in $r$.
The lower $2\times2$ block has positive diagonal entries and
determinant $\frac{419}{3600}$, so the limit is positive definite.
Since $D^{(j)}_{11}$ never vanishes, the restriction to $v_2=0$
remains positive definite for all $r>0$ by continuity. Setting
$v_1=0$ as well gives $B_j>0$.

The matrix of the minimized form is the Schur complement of
$B_j$ in $A_j$. By the block determinant formula its $(k,l)$ entry
for $k\le l$ is $\frac{D^{(j)}_{kl}}{\det B_j}$, whence
\begin{equation}\label{chart:minors}
 \min_{\eta}\mathbf Y^{\mathsf T}A_j\mathbf Y
 =\frac{D^{(j)}_{11}v_1^2+2D^{(j)}_{12}v_1v_2+D^{(j)}_{22}v_2^2}
       {\det B_j}.
\end{equation}
On the cone $v_1v_2\ge0$ the mixed term is nonnegative, so
the minimum is positive whenever $(v_1,v_2)\ne(0,0)$. If
$v_1=v_2=0$, the form reduces to $\eta^{\mathsf T}B_j\eta$,
which is positive for $\eta\ne0$.
\end{proof}

Together with the Bernstein expansion \eqref{chart:bern}, this
proves the bound in \hyperref[chart:conclusion]{Step~3} and
completes the proof of Proposition~\ref{chart:bound}.

\section{Rigidity and scattering below the ground-state mass}\label{end:section}

Combining the reduction in Section~\ref{red:section} with the
virial inequality of Section~\ref{dir:section}, we first prove
rigidity below $M(Q)$ and then deduce the uniform spacetime
bound of Theorem~\ref{intro:main} by concentration compactness.

\begin{proof}[Proof of Theorem~\ref{intro:rigidity}]
Suppose that $0<M(U)<M(Q)$ and that $U$ has a compact normalized
orbit. By the normalization in Section~\ref{red:section},
$u=c_*U$ solves \eqref{red:eq} on the same maximal lifespan,
satisfies \eqref{red:profile} and has mass
$\ell=c_*^2M(U)\in(0,\pi)$. Proposition~\ref{red:compact}
therefore gives a global solution $v$ of mass $\ell$ whose
orbit is precompact in every $H^k$ modulo translation by a
Lipschitz center.

Since $\mathcal R_\ell\Subset(0,1)^2$, Proposition~\ref{chart:bound}
gives \eqref{dir:lower} throughout $\mathcal R_\ell$. The weights
$H$ and $G$ in \eqref{chart:weights} vanish on the diagonal,
so Proposition~\ref{dir:rigidity} rules out such a solution $v$.
\end{proof}

\subsection{Compactness up to the ground-state mass}

Fix $0<M_c\le M(Q)$ and assume global existence and
\eqref{intro:goal} for every $0<m<M_c$. We use compactness
with $M_c<M(Q)$ to prove Theorem~\ref{intro:main}, which then
allows us to take $M_c=M(Q)$ in Sections~\ref{endpoint:section}
and~\ref{sec:threshold-rigidity}.

To include the endpoint, we must rule out a single highly
modulated profile carrying all the mass. In view of the
restriction on the $L^2$ norm discussed after
Conjecture~\srcnum{DG}{2} in Dodson and Gavrus
\cite[p.~\srcnum{DG}{1768}]{DG}, we record the precise
relation between the gKdV and NLS masses.

\begin{remark}[Mass of an oscillatory profile]\label{rem:osc-mass}
In the Airy decomposition \eqref{ps:linear}, a real profile
$\operatorname{Re}(e^{iy\omega_n^j}\phi^j)$ with
$\omega_n^j\to\infty$ has limiting mass $m_j=\frac12 M(\phi^j)$.
The NLS envelope $v$ in the normalization \eqref{pack:nls} of
Killip~et~al.~\cite{KKSV} has mass $M(v)=M(\phi^j)=2m_j$.
Passing to the standard focusing NLS via
$w=(\frac5{24})^{\frac14}\overline v$ gives
\[
 M(w)=\sqrt{\frac5{24}}\,M(v)=\sqrt{\frac56}\,m_j .
\]
The factor $\sqrt{\frac56}$ thus relates the squared $L^2$ norms.
In the direction considered by Tao~\cite{Tao}, a gKdV bound
below mass $m$ implies an NLS bound below mass
$\sqrt{\frac56}\,m$ in this normalization
\cite[Theorem~\srcnum{KKSV}{1.6} and Remark~\srcnum{KKSV}{1.7}]{KKSV}.

For Lemma~\ref{pack:lemma} we use the NLS bound to control
highly modulated gKdV profiles
\cite[Theorem~\srcnum{KKSV}{4.1}]{KKSV}. Whenever $m_j\le M_c$,
we have $M(w)\le\sqrt{\frac56}\,M_c<M(Q)$, so Dodson's
theorem \cite{DodsonNLS} applies even when $m_j=M_c=M(Q)$.
\end{remark}

Using this estimate, Proposition~\ref{ps:prop} in
Appendix~\ref{app:compactness} establishes compactness modulo
symmetries for sequences of solutions whose masses tend to $M_c$
and whose spacetime norms diverge on both sides of the chosen
times. Taking the same solution throughout yields the following
consequence.

\begin{lemma}\label{lem:critical}
Let $0<M_c\le M(Q)$ and suppose that global existence and
\eqref{intro:goal} hold for every $0<m<M_c$. Let $U$ be a maximal
solution of \eqref{intro:eq} of mass $M_c$ on $I=(T_-,T_+)$.
If $t_j\in I$ satisfy
\[
 \min\big\{\|U\|_{\mathcal S((T_-,t_j])},
           \|U\|_{\mathcal S([t_j,T_+))}\big\}\longrightarrow\infty ,
\]
then, along a subsequence, $T_{\lambda_j,z_j}U(t_j)\to f$
strongly in $L^2$ for some $\lambda_j>0$ and $z_j\in\R$.
The maximal solution with datum $f$ at time zero has two singular
ends. In particular, these conclusions hold whenever $t_j$
approaches a singular end of $U$.
\end{lemma}

\begin{proof}
Apply Proposition~\ref{ps:prop} with $U_j=U$ for all $j$.
If $t_j$ approaches a singular end, the norm from $t_j$ to
that end is infinite, while the norm between any fixed interior
time and $t_j$ tends to infinity by exhaustion.
\end{proof}

When both ends are singular, Lemma~\ref{lem:critical} applies
to every sequence of times. To normalize the entire orbit
with a single choice of scale and center, we use intervals of
least radius containing half the mass.

\begin{lemma}\label{end:compact}
Assume, as in Lemma~\ref{lem:critical}, global existence and
\eqref{intro:goal} below $M_c$. A maximal solution $U$ of
\eqref{intro:eq} with $M(U)=M_c$
has two singular ends if and only if it is almost periodic
modulo symmetries. In this case one may take $\lambda(t)$ to be
the least radius of an interval containing half the mass and
$z(t)$ to be any corresponding center.
\end{lemma}

\begin{proof}
Suppose both ends are singular. For $f\in L^2$ of mass $M_c$,
set
\[
 F_f(r)=\sup_{y\in\R}\int_{y-r}^{y+r}|f(x)|^2\,dx, \quad r\ge0 .
\]
The integral depends continuously on $r$, uniformly in $y$,
by absolute continuity of the Lebesgue integral. Hence $F_f$
is continuous.
Since $F_f(0)=0$ and $F_f(r)\to M_c$ as $r\to\infty$, there is
a least $r(f)>0$ with $F_f(r(f))=\frac{M_c}{2}$. At this radius
the integral is continuous in $y$ and vanishes as $|y|\to\infty$,
so the supremum is attained. Set $\lambda(t)=r(U(t))$ and choose
any maximizing center $z(t)$.

Given any sequence of times $t_j$ in the lifespan of $U$,
Lemma~\ref{lem:critical} yields a subsequence along which
$f_j=T_{h_j,x_j}U(t_j)\to f$ in $L^2$. A change of variables
shows that
\[
 R_j:=r(f_j)=\frac{\lambda(t_j)}{h_j},\quad
 Y_j:=\frac{z(t_j)-x_j}{h_j}
\]
are the minimal radius and a corresponding center for $f_j$.
Since $|f_j|^2\to|f|^2$ in $L^1$, uniform absolute
continuity gives $\inf_j R_j>0$. By tightness, a fixed bounded
interval contains more than half the mass of every $f_j$.
This bounds $R_j$ from above and forces each interval
$[Y_j-R_j,Y_j+R_j]$ to meet the fixed interval, so $Y_j$ is
bounded as well. After passing to a further subsequence,
$(R_j,Y_j)\to(R,Y)$ with $R>0$. Strong continuity of translations
and dilations now gives
\[
 T_{\lambda(t_j),z(t_j)}U(t_j)=T_{R_j,Y_j}f_j\longrightarrow T_{R,Y}f
 \quad\text{in }L^2,
\]
proving precompactness of the normalized orbit.

Conversely, suppose the normalized orbit is precompact and
the forward end is nonsingular. Then $T_+=\infty$ by the
continuation criterion, and along some sequence $t_j\to\infty$
we have $T_{\lambda_j,z_j}U(t_j)\to f$ in $L^2$. Let $V$ solve
\eqref{intro:eq} with $V(0)=f$ on a short interval $[0,\delta]$.
By Lemma~\ref{red:stab}, $T_{\lambda_j,z_j}U(t_j+\lambda_j^3s)$
converges to $V(s)$ in $\mathcal X([0,\delta])$. Since
$M(f)=M_c>0$, scale invariance gives
\[
 0<\|V\|_{\mathcal S([0,\delta])}
 =\lim_{j\to\infty}\|U\|_{\mathcal S([t_j,t_j+\lambda_j^3\delta])}
 \le\lim_{j\to\infty}\|U\|_{\mathcal S([t_j,\infty))}=0 ,
\]
where the last limit follows by dominated convergence. The
same contradiction on $[-\delta,0]$ excludes a nonsingular
backward end.
\end{proof}

\subsection{The uniform spacetime bound}

By Lemma~\ref{end:compact} and Theorem~\ref{intro:rigidity},
it suffices to show that failure of the uniform bound would
produce a nonzero solution below $M(Q)$ with two singular ends.
For this reduction we follow
Killip~et~al.~\cite[Theorem~\srcnum{KKSV}{1.11}]{KKSV}.

\begin{proof}[Proof of Theorem~\ref{intro:main}]
Fix $0<m<M(Q)$. As in \cite[(\srcnum{KKSV}{13})]{KKSV}, set
\[
 C_{\mathrm{sc}}(a)=\sup\big\{\|U\|_{\mathcal S(I_U)}\mid M(U)\le a\big\},
  \quad a\ge0 ,
\]
where the supremum is over maximal solutions $U$ with lifespan
$I_U$. By the continuation criterion
\cite[Theorem~\srcnum{KKSV}{1.3}]{KKSV}, finiteness of
$C_{\mathrm{sc}}(a)$ implies global existence for all data of
mass at most $a$.

Suppose $C_{\mathrm{sc}}(m)=\infty$. Stability about the zero
solution (Lemma~\ref{red:stab}) gives $C_{\mathrm{sc}}(a)<\infty$
for small $a$. Hence, by monotonicity,
\[
 M_c=\sup\{a\mid C_{\mathrm{sc}}(a)<\infty\}\in(0,m], \quad
 C_{\mathrm{sc}}(a)<\infty\quad(0\le a<M_c).
\]

For $a_n=\min\{m,M_c+\frac1n\}$ we have $C_{\mathrm{sc}}(a_n)=\infty$.
By exhaustion we can choose maximal solutions $U_n$ of mass at
most $a_n$ and compact intervals $[p_n,q_n]\subset I_{U_n}$
such that $\|U_n\|_{\mathcal S([p_n,q_n])}>2n$. For each
$0<a<M_c$, finiteness of $C_{\mathrm{sc}}(a)$ forces $M(U_n)>a$
for all large $n$, so $M(U_n)\to M_c$.

On $[p_n,q_n]$ the spacetime norm is finite, so the norms on
$[p_n,t]$ and $[t,q_n]$ depend continuously on $t$ by dominated
convergence. They agree at some $t_n\in(p_n,q_n)$, and
\eqref{red:subdivision} gives
\[
 \|U_n\|_{\mathcal S([p_n,t_n])}
 =\|U_n\|_{\mathcal S([t_n,q_n])}
 \ge 2^{-\frac15}\|U_n\|_{\mathcal S([p_n,q_n])}>n .
\]
Proposition~\ref{ps:prop} therefore yields a solution of mass
$M_c$ with two singular ends. Its normalized orbit is precompact
by Lemma~\ref{end:compact}, contradicting
Theorem~\ref{intro:rigidity} since $0<M_c<M(Q)$.

We conclude that $C_{\mathrm{sc}}(m)<\infty$, proving global
existence and \eqref{intro:goal}. Uniqueness follows from the
local theory, while Lemma~\ref{red:stab} on $\R$ yields continuous
dependence in $\mathcal X(\R)$. To identify the scattering states,
we use Duhamel's formula, unitarity and
\eqref{red:linear}--\eqref{red:prod} to obtain, for $t_1<t_2$,
\begin{equation}\label{intro:duhamelbound}
 \begin{aligned}
 &\|\mathcal U(-t_2)U(t_2)-\mathcal U(-t_1)U(t_1)\|_2\\
 & \quad=\left\|\int_{t_1}^{t_2}\mathcal U(-s)
            \partial_x\big(U(s)^5\big)\,ds\right\|_2
 \lesssim\|U\|_{\mathcal S([t_1,t_2])}^5 .
 \end{aligned}
\end{equation}
By \eqref{intro:goal} and dominated convergence, the right-hand
side tends to zero as $t_1,t_2$ tend to the same end of $\R$.
Hence $\mathcal U(-t)U(t)$ converges strongly in $L^2$ at each
end, and unitarity identifies the limits $U_\pm$ as the unique
scattering states.
\end{proof}

Together with Dodson's defocusing result \cite{DodsonKdV},
Theorem~\ref{intro:main} settles Conjecture~\srcnum{KKSV}{1.4}
of \mbox{Killip~et~al.}~\cite{KKSV} for both signs.

\begin{corollary}[The two signs of the nonlinearity]\label{end:both}
Consider
\[
 U_t+U_{xxx}+\kappa\,\partial_x(U^5)=0, \quad U(t_0)=U_0, \quad
 \kappa\in\{-1,1\}.
\]
Fix $m>0$, with $m<M(Q)$ if $\kappa=1$. For either sign, every
real datum $U_0\in L^2(\R)$ with $M(U_0)\le m$ gives a unique global strong
solution that scatters in both time directions and satisfies
$\|U\|_{\mathcal S(\R)}\le C_{\mathrm{sc}}^{(\kappa)}(m)<\infty$.
\end{corollary}
\begin{proof}
The case $\kappa=1$ follows from Theorem~\ref{intro:main}.
For $\kappa=-1$, we extend Dodson's spacetime bound $B=B(a)$
at each fixed mass $a>0$ to a uniform bound over $[0,m]$.
Indeed, for any datum $f$ of mass $b>0$,
\[
 M\big(\sqrt{\frac{a}{b}}\,f\big)=a, \quad
 \big\|f-\sqrt{\frac{a}{b}}\,f\big\|_2=|\sqrt b-\sqrt a| .
\]
Applying Lemma~\ref{red:stab} with $\kappa=-1$ to the solution
with datum $\sqrt{\frac{a}{b}}\,f$, we obtain a global solution
with datum $f$ and spacetime norm at most $B+C_{\mathrm{st}}(B)\eta(B)$
whenever $|\sqrt b-\sqrt a|<\eta(B)$. Small-data theory gives
a uniform bound near zero, so a finite subcover of $[0,m]$ yields
$C_{\mathrm{sc}}^{(-1)}(m)<\infty$. Since
\eqref{intro:duhamelbound} is unchanged by the sign of the
nonlinearity, the same Cauchy argument gives scattering.
\end{proof}

\section{Forward scattering at minimal mass and in the exit regime}
\label{endpoint:section}

If $S$ failed to scatter forward, Lemma~\ref{end:compact}
would give a compact normalized orbit. Since $E(S)>0$,
Proposition~\ref{endpoint:decay} would then force the mass
to the left of $Y(t)-R$ to be $o(R^{-2})$ uniformly in time.
At a fixed small positive time, however, the asymptotics of
Combet and Martel give a leading term $cR^{-2}$ with $c>0$.
This contradiction proves forward scattering of $S$, from
which scattering in the exit regime follows by stability.

\subsection{Motion of the center and exterior regularity}

Let $u\in \mathcal C((T_-,\infty);H^1)$ be a maximal solution of
\eqref{red:eq} with a compact normalized orbit and
\begin{equation}\label{endpoint:norm}
 M(u)=\mathcal E(u)=\pi, \quad
 \mathcal E(u)=\int_{\R}(4u_\xi^2-u^6)\,d\xi .
\end{equation}
We allow $T_-=-\infty$. To control the exceptional steps in
\eqref{eq:step-drift}, we choose a center that advances by
a fixed fraction of the width whenever the normalized profile
of $c_*^{-1}u$ is sufficiently close to $\OO$. The construction
uses only $L^2$ compactness.

For $f\in L^2$ of mass $M(Q)$, define the cumulative mass of
$c_*f$ and its quantile function by
\[
 \theta_f(\xi)=c_*^2\int_{-\infty}^{\xi}|f(\zeta)|^2\,d\zeta,
 \quad \eta_f(q)=\inf\{\xi:\theta_f(\xi)\ge q\}
 \quad(0<q<\pi).
\]
Choose $0\le\phi\in\mathcal C_c^\infty(0,\pi)$ symmetric about
$\frac\pi2$ with $\int_0^\pi\phi(s)\,ds=1$ and set
$P_\phi(q)=\int_0^q\phi(s)\,ds$. Averaging the interior
quantiles gives the center
\[
 Y_*(f)=\int_0^\pi\phi(q)\eta_f(q)\,dq
 =\int_{\R}\big(\mathbf1_{\{\xi>0\}}-P_\phi(\theta_f(\xi))\big)\,d\xi .
\]
The second equality follows by Fubini since $\eta_f(q)\le\xi$
if and only if $q\le\theta_f(\xi)$. Convergence in $L^2$ at fixed
mass gives uniform convergence of $\theta_f$ and a common bound
on the support of the second integrand, since $\phi$ is supported
away from $0,\pi$. Thus $Y_*$ is continuous, and a change of
variables gives
\[
 Y_*(T_{\lambda,z}f)=\frac{Y_*(f)-z}{\lambda}.
\]

Let $V$ be a maximal solution of \eqref{intro:eq} of mass
$M(Q)$ with a compact normalized orbit on $I$. Choose $\lambda,z$
as in Lemma~\ref{lem:local-motion} and let $\mathcal K$ be the
compact closure of the profiles $\widetilde V(t)=T_{\lambda(t),z(t)}V(t)$
in $L^2$. The center $Y(t)=Y_*(V(t))$ satisfies
$|Y(t)-z(t)|=\lambda(t)|Y_*(\widetilde V(t))|\lesssim\lambda(t)$,
so recentering at $Y$ preserves precompactness.

For $f\in\mathcal K$ let $V_f$ solve \eqref{intro:eq} with
$V_f(0)=f$. By the local theory on $\mathcal K$, we can fix
$0<h\le\delta$ as in Lemma~\ref{lem:local-motion} so that
$\Delta(f)=Y_*(V_f(h))-Y_*(f)$ is well defined and continuous
on $\mathcal K$. Since $\OO$ is closed by properness and
$\Delta(\pm Q_c(\cdot-y))=ch>0$, compactness gives $\nu>0$ with
$\Delta\ge2\nu$ on $\mathcal K\cap\OO$. If the intersection is
empty, any $\nu>0$ will do. Define the exceptional set by
\[
 E_\nu=\{t\in I:\Delta(\widetilde V(t))\le\nu\}.
\]
By continuity, $E_\nu$ is relatively closed in $I$ and
\begin{equation}\label{eq:exceptional-profiles}
 \overline{\{\widetilde V(t):t\in E_\nu\}}^{L^2}
 \subset\{f\in\mathcal K:\Delta(f)\le\nu\}
 \subset\mathcal K\setminus\OO .
\end{equation}
The covariance of $Y_*$ and scaling of the equation give
\[
 Y(t+h\lambda(t)^3)-Y(t)=\lambda(t)\Delta(\widetilde V(t)).
\]
Thus \eqref{eq:step-drift} applies to $V$ with this center and
$E=E_\nu$. In Section~\ref{sec:threshold-rigidity} we shall combine
\eqref{eq:exceptional-profiles} with Lemma~\ref{lem:time-selection}
to recover finite energy.

For $u$ satisfying \eqref{endpoint:norm}, we take $V=c_*^{-1}u$
with the same scale $\lambda$ and center $z$. Thus
\[
 Y(t)=Y_*(c_*^{-1}u(t)),\quad
 \theta(t,\xi)=\theta_{V(t)}(\xi)
 =\int_{-\infty}^{\xi}u(t,\zeta)^2\,d\zeta .
\]
Finite energy forces every limit of $\widetilde V(t)$ along
$\lambda(t)\to0$ to lie in $\OO$, ruling out exceptional steps
at small scales by \eqref{eq:exceptional-profiles}.

\begin{lemma}\label{endpoint:motion}
For $u$ as above, the spatial scale $\lambda$ is bounded above
and there exist $c,C>0$ such that
\begin{equation}\label{endpoint:displacement}
 Y(q)-Y(p)\ge c\mathcal J_u(p,q)-C(1+q-p)
 \quad(T_-<p<q).
\end{equation}
Moreover, for every integer $k\ge1$ we have
$u\in\mathcal C((T_-,\infty);H^k)$, and there exists $R_k<\infty$
such that
\[
 \sup_{t>T_-}\|u(t)\|_{H^k(|\xi-Y(t)|>R_k)}<\infty .
\]
\end{lemma}

\begin{proof}
To control the sum in \eqref{eq:step-drift}, we show that
$\lambda$ is bounded away from zero on $E_\nu$. We use the
equality case of the sharp Gagliardo--Nirenberg inequality
in the normalization of \eqref{intro:eq},
\begin{equation}\label{eq:zero-soliton}
 f\in H^1(\R;\R),\quad M(f)=M(Q),\quad E(f)=0
 \quad\Longrightarrow\quad f\in\OO .
\end{equation}
Indeed, $f$ minimizes the energy at fixed mass and satisfies
$f''+f^5=cf$ for some $c\in\R$. Pairing with $f$ and using
$\|f\|_6^6=3\|f'\|_2^2$ yields $cM(Q)=2\|f'\|_2^2>0$.
Since $f\in H^2$ by the equation, $f$ and $f'$ vanish at
infinity, and integration against $f'$ gives
$(f')^2=cf^2-\frac13 f^6$. At a maximum point $x_0$ of $|f|$
we have $f'(x_0)=0$ and $|f(x_0)|=(3c)^{\frac14}$, so
uniqueness for the profile equation gives $f=\pm Q_c(\cdot-x_0)$.

Suppose now that $t_n\in E_\nu$ and $\lambda_n=\lambda(t_n)\to0$.
By compactness, after passing to a subsequence we have
$f_n=\widetilde V(t_n)\to f$ in $L^2$ with $M(f)=M(Q)$.
Since $\mathcal E(u)=8c_*^2 E(V)$,
\[
 E(f_n)=\lambda_n^2 E(V)=\frac{\pi\lambda_n^2}{8c_*^2}\longrightarrow0.
\]
To pass to the limit in the nonlinear term, we first bound
$f_n$ in $H^1$. Choose $g\in\mathcal C_c^\infty(\R)$ sufficiently
close to $f$ in $L^2$. For all large $n$ the Gagliardo--Nirenberg
inequality gives
\[
 \|f_n\|_6^6
 \le 32\|g\|_6^6+C\|f_n-g\|_2^4\|f_n'-g'\|_2^2
 \le C_g+\|f_n'\|_2^2 .
\]
Together with $3\|f_n'\|_2^2=6E(f_n)+\|f_n\|_6^6$, this gives
the required bound. Passing to a further subsequence, we have
$f_n\rightharpoonup f$ in $H^1$ and, by interpolation,
$f_n\to f$ in $L^6$. The sharp inequality at mass $M(Q)$ and
weak lower semicontinuity now yield
\[
 0\le E(f)\le\liminf_{n\to\infty}E(f_n)=0.
\]
Hence $f\in\OO$ by \eqref{eq:zero-soliton}, contradicting
\eqref{eq:exceptional-profiles}.

Thus $\lambda\ge\lambda_*>0$ on $E_\nu$. For the $m$ full
steps in $[p,q]$ defined in Lemma~\ref{lem:local-motion}\textup{(ii)},
we use $t_{i+1}-t_i=h\lambda(t_i)^3$ to obtain
\[
 \sum_{\substack{0\le i<m\\t_i\in E_\nu}}\lambda(t_i)
 \le\frac{1}{\lambda_*^2}
 \sum_{\substack{0\le i<m\\t_i\in E_\nu}}\lambda(t_i)^3
 \le\frac{q-p}{h\lambda_*^2}.
\]
Substituting into \eqref{eq:step-drift} and using
$\mathcal J_u=c_*^6\mathcal J_V$ gives
\begin{equation}\label{endpoint:step-bound}
 Y(q)-Y(p)\ge c\mathcal J_u(p,q)-C\big(\lambda(q)+q-p\big).
\end{equation}

Although the error still depends on $\lambda(q)$, this estimate
already implies \eqref{eq:two-sided-drift} at every $t_0>T_-$.
Since $\lambda^3$ is Lipschitz and the normalized profiles
centered at $Y$ are precompact, the regularity criterion in
Subsection~\ref{sec:select} gives, uniformly in $p>T_-$,
\[
 \|u(p)\|_{H^k}\le C_k(1+\lambda(p)^{-1})^{C_k}.
\]
Persistence of regularity then gives
$u\in\mathcal C((T_-,\infty);H^k)$.

The resulting $H^2$ bound is uniform whenever $\lambda(p)\ge1$
and suffices to rule out arbitrarily large scales. Indeed, if
$\lambda(p_j)\to\infty$, Fourier tightness of the normalized
profiles gives $\|\mathbf1_{|\zeta|>\rho}\widehat u(p_j,\zeta)\|_2\to0$
for each $\rho>0$, as in the proof of Proposition~\ref{red:compact}.
By \eqref{endpoint:norm} and the uniform $H^2$ bound along
this sequence,
\[
 \frac{\pi}{4}\le\|u_\xi(p_j)\|_2^2
 \le\pi\rho^2+
 \|\mathbf1_{|\zeta|>\rho}\widehat u(p_j,\zeta)\|_2
 \|u_{\xi\xi}(p_j)\|_2
 =\pi\rho^2+o_j(1),
\]
which is impossible for small $\rho$. Thus $\sup_t\lambda(t)<\infty$,
and \eqref{endpoint:step-bound} reduces to
\eqref{endpoint:displacement}. With this uniform upper bound,
part~1 of Corollary~\ref{cor:cone-reg} applied in both time
directions as in Subsection~\ref{sec:select} gives the exterior
estimate with $R_k=C_k(1+\sup_t\lambda(t))$.
\end{proof}

\subsection{The endpoint virial identity and decay on the left}

At mass $\pi$ we take $\delta=0$ in \eqref{dir:coordinates}
and set $Z=0$ wherever $x=0$ or $1$ before defining $a$.
The factor $\cot(\pi x)$ is now singular at both ends of the
mass interval. To extend \eqref{dir:virial} across these
endpoints, we use the exterior regularity in
Lemma~\ref{endpoint:motion} to control the flux.

\begin{lemma}\label{endpoint:flux}
We have $0\le x,a\le1$ and $\int_{\R}Z(t,\xi)^2\,d\xi=\pi$.
For the left tail set $I_\xi=(-\infty,\xi]$ and $(\mu,e)=(x,a)$,
and for the right tail set $I_\xi=[\xi,\infty)$ and
$(\mu,e)=(1-x,1-a)$. For $0<\mu\le\frac12$, we have
\begin{equation}\label{endpoint:H}
 |H(x,a)|\le C\sqrt{\mu(\mu+e)}\le C'\sqrt \mu, \quad
 |\Phi(t,\xi)|\le C_B \mu^{\frac{5}{8}}
\end{equation}
provided $\|u(t)\|_{H^4(I_\xi)}\le B$. The estimate for $H$
is independent of $B$. Upon extending $H,\Phi,\mathcal B$ by
zero wherever $x=0$ or $x=1$, we have $\mathcal B\ge0$, and
\eqref{dir:virial} holds in integrated form on every compact
time interval against any smooth compactly supported spatial
cutoff.
\end{lemma}

\begin{proof}
By \eqref{endpoint:norm}, $0\le x\le1$. On either half-line
$I_\xi$ we have $\|u(t)\|_{L^2(I_\xi)}=(\pi\mu)^{\frac12}$.
If $\|u(t)\|_{H^4(I_\xi)}\le B$, the Gagliardo--Nirenberg
inequalities give
\begin{equation}\label{endpoint:gn}
 |\partial_\xi^j u(t,\xi)|\lesssim_B \mu^{\frac{7-2j}{16}}
 \quad(0\le j\le3), \quad
 \int_{I_\xi}u_\zeta(t,\zeta)^2\,d\zeta\lesssim_B \mu^{\frac{3}{4}}.
\end{equation}
The exponents of $\|\partial_\xi^4 u\|_{L^2(I_\xi)}$ in the
bounds for $\|\partial_\xi^j u\|_{L^\infty(I_\xi)}$ and
$\|u_\xi\|_{L^2(I_\xi)}$ are $\frac{2j+1}{8}$ and $\frac14$,
respectively. To apply these inequalities, identify $I_\xi$
with $[0,\infty)$ and extend the
resulting function $f$ to $r<0$ by $\sum_{i=1}^4 c_i f(-ir)$,
where $\sum_{i=1}^4 c_i(-i)^j=1$ for $0\le j\le3$. This matches the traces
through order three and controls the extension in $L^2$ and
$H^4$ by the corresponding half-line norms.

Since $|\cot\theta|\lesssim\mu^{-1}$, \eqref{endpoint:gn} gives
$|u^4\cot\theta|\lesssim_B\mu^{\frac34}$. On compact time
intervals Lemma~\ref{endpoint:motion} bounds the full $H^4$
norm, so both boundary terms vanish upon integrating
\eqref{dir:energy} over an exhaustion of $\{0<x<1\}$. As
$u,u_\xi$ vanish almost everywhere outside this interval,
\eqref{endpoint:norm} yields $\int_{\R}Z(t,\xi)^2\,d\xi=\pi$ and hence
$0\le a\le1$.

For the flux estimate only the half-line bound is needed.
Integrating \eqref{dir:energy} from the corresponding end gives
\[
 \pi e=\int_{I_\xi} Z(t,\zeta)^2\,d\zeta
 \le4\int_{I_\xi}u_\zeta(t,\zeta)^2\,d\zeta+|u^4\cot\theta|
 \lesssim_B\mu^{\frac34}.
\]
Applying \eqref{endpoint:gn} to $Z=2u_\xi-u^3\cot\theta$ and
$Z_\xi=2u_{\xi\xi}+(1+\cot^2\theta)u^5-3(\cot\theta)u^2u_\xi$
yields
\[
 |Z|\lesssim_B \mu^{\frac{5}{16}}, \quad |Z_\xi|\lesssim_B \mu^{\frac{3}{16}},
  \quad |L|\lesssim_B \mu^{\frac{3}{4}}, \quad I_u\lesssim_B \mu^{\frac{7}{4}}.
\]

To estimate the weights, we express $r$ in terms of the two
tail integrals. At either end,
\[
 r^{-2}=1-\psi+\frac{\psi e}{\mu}\asymp \mu^2+\frac{e}{\mu},
  \quad \psi=\pi\mu\cot(\pi\mu).
\]
Indeed, $1-\psi\asymp\mu^2$ and $\psi\ge\frac\pi4$ for
$\mu\le\frac14$, while both sides are comparable to one for
$\frac14\le\mu\le\frac12$. We claim that
\[
 \begin{aligned}
 |H|&\lesssim \mu(1+r^{-1}),& |G|&\lesssim \mu(1+r^{-3}),&
 |H_x|+|G_a|&\lesssim 1+r^{-1},\\
 |w|&\lesssim r,& |K|&\lesssim\frac{r}{\mu},&
 |\mathfrak m|&\lesssim\frac{r^3}{\mu}.
 \end{aligned}
\]
To verify these estimates, note that
$|d|=\pi|e-\mu|\lesssim\mu(1+r^{-2})$ by the formula for $r^{-2}$
and $d^2\lesssim\min(1,r^{-2})$ by \eqref{chart:region}.
The bounds $|d|r^2\lesssim r\lesssim\mu^{-1}$ and
$|\cot\theta|\lesssim\mu^{-1}$ control $K$ and $\mathfrak m$ in
\eqref{chart:weights}. For $H$ and $G$ we use
\[
 F_0=O(\min(r,1)),\quad F_1=O(\min(r^5,r)),\quad
 P_0=O(\min(r^{-1},r^{-2})),\quad P_1=O(\min(r^3,r^{-1}))
\]
with the same bounds after applying $r\partial_r$. Differentiating
$dF$ and $dP$ gives
\[
 w=F+2sF_1+y\partial_yF,\quad
 H_x=-F-2sF_1-(yr^{-2}+s)\partial_y F,\quad
 G_a=P+2sP_1+y\partial_yP .
\]
The asserted bounds follow from
$\partial_y=-\frac12r^3\partial_r$ and the cancellation
$F_0+y\partial_yF_0=r$. In particular,
$|H|\lesssim\mu(1+r^{-1})\lesssim\sqrt{\mu(\mu+e)}$
independently of $B$.

The term $\mathfrak m Z^4$ in \eqref{dir:flux} requires a
sharper bound on $Z$ when $r$ is large. Combining the formula
for $r^{-2}$ with $e\lesssim_B\mu^{\frac34}$ gives
\[
 \eta_*=r\mu^{-\frac18}, \quad 1\lesssim_B\eta_*\lesssim \mu^{-\frac98},
  \quad e\lesssim\frac{\mu}{r^2}=\mu^{\frac34}\eta_*^{-2}.
\]
We exploit the factor $\eta_*^{-2}$ in
$\int_{I_\xi}Z(t,\zeta)^2\,d\zeta=\pi e$ by interpolating with a
bound for $Z_{\xi\xi}$. Writing $c=\cot\theta$, we have
\[
 Z_{\xi\xi}=2u_{\xi\xi\xi}-2c(1+c^2)u^7
 +8(1+c^2)u^4u_\xi-6cu u_\xi^2-3cu^2u_{\xi\xi}.
\]
By \eqref{endpoint:gn} each term is $O_B(\mu^{\frac1{16}})$
on the whole half-line, since the tail mass decreases toward
the end. If $\mu$ vanishes at a finite point, $Z$ and $Z_\xi$
tend to zero there by the preceding bounds. The zero extension
therefore satisfies the same bound on the weak second derivative.
Applying the Gagliardo--Nirenberg inequalities on $I_\xi$
and using $\|Z\|_{L^2(I_\xi)}=(\pi e)^{\frac12}$, we obtain
\[
 \begin{aligned}
 |Z|&\lesssim\|Z\|_{L^2(I_\xi)}^{\frac45}
              \|Z_{\xi\xi}\|_{L^\infty(I_\xi)}^{\frac15}
     \lesssim_B\mu^{\frac5{16}}\eta_*^{-\frac45},\\
 |Z_\xi|&\lesssim\|Z\|_{L^2(I_\xi)}^{\frac25}
                 \|Z_{\xi\xi}\|_{L^\infty(I_\xi)}^{\frac35}
     \lesssim_B\mu^{\frac3{16}}\eta_*^{-\frac25}.
 \end{aligned}
\]
Since $L=\frac{uZ}{\pi}$ and $r=\mu^{\frac18}\eta_*$, these
estimates yield
\[
 |L|\lesssim_B \mu^{\frac{3}{4}}\eta_*^{-\frac{4}{5}}, \quad
 r|ZZ_\xi|+\frac{r^3}{\mu}Z^4\lesssim_B \mu^{\frac{5}{8}}\eta_*^{-\frac{1}{5}},
  \quad
 \frac{r}{\mu} L^2\lesssim_B \mu^{\frac{5}{8}}\eta_*^{-\frac{3}{5}}.
\]
Substituting in \eqref{dir:flux} and using $D\lesssim\mu^{-2}$,
we obtain
\[
 \begin{aligned}
 |\Phi|
 &\lesssim r|ZZ_\xi|+\mu(1+r^{-3})+
 (1+r^{-1})(|L|+\mu^{-1}I_u)
 +\mu^{-1}(rL^2+r^3 Z^4)\\
 &\lesssim_B \mu^{\frac58}\left(1+\eta_*^{-\frac15}+\eta_*^{-\frac35}\right)
 \lesssim_B \mu^{\frac58}.
 \end{aligned}
\]
This proves \eqref{endpoint:H}.

It remains to justify the integrated identity at $x=0,1$.
On $0<x<1$, integration of \eqref{dir:energy} gives
\[
 \alpha(t,\xi)=\int_{-\infty}^{\xi}
 \bigl(4u_\zeta(t,\zeta)^2-u(t,\zeta)^6\bigr)\,d\zeta
 -u(t,\xi)^4\cot\theta(t,\xi) .
\]
This expression is differentiable in time, and the weights are
smooth up to $a=0,1$ for $0<x<1$. Thus the proof of
\eqref{dir:virial} applies there with $\delta=0$. As in the
proof of Proposition~\ref{dir:rigidity}, homogenizing
\eqref{chart:form} gives $\mathcal B\ge0$ even at zeros of $u$.

Fix $[t_1,t_2]\Subset(T_-,\infty)$ and
$0\le\chi\in\mathcal C_c^\infty(\R)$. To cut off in the mass
coordinate, choose a smooth nondecreasing function $\vartheta$
equal to zero on $(-\infty,1]$ and to one on $[2,\infty)$.
For $0<\epsilon<\frac14$, set
\[
 \mu=\min(x,1-x),\quad
 \vartheta_\epsilon(x)=\vartheta\left(\frac{x}{\epsilon}\right)
                     \vartheta\left(\frac{1-x}{\epsilon}\right).
\]
Testing \eqref{dir:virial} against $\chi(\xi)\vartheta_\epsilon(x)$
and integrating by parts produces the error
\[
 \int_{t_1}^{t_2}\!\int_{\R}
 \chi\vartheta_\epsilon'(x)\big(\Phi x_\xi-4\pi H x_t\big)\,d\xi\,dt .
\]
Let $B$ bound $\|u(t)\|_{H^4}$ on $[t_1,t_2]$.
By \eqref{dir:conservation} and \eqref{endpoint:gn},
$|x_t|\lesssim_B\mu^{\frac58}$. Since
$|\vartheta_\epsilon'|\lesssim\epsilon^{-1}
\mathbf1_{\{\epsilon\le\mu\le2\epsilon\}}$, \eqref{endpoint:H}
gives, uniformly in time,
\[
 \begin{aligned}
 |H\vartheta_\epsilon'(x)x_t|&\lesssim_B\epsilon^{\frac18},\\
 \int_{\R}|\Phi\vartheta_\epsilon'(x)|x_\xi\,d\xi
 &\lesssim_B\epsilon^{-\frac38}
 \int_{\{\xi:\,\epsilon\le\mu(t,\xi)\le2\epsilon\}}x_\xi\,d\xi
 \lesssim_B\epsilon^{\frac58}.
 \end{aligned}
\]
The last inequality uses monotonicity of $x$ in $\xi$. Both
errors thus vanish as $\epsilon\downarrow0$. Monotone convergence
for $\chi\vartheta_\epsilon(x)\mathcal B$ and dominated convergence
for the other terms yield
\[
 \int_{t_1}^{t_2}\!\int_{\R}\chi\mathcal B\,d\xi\,dt
 =4\pi\left[\int_{\R}\chi H\,d\xi\right]_{t=t_1}^{t=t_2}
 +\int_{t_1}^{t_2}\!\int_{\R}\chi'\Phi\,d\xi\,dt .
\]
The general case follows by writing the cutoff as a difference
of two nonnegative cutoffs.
\end{proof}

The coercivity in \eqref{chart:middle} degenerates as $x$
approaches $0$ or $1$. To obtain a uniform positive lower bound
for the integral of $\mathcal B$, we restrict the estimate to
the interval carrying the middle half of the mass.

\begin{lemma}\label{endpoint:bulk}
Put $\mathcal I=[\frac14,\frac34]$ and
$J_t=\{\xi:x(t,\xi)\in\mathcal I\}$. Then
\begin{equation}\label{endpoint:middle}
 \int_{J_t}\mathcal B(t,\xi)\,d\xi
 \gtrsim \min\{1,|J_t|^{-2}\}.
\end{equation}
In particular, the integral has a positive lower bound
independent of $t$.
\end{lemma}

\begin{proof}
On $J_t$, \eqref{chart:middle} and \eqref{dir:extended} imply
$\mathcal B\gtrsim u^2(a-x)^2+Z^6$. Let $K_t=a(t,J_t)$ be the
image of $J_t$ under $a(t,\cdot)$ and put $\rho=|K_t|$.
As $x$ traverses $\mathcal I$, $a$ stays in the interval $K_t$,
so $|a-x|\ge\dist(x,K_t)$. Using
$\pi x_\xi=u^2$ and $\pi a_\xi=Z^2$, we obtain
\[
 \int_{J_t}u^2(a-x)^2\,d\xi
 \ge\pi\int_{\mathcal I}\dist(s,K_t)^2\,ds
 \ge\frac{\pi}{12}\left(\frac12-\rho\right)_+^3,
  \quad
 \int_{J_t} Z^6\,d\xi\ge\frac{(\pi\rho)^3}{|J_t|^2}.
\]
For the first estimate, the portions of $\mathcal I$ to the
left and right of $K_t$ have total length at least
$(\frac12-\rho)_+$. Each portion of length $b$ contributes at
least $\frac{b^3}{3}$, so the bound follows by convexity.
The second estimate follows from H\"older's inequality and
$\int_{J_t}Z^2\,d\xi=\pi\rho$. Using the first bound for
$\rho\le\frac14$ and the second for $\rho>\frac14$ proves
\eqref{endpoint:middle}.

By tightness and Lemma~\ref{endpoint:motion}, an interval of
fixed length centered at $Y(t)$ contains more than three
quarters of the mass for every $t$. It therefore contains $J_t$,
so $|J_t|$ is uniformly bounded.
\end{proof}

The lower bound in Lemma~\ref{endpoint:bulk} forces $Y$ to
advance to the right. This allows us to estimate the mass on
the left by integrating the local mass law on a widening strip
behind the center. To quantify the decay, set
\[
 D_{\mathrm{tail}}(R)
 =\sup_{p>T_-}\int_{|\xi-Y(p)|>R}u(p,\xi)^2\,d\xi .
\]
Tightness and the upper bound on $\lambda$ give
$D_{\mathrm{tail}}(R)\to0$ as $R\to\infty$.

\begin{proposition}\label{endpoint:decay}
Under the hypotheses of this section, there is a constant $C_0$
such that
\begin{equation}\label{eq:Hmid}
 Y(p+s)-Y(p)\ge4s-C_0  \quad(p>T_-,\ s\ge0).
\end{equation}
Consequently, for all sufficiently large $R$,
\begin{equation}\label{endpoint:left}
 \sup_{p>T_-}\int_{-\infty}^{Y(p)-R}u(p,\xi)^2\,d\xi
 \lesssim R^{-2}D_{\mathrm{tail}}\left(\frac R4\right)=o(R^{-2}).
\end{equation}
\end{proposition}

\begin{proof}
We first localize the virial identity to prove \eqref{eq:Hmid}.
By \eqref{endpoint:H}, tightness and the exterior $H^4$ bound
in Lemma~\ref{endpoint:motion} give
\begin{equation}\label{eq:Hvir}
 \lim_{R\to\infty}\sup_{t,\,|\xi-Y(t)|>R}
 \big(|H(x,a)|+|\Phi(t,\xi)|\big)=0 .
\end{equation}
Write $\omega(R)$ for the supremum in \eqref{eq:Hvir} and fix
$R_0$ such that $J_t\subset[Y(t)-R_0,Y(t)+R_0]$ for all $t$.
Given $p>T_-$ and $T>0$, take
\[
 L\ge 2\left(R_0+\sup_{p\le t\le p+T}|Y(t)-Y(p)|\right).
\]
Test the identity in Lemma~\ref{endpoint:flux} on $[p,p+T]$
against $\chi(\frac{\xi-Y(p)}{L})$, where $0\le\chi\le1$
is smooth, supported in $[-2,2]$ and equal to one on $[-1,1]$.
This cutoff equals one on each $J_t$, and its derivative has
bounded $L^1$ norm and is supported where $|\xi-Y(t)|\ge\frac L2$.
Since $\mathcal B\ge0$, Lemma~\ref{endpoint:bulk} gives
\begin{equation}\label{endpoint:growth}
 T\lesssim
 \sum_{t\in\{p,p+T\}}\int_{|\xi-Y(p)|\le2L}|H(x(t,\xi),a(t,\xi))|\,d\xi
 +T\omega\left(\frac L2\right).
\end{equation}
Suppose that $Y(p+T)-Y(p)\le4T$ along a sequence with
$T\to\infty$, allowing $p$ to vary. Applying
\eqref{endpoint:displacement} on $[p,p+s]$ and $[p+s,p+T]$
gives
\[
 -C(1+s)\le Y(p+s)-Y(p)\le4T+C(1+T-s)
 \quad(0\le s\le T).
\]
Thus we may take $L=AT$ with $A$ fixed and sufficiently large.
At $t=p,p+T$ we use boundedness of $H$ within distance
$\sqrt T$ of $Y(t)$ and \eqref{eq:Hvir} elsewhere. It follows
from \eqref{endpoint:growth} that
\[
 T\lesssim\sqrt T+L\omega(\sqrt T)+T\omega\left(\frac L2\right)
 =o(T),
\]
a contradiction. Thus $Y(p+T)-Y(p)>4T$ for all sufficiently
large $T$, uniformly in $p$. Combining this with
\eqref{endpoint:displacement} for bounded $T$ gives
\eqref{eq:Hmid}.

To deduce \eqref{endpoint:left}, we use \eqref{eq:Hmid} to
keep the transition region of a moving cutoff in the left tail.
Letting its width grow linearly in time makes the error in
the localized mass identity integrable.
Choose $\rho\in\mathcal C_c^\infty(-\frac12,\frac12)$ with
$\int_{\R}\rho(\eta)^2\,d\eta=1$. For smooth functions $d,L$
with $L>0$, set
\[
 \Psi(y)=\int_y^\infty\rho(\eta)^2\,d\eta,\quad
 y=\frac{\xi-d(t)}{L(t)} .
\]
Suppose that $d'+yL'\ge0$ on $|y|\le\frac12$ and that the mass
in this strip satisfies
\[
 \int_{d(t)-\frac12 L(t)}^{d(t)+\frac12 L(t)}u(t,\xi)^2\,d\xi\le\delta\ll1 .
\]
Then the localized mass obeys
\begin{equation}\label{endpoint:cut}
 I(t)=\int_{\R}\Psi(y)u(t,\xi)^2\,d\xi, \quad I'(t)\ge-C\delta L(t)^{-3}.
\end{equation}
Indeed, \eqref{eq:mass} gives
\[
 I'(t)=L^{-1}\int_{\R}\rho(y)^2\left[3u_\xi^2+(d'+yL')u^2-\tfrac54u^6\right]\,d\xi
          -L^{-3}\int_{\R}(\rho^2)''(y)u^2\,d\xi .
\]
As in the proof of \eqref{eq:cone-strip}, integrating
$\partial_\xi(\rho(y)u^2)$ from the left edge of the strip
and applying Cauchy--Schwarz gives
\[
 \int_{\R}\rho(y)^2u^6\,d\xi\le\delta\|\rho(y)u^2\|_\infty^2
 \lesssim\delta^3L^{-2}+\delta^2\int_{\R}\rho(y)^2u_\xi^2\,d\xi .
\]
For $\delta$ sufficiently small the gradient term is absorbed,
and $\big|\int_{\R}(\rho^2)''(y)u^2\,d\xi\big|\le\|(\rho^2)''\|_\infty\delta$ gives
\eqref{endpoint:cut} with a constant depending only on $\rho$.

At time $p+s$ we take $d=Y(p)-\frac{3R}{4}+s$ and
$L=\frac R2+s$. Then $d'+yL'\ge\frac12$ on the strip, and
for $R\ge4C_0$ its right edge satisfies, by \eqref{eq:Hmid},
\[
 d+\frac{L}{2}=Y(p)-\frac{R}{2}+\frac{3s}{2}\le Y(p+s)-\frac{R}{4}-s .
\]
Thus the strip has mass at most
$\delta=D_{\mathrm{tail}}(\frac R4)=o(1)$ as $R\to\infty$, and
\eqref{endpoint:cut} gives
\[
 \frac{d}{ds}I(p+s)\ge-C(R+s)^{-3}D_{\mathrm{tail}}(\frac{R}{4}).
\]
Since the cutoff vanishes to the right of the strip,
$I(p+s)\le D_{\mathrm{tail}}(\frac R4+s)\to0$ as $s\to\infty$.
At $s=0$ it equals one on $\xi\le Y(p)-R$, so integration gives
\[
 \int_{-\infty}^{Y(p)-R}u(p,\xi)^2\,d\xi
 \le I(p)\le C D_{\mathrm{tail}}\left(\frac R4\right)
                \int_0^\infty(R+s)^{-3}\,ds
 =\frac{C}{2R^2}D_{\mathrm{tail}}\left(\frac R4\right).
\]
Taking the supremum in $p$ proves \eqref{endpoint:left}.
\end{proof}

\subsection{Scattering of \texorpdfstring{$S$}{S} and of solutions in the exit regime}\label{endpoint:exit}

We now return to \eqref{intro:eq}. To rule out a compact
normalized orbit for $S$, it suffices to compare
\eqref{endpoint:left} with the left tail of $S$ at a single
small positive time.

\begin{proof}[Proof of Theorem~\ref{intro:threshold}]
Suppose \eqref{intro:thresholdnorm} fails for some $t_0>0$,
so the forward end of $S$ is singular.
Since $\|\partial_x S(t)\|_2\to\infty$ as $t\downarrow0$,
persistence of regularity (Lemma~\ref{red:persistence} applied
to $c_*S$) precludes an $L^2$ extension across zero. Thus
$(0,\infty)$ is the maximal $L^2$ lifespan, and the continuation
criterion \cite[Theorem~\srcnum{KKSV}{1.3}]{KKSV} implies that
the backward end is singular as well. Since
Theorem~\ref{intro:main} supplies the bounds below $M(Q)$,
Lemma~\ref{end:compact} gives a compact normalized orbit for $S$.

By Combet and Martel~\cite{CM}, $E(S)=\frac{\|Q\|_1^2}{16}>0$.
Using the normalization of Section~\ref{red:section} and the
quadratic scaling of the energy, we obtain a solution
\[
 u(t,\xi)=c_*\lambda_0^{\frac12}S(\lambda_0^3t,\lambda_0\xi),
 \quad \lambda_0^2=\frac{\pi}{8c_*^2 E(S)}
\]
of \eqref{red:eq} satisfying \eqref{endpoint:norm} with a
compact normalized orbit. Proposition~\ref{endpoint:decay}
therefore gives \eqref{endpoint:left} with $T_-=0$.

Fix $\tau>0$ sufficiently small for the left-tail asymptotics
of Combet and Martel~\cite{CM} to hold at time $\lambda_0^3\tau$.
Since $Y(\tau)$ is fixed, their estimate for the mass on the
left gives, as $R\to\infty$,
\begin{equation}\label{endpoint:CM}
 \begin{aligned}
 \int_{-\infty}^{Y(\tau)-R}u(\tau,\xi)^2\,d\xi
 &=c_*^2\int_{-\infty}^{\lambda_0(Y(\tau)-R)}S(\lambda_0^3\tau,x)^2\,dx\\
 &\sim\frac{c_*^2\|Q\|_1^2}{8\lambda_0^2}R^{-2}.
 \end{aligned}
\end{equation}
This contradicts \eqref{endpoint:left} and proves
\eqref{intro:thresholdnorm}.
By \eqref{intro:duhamelbound}, $\mathcal U(-t)S(t)$ is Cauchy
in $L^2$ as $t\to\infty$, and unitarity identifies the limit
as the unique $S_+$ in \eqref{intro:scatterS}.
\end{proof}

By Martel~et~al.~\cite[Corollary~\srcnum{MMR2}{1.5}]{MMR2},
forward scattering of $S$ implies scattering for solutions
that leave a fixed tube around the solitary waves (see also
\cite{MMNR} for the manifold separating blow-up from exit).
To prove Corollary~\ref{intro:exit}, it remains to relate the
radius $\alpha^*$ in Definition~\ref{def:exit} to the radius
in their trichotomy.

\begin{proof}[Proof of Corollary~\ref{intro:exit}]
Let $\beta$ be the radius in the trichotomy of
\cite[Theorem~\srcnum{MMR2}{1.1}]{MMR2}, recalled from
\cite{MMR1}. The exit profile theorem
\cite[Theorem~\srcnum{MMR2}{1.4}]{MMR2} uses the same radius,
as seen from the definition of the first exit time in
\cite[(\srcnum{MMR2}{6.1})]{MMR2} and the application of
\cite[Section~\srcnum{MMR1}{4.3}]{MMR1} in
\cite[Section~\srcnum{MMR2}{6.2}, Step~\srcnum{MMR2}{1}]{MMR2}.
Fix $\beta$ and take $\alpha_0<\min\{\alpha^*,\beta\}$ sufficiently
small in terms of both radii. The data in Definition~\ref{def:exit}
then satisfy the hypotheses of the trichotomy, and persistence
of regularity identifies the $H^1$ and $L^2$ lifespans.

Let $d_+(t)$ denote the $L^2$ distance from $U(t)$ to the positive
solitary waves. If $\alpha^*\ge\beta$, continuity and
$d_+(0)<\alpha_0$ imply that $d_+$ reaches $\beta$ no later
than the first exit at radius $\alpha^*$. Suppose now that
$\alpha^*<\beta$ and that $d_+(t)<\beta$ throughout the forward
lifespan. By
\cite[Proposition~\srcnum{MMR1}{4.1} and
Remark~\srcnum{MMR1}{4.2}]{MMR1}, the modulation scale satisfies
$\lambda(t)\le2$. In the notation of Martel~et~al.%
~\cite[Lemmas~\srcnum{MMR1}{2.4} and~\srcnum{MMR1}{2.5}]{MMR1},
write $f=T_{\lambda(t),z(t)}U(t)=Q_b+\varepsilon$, where
$Q_b$ is their approximate profile. The bounds there on $b$ and
$\varepsilon$, together with $Q_b\to Q$ in $L^2$ as $b\to0$,
give $\|f-Q\|_2\le\delta(\beta)$ with $\delta(\beta)$ small.
Pairing with $Q''$ and using
$(Q,Q'')=-\|Q'\|_2^2$, we obtain
\[
 2\|U_x(t)\|_2\ge\|f'\|_2
 \ge\frac{|(f,Q'')|}{\|Q'\|_2}
 \ge\frac12\|Q'\|_2 .
\]
Since $E(Q)=0$, the initial $H^1$ bound and conservation of
mass and energy imply $|M(U)-M(Q)|+|E(U)|\le C\alpha_0$.
The gradient bound therefore gives
$E(U)\le C\alpha_0\|U_x(t)\|_2^2$. By
\cite[Lemma~\srcnum{MMR1}{5.1}]{MMR1},
$\sup_t\dist_{L^2}(U(t),\OO)=o_{\alpha_0\to0}(1)$ on the
forward lifespan. The two branches of $\OO$ are separated
by at least $\sqrt{2M(Q)}$ in $L^2$, so $d_+(t)<\beta$ implies
the same bound for $d_+$. For $\alpha_0$ sufficiently small
this contradicts exit at radius $\alpha^*$.

Thus $U$ reaches the boundary of the $\beta$-tube at a positive
time, as required in the \emph{Exit} case of
\cite[Theorem~\srcnum{MMR2}{1.1}]{MMR2}. Theorem~\ref{intro:threshold}
and \cite[Corollary~\srcnum{MMR2}{1.5}]{MMR2} now give global
forward existence and scattering in $L^2$. Unitarity of the
Airy group gives uniqueness of the scattering state.
\end{proof}

\section{Rigidity at the ground-state mass}\label{sec:threshold-rigidity}

Theorem~\ref{intro:main} allows us to apply
Lemmas~\ref{lem:critical} and~\ref{end:compact} with $M_c=M(Q)$.
For $H^1$ solutions with a compact normalized orbit, uniqueness
of minimal-mass blow-up and forward scattering of $S$ exclude
finite endpoints. We can then apply Proposition~\ref{endpoint:decay}
in both time directions to rule out positive energy.

\begin{proposition}\label{prop:H}\label{sec:ap}
Let $U$ be a maximal solution of \eqref{intro:eq} of mass $M(Q)$
with a compact normalized orbit. If $U$ belongs to $H^1$ at
some time, then $U$ is a solitary wave.
\end{proposition}

\begin{proof}
By Lemma~\ref{end:compact}, both ends of the lifespan $I$ are
singular, and persistence of regularity gives
$U\in\mathcal C(I;H^1)$. If either endpoint were finite, we
could assume $T_-=0$ after a time translation and, if necessary,
a simultaneous reversal of space and time. For the parameters
$\lambda,z$ of Lemma~\ref{lem:local-motion}\textup{(i)} we then
have $\delta\lambda(t)^3<t$, so $\lambda(t)\to0$ as
$t\downarrow0$. By tightness and the one-dimensional Sobolev
inequality, for some fixed $A>0$ we have
\[
 \frac{M(Q)}2
 \le\int_{|x-z(t)|\le A\lambda(t)}|U(t,x)|^2\,dx
 \le 2A\lambda(t)\|U(t)\|_\infty^2
 \lesssim\lambda(t)\|U(t)\|_2\|U_x(t)\|_2 .
\]
Thus $\|U_x(t)\|_2\gtrsim\lambda(t)^{-1}\to\infty$ as
$t\downarrow0$. By the uniqueness theorem of Martel~et~al.%
~\cite[Theorem~\srcnum{MMR2}{1.3(ii)}]{MMR2}, $U$ would coincide
with $S$ up to symmetries and hence scatter forward by
Theorem~\ref{intro:threshold}, contradicting singularity at $T_+$.

Thus $U$ is global. If $E(U)>0$, we can normalize $U$ as in
the proof of Theorem~\ref{intro:threshold} to obtain a solution
$u$ of \eqref{red:eq} satisfying \eqref{endpoint:norm} with a
compact normalized orbit. As in Section~\ref{endpoint:section},
let $Y(t)=Y_*(c_*^{-1}u(t))$ and denote the corresponding tail
function by $D_{\mathrm{tail}}$.

The reflected solution $u(-t,-\xi)$ has cumulative mass
$\pi-\theta(-t,-\xi)$. Since $\phi$ is symmetric about
$\frac\pi2$, we have $P_\phi(\pi-q)=1-P_\phi(q)$, so reflection
sends $Y(t)$ to $-Y(-t)$ and leaves $D_{\mathrm{tail}}$ unchanged.
Applying \eqref{endpoint:left} to the reflected solution thus
bounds the right tail of $u$. Adding the two one-sided estimates
and taking the supremum in time, we obtain
\[
 D_{\mathrm{tail}}(R)\lesssim R^{-2}D_{\mathrm{tail}}\left(\frac R4\right).
\]
Since $D_{\mathrm{tail}}\le\pi$, two iterations yield
$D_{\mathrm{tail}}(R)\lesssim R^{-4}$ for large $R$. With
$R=|\xi-Y(t)|$, the estimate for $H$ in \eqref{endpoint:H},
which is independent of the $H^4$ norm, gives
\[
 |H(x,a)|\lesssim\sqrt{\min\{x,1-x\}}
 \lesssim D_{\mathrm{tail}}(R)^{\frac12}
 \lesssim (1+R)^{-2}.
\]
Hence $\sup_t\int_{\R}|H(x(t,\xi),a(t,\xi))|\,d\xi<\infty$, and
\eqref{endpoint:growth} reduces to $T\lesssim1+T\omega(\frac L2)$
with a constant independent of $p,T,L$. Letting $L\to\infty$
at fixed $p,T$ and using \eqref{eq:Hvir}, we obtain
$T\lesssim1$ for every $T>0$, a contradiction.

Since $E(U)\ge0$ by the sharp Gagliardo--Nirenberg inequality,
we conclude that $E(U)=0$. Thus $U(0)\in\OO$ by
\eqref{eq:zero-soliton}, and uniqueness for the flow identifies
$U$ as a solitary wave.
\end{proof}

The center constructed in Section~\ref{endpoint:section} uses
only $L^2$ compactness. The separation of exceptional profiles
from $\OO$ in \eqref{eq:exceptional-profiles} allows us to
combine Lemma~\ref{lem:time-selection} with Proposition~\ref{prop:H}
to remove the $H^1$ assumption.

\begin{proposition}\label{prop:L}
Every maximal strong $L^2$ solution of \eqref{intro:eq} of mass
$M(Q)$ with a compact normalized orbit is a solitary wave.
\end{proposition}

\begin{proof}
Choose $\lambda,z$ as in Lemma~\ref{lem:local-motion} and set
$Y(t)=Y_*(U(t))$. By the construction in
Section~\ref{endpoint:section}, $E_\nu$ is relatively closed,
$|Y-z|\lesssim\lambda$, and $Y$ advances by at least $\nu\lambda(t)$
on every full step starting at $t\notin E_\nu$. Thus
Lemma~\ref{lem:time-selection} applies with $E=E_\nu$.

In case~\textup{(ii)}, there are $t_n\in E_\nu$ such that
$T_{\lambda(t_n),z(t_n)}U(t_n)\to f$ in $L^2$, where
$f\in H^1$ generates a solution with a compact normalized orbit.
Since $M(f)=M(Q)$, Proposition~\ref{prop:H} implies $f\in\OO$,
contrary to \eqref{eq:exceptional-profiles}. Hence
case~\textup{(i)} holds, so $U(t)\in H^1$ throughout the
lifespan and Proposition~\ref{prop:H} applies to $U$ itself.
\end{proof}

Even if only one end of the lifespan is singular,
Lemma~\ref{lem:critical} produces a limiting solution with two
singular ends. We can therefore apply Proposition~\ref{prop:L}
to this limit.

\begin{corollary}\label{cor:approach}
Let $U$ be a maximal strong solution of \eqref{intro:eq} of mass
$M(Q)$. At each singular endpoint $T$ of its lifespan,
\begin{equation}\label{eq:qconv}
 \lim_{t\to T}\dist_{L^2}(U(t),\OO)=0 .
\end{equation}
\end{corollary}

\begin{proof}
If \eqref{eq:qconv} failed, there would be $\varepsilon>0$ and
a sequence $t_j\to T$ with $\dist_{L^2}(U(t_j),\OO)\ge\varepsilon$.
By Lemma~\ref{lem:critical}, after passing to a subsequence we have
$T_{\lambda_j,z_j}U(t_j)\to f$ in $L^2$, where the solution
with datum $f$ has mass $M(Q)$ and two singular ends. Its
normalized orbit is precompact by Lemma~\ref{end:compact}, so
Proposition~\ref{prop:L} gives $f\in\OO$. Since translations
and dilations preserve the $L^2$ distance to $\OO$, we obtain
\[
 \varepsilon\le\dist_{L^2}(U(t_j),\OO)
 \le\|T_{\lambda_j,z_j}U(t_j)-f\|_2\longrightarrow0,
\]
a contradiction.
\end{proof}

\section{Dynamics near the solitary wave and classification at the threshold}
\label{sec:approach}

Let $U$ be a maximal strong solution of mass $M(Q)$ with exactly
one singular end. Reversing space and time together if necessary,
we take this end to be $T_-$, possibly $-\infty$. By
Corollary~\ref{cor:approach}, $\dist_{L^2}(U(t),\OO)\to0$ as
$t\downarrow T_-$. Since the two branches of $\OO$ are separated
in $L^2$, continuity allows us to fix the sign of $U$ so that it
approaches the positive branch.

To apply the uniqueness theorem of Martel~et~al.~\cite{MMR2},
we must show that $T_-$ is finite and that $U$ belongs to
$H^1$. In Proposition~\ref{prop:mod} we use regularity ahead
of the wave and estimates for the linearized flow to determine
the concentration rate, which implies $T_->-\infty$. We then
recover a derivative on the whole line by estimating spatial
difference quotients in physical variables
(Proposition~\ref{prop:recover-energy}).

\subsection{The linearized flow with an exponential weight}\label{sec:weightedlinear}

In the normalization $Q''+Q^5=Q$, set
\[
 \Lambda f=\tfrac12 f+yf', \quad
 L=-\partial_y^2+1-5Q^4, \quad A=\partial_y L.
\]
The translation and scaling modes $-2Q'$ and $\Lambda Q$,
together with the function $P$ of Martel~et~al.%
~\cite[Proposition~\srcnum{MMR1}{2.2}]{MMR1}, form a Jordan
chain for $A$ at zero. The coefficient of $P$ governs the
evolution of the scale. Since $P$ has a nonzero limit at
$-\infty$, we use the exponential weight of Pego and Weinstein
\cite{PW} to separate these modes from the decaying part of
the flow. For rigidity near the critical solitary wave, see
Martel and Merle \cite{MM}.

We equip $H^j_a=\{f:e^{ay}f\in H^j(\R)\}$ with the norm
$\|e^{ay}f\|_{H^j}$ and write $L^2_a=H^0_a$. By Cauchy--Schwarz,
the pairing $(f,g)$ extends to $f\in L^2_a$ and $g\in L^2_{-a}$.
We apply the following estimates to a truncated perturbation,
so no exponential moment of $U$ is required.

\begin{lemma}[The neutral modes and exponential decay]\label{lem:weightedlinear}
There is a unique smooth real function $P$ with exponentially
decaying derivatives of positive order such that
\[
 (LP)'=\Lambda Q, \quad P(+\infty)=0, \quad
 P(-\infty)=\tfrac12\int_{\R}Q(y)\,dy, \quad (P,Q')=0.
\]
It satisfies
\begin{equation}\label{eq:weightedP}
 p=(P,Q)=\frac1{16}\left(\int_{\R}Q(y)\,dy\right)^2>0, \quad
 \big(\Lambda P+(10Q^3P^2)',Q\big)=2p .
\end{equation}
For $0<a<\frac{1}{10}$, the operator $A$ on $L^2_a$ with domain
$H^3_a$ generates a strongly continuous semigroup $T(t)$,
and its spectral projection $\Pi$ at zero is given by
\begin{equation}\label{eq:weighteddual}
 \Pi f=(f,g_0)Q'+(f,g_1)\Lambda Q+(f,g_2)P, \quad
 g_2=\frac{Q}{p} .
\end{equation}
The functions $g_j$ are real and smooth and, together with their
derivatives, decay exponentially at $-\infty$ and grow at most
linearly at $+\infty$. There exist constants $C,\nu>0$,
depending only on $a$, such that
\begin{equation}\label{eq:weighteddecay}
 \|T(t)(1-\Pi)f\|_{L^2_a}
     \le C e^{-\nu t}\|f\|_{L^2_a} \quad(t\ge0).
\end{equation}
For $j=0,1$ and $0<t\le1$ we have
\begin{equation}\label{eq:weightedsmoothing}
 \|T(t)f\|_{H^{j+1}_a}\le C t^{-\frac12}\|f\|_{H^j_a}.
\end{equation}
Combining this gain of one derivative with decay on $\ker\Pi$
gives, for $g\in H^1_a$ and all $t>0$,
\begin{equation}\label{eq:weightedsource}
 \|T(t)(1-\Pi)g\|_{H^2_a}
 \le C(1+t^{-\frac12})e^{-\nu t}\|g\|_{H^1_a}.
\end{equation}
\end{lemma}

\begin{proof}
\stepinproof{The generalized kernel and the dual basis}
Differentiating the solitary wave equation with respect to
translation and scaling yields $LQ'=0$ and $L\Lambda Q=-2Q$.
Set $G(y)=-\int_y^\infty(\Lambda Q)(\eta)\,d\eta$. Then
$(G,Q')=-(\Lambda Q,Q)=0$ and
$G(-\infty)=\tfrac12\int_{\R}Q(y)\,dy$.
The boundary condition at $+\infty$ requires $LP=G$.
Choose a smooth $P_0$ equal to $G(-\infty)$ near $-\infty$
and to zero near $+\infty$. Then $G-LP_0$ decays exponentially
and is orthogonal to $Q'$ by integration by parts. Since the
Wronskian of any two $H^2$ solutions of $Lh=0$ vanishes at
infinity, $\ker L=\operatorname{span}\{Q'\}$. Multiplication
by $Q^4$ is compact from $H^2$ to $L^2$, so the Fredholm
alternative gives a unique $P$ with $LP=G$, $P-P_0\in H^2$
and $(P,Q')=0$. Convolving $G-LP_0+5Q^4(P-P_0)$ with
$\tfrac12 e^{-|y|}$ gives exponential decay of $P-P_0$ and
its first derivative at any rate less than one. The equation
then gives the same decay for all higher derivatives.

With $c_-=P(-\infty)$, integration by parts including the
boundary terms at $-\infty$ gives
\begin{align*}
 -2(P,Q)&=(G,\Lambda Q)=\tfrac12[G^2]_{-\infty}^{+\infty}
                     =-\tfrac12 c_-^2,\\
 (P,\Lambda Q)&=\int_{\R}P(LP)'\,dy
 =-\tfrac12 c_-^2-10\int_{\R}Q^3Q'P^2\,dy .
\end{align*}
Thus $p=\frac{c_-^2}{4}$ and, since $(\Lambda P,Q)=-(P,\Lambda Q)$,
\[
 (\Lambda P+(10Q^3P^2)',Q)
 =-(P,\Lambda Q)-10\int_{\R}Q^3Q'P^2\,dy=\frac{c_-^2}{2}=2p .
\]
This boundary contribution determines the quadratic coefficient
in \eqref{eq:sign}.

Since $AQ'=0$, $A\Lambda Q=-2Q'$ and $AP=\Lambda Q$, the
space $\mathcal Z=\operatorname{span}\{Q',\Lambda Q,P\}$ is
invariant under $A$. To construct an invariant complement,
we use the adjoint $A^*=-L\partial_y$ with respect to the pairing
between $L^2_a$ and $L^2_{-a}$ and seek a dual basis for
$Q',\Lambda Q,P$. Since $Q\perp Q',\Lambda Q$
and $(P,Q)=p$, we take $g_2=\frac{Q}{p}$ and set
\[
 g_1(y)=\frac1{2p}\int_{-\infty}^y(\Lambda Q)(\eta)\,d\eta+c_1g_2(y),
\]
where $c_1$ is chosen so that $(P,g_1)=0$. We then have
$A^*g_2=0$ and $A^*g_1=g_2$. Pairing the latter identity with
$\Lambda Q$ and $P$ yields $(Q',g_1)=0$ and $(\Lambda Q,g_1)=1$.
Since $\Lambda Q$ is even,
$\int_{-\infty}^y(\Lambda Q)(\eta)\,d\eta=-G(-y)$.
Thus $LP=G$ and $L\Lambda Q=-2Q$ give $Lh=2g_1$ for
\[
 h(y)=-\frac{P(-y)+c_1\Lambda Q(y)}p .
\]
Set $g_0(y)=\int_{-\infty}^y h(\eta)\,d\eta+c_0g_2(y)$ with
$c_0$ chosen so that $(P,g_0)=0$. Then $A^*g_0=-2g_1$ and
\[
 (\Lambda Q,g_0)=-2(P,g_1)=0, \quad
 (Q',g_0)=(\Lambda Q,g_1)=1 .
\]
The asymptotics of $P$ imply that $h$ decays exponentially
at $-\infty$ and tends to a constant at $+\infty$. This gives
the asserted growth and $g_j\in H^3_{-a}$ for $j=0,1,2$.
By biorthogonality,
\eqref{eq:weighteddual} defines a bounded projection onto
$\mathcal Z$, and the relations for $A$ and $A^*$ give
$A\Pi=\Pi A$ on $H^3_a$.

\stepinproof{The semigroup and its smoothing estimates}
Conjugation by $e^{ay}$ takes $A$ to $B=B_0-D_a V$ on $L^2$,
where $D_a=\partial_y-a$, $B_0=D_a-D_a^3$ and $V=5Q^4$.
Since the real part of the symbol of $B_0$ is
$-a(1-a^2)-3a\xi^2$, the free semigroup $W_0(t)=e^{tB_0}$
satisfies the decay and smoothing estimates
\[
 \|W_0(t)\|_{2\to2}\le e^{-a(1-a^2)t}, \quad
 \|D_a W_0(t)\|_{2\to2}\le C t^{-\frac{1}{2}}\quad(0<t\le1).
\]
For $\tau>0$ sufficiently small, the integral equation
\begin{equation}\label{eq:weightedduhamel}
 W(t)f=W_0(t)f-\int_0^t D_a W_0(t-s)V W(s)f\,ds
\end{equation}
defines a contraction on $\mathcal C([0,\tau];L^2)$ with
Lipschitz constant $O(\sqrt{\tau})$. By uniqueness, iteration
gives a strongly continuous semigroup $W(t)$. The same argument
applies on $H^j$, $1\le j\le3$, since $W_0(t)$ commutes with
derivatives and $V$ acts boundedly on $H^j$. For $f\in H^3$
we can thus move $D_a$ onto $VW(s)f$ and differentiate at
$t=0$ in $L^2$, so the generator extends $B$.

For large $z>0$, the Laplace transform of the free estimates
and $D_a V=VD_a+V'$ give
$\|D_a V(z-B_0)^{-1}\|_{2\to2}=O(z^{-\frac12})$.
A Neumann series shows that $z-B$ maps $H^3$ bijectively
onto $L^2$. As $z$ also lies in the resolvent set of the
generator, the inverses agree and the generator has domain $H^3$.

For $j=0,1$, $f\in H^{j+1}$ and $0<t\le1$, the free estimates
in \eqref{eq:weightedduhamel} yield
\[
 \|W(t)f\|_{H^{j+1}}
 \le Ct^{-\frac12}\|f\|_{H^j}
    +C\int_0^t(t-s)^{-\frac12}\|W(s)f\|_{H^{j+1}}\,ds .
\]
Since $\int_0^t(t-s)^{-\frac12}s^{-\frac12}\,ds=\pi$,
multiplication by $\sqrt t$ and passage to the supremum over
$0<t\le\tau$ bound the integral term by
$C\pi\sqrt\tau\sup_{0<s\le\tau}\sqrt s\,\|W(s)f\|_{H^{j+1}}$.
We absorb this term for small $\tau$ and extend the estimate
to $0<t\le1$ by the semigroup property and local boundedness
on $H^{j+1}$. Density and conjugation give
\eqref{eq:weightedsmoothing} for $T(t)=e^{-ay}W(t)e^{ay}$.

\stepinproof{Eigenvalues in the closed right half-plane}
Suppose $Af=zf$ with $f\in H^3_a$ and $\operatorname{Re}z\ge0$.
The weight forces $f,f',f''$ to decay exponentially at
$+\infty$ but allows growth at $-\infty$. To determine the
behavior at $-\infty$, note that
$(\partial_y-\partial_y^3-z)f=(Vf)'=O(e^{(4-a)y})$ as
$y\to-\infty$, and every root $r=\alpha+i\beta$ of $r-r^3=z$
satisfies $\operatorname{Re}z=\alpha(1-\alpha^2+3\beta^2)$,
which rules out $-1<\alpha<0$.

Write $X=(f,f',f'')^{\mathsf T}$ and $X'=\mathsf{M}_z X+H$, where $\mathsf{M}_z$
is the constant companion matrix and $H=(0,0,-(Vf)')^{\mathsf T}$.
Denoting the spectral components of $\mathsf{M}_z$ corresponding to negative,
positive and zero real parts by subscripts $-,+,0$, respectively,
we obtain by variation of constants, for $y\le0$,
\[
 \begin{aligned}
 X_-(y)&=\int_{-\infty}^y e^{(y-r)\mathsf{M}_z}H_-(r)\,dr,\\
 X_+(y)&=e^{y\mathsf{M}_z}X_+(0)-\int_y^0 e^{(y-r)\mathsf{M}_z}H_+(r)\,dr .
 \end{aligned}
\]
In the first formula the boundary term at $-\infty$ vanishes
because $X(r)=O(e^{-ar})$ and every negative real part is at
most $-1$. The bound on $H$ implies that both components decay
exponentially at $-\infty$, after a slight reduction of the
decay rate to absorb any polynomial factors from Jordan blocks.

The component $X_0$ can occur only for $z=i\omega$.
The unique imaginary root $ik$ is then determined by
$k(1+k^2)=\omega$ and is simple since $1+3k^2>0$. As
$(e^{-iky}X_0)'=e^{-iky}H_0$ is integrable at $-\infty$,
$e^{-iky}X_0$ tends to a multiple of the eigenvector
$(1,ik,(ik)^2)^{\mathsf T}$. Thus for some $d\in\mathbb C$ and $\eta>0$,
\[
 f^{(j)}(y)=d(ik)^j e^{iky}+O(e^{\eta y})
        \quad(y\to-\infty,\ 0\le j\le2).
\]

Set $w=Lf$, so that $w'=zf$. When $\operatorname{Re}z>0$,
the preceding argument gives exponential decay at both ends.
Pairing $w'=zf$ with $Q$ yields $z(f,Q)=-(f,LQ')=0$, while
pairing with $w$ gives
$0=\operatorname{Re}(w',w)=(\operatorname{Re}z)(f,Lf)$.

To exploit $(f,Lf)=0$, recall that $L$ is nonnegative on
$Q^\perp$. Indeed, for real $h\in H^1$ orthogonal to $Q$, the
curve $\frac{\|Q\|_2(Q+\sigma h)}{\|Q+\sigma h\|_2}$ has mass
$M(Q)$, so its energy is minimal at $\sigma=0$ by the sharp
interpolation inequality \cite{Weinstein}. Since $E'(Q)=-Q$,
the second variation along the curve is that of $E+\tfrac12M$
in the direction $h$, namely $(h,Lh)$. Applying this to the
real and imaginary parts gives nonnegativity on the complex
subspace. Polarization on $Q^\perp$ now gives $Lf\in\mathbb C Q$,
so $zf\in\mathbb C Q'$ and $AQ'=0$ forces $f=0$.

For $z=i\omega\ne0$ we must first eliminate the oscillatory
term. Taking the real part of the pairing with $w$ on $[-R,R]$
and retaining the boundary terms gives
\[
 \tfrac12[|w|^2]_{-R}^R
 =\operatorname{Re}\int_{-R}^R i\omega f\,\overline{Lf}\,dy
 =\omega\operatorname{Im}[f\overline{f'}]_{-R}^R .
\]
Since $w=(1+k^2)de^{iky}+o(1)$ at $-\infty$, letting $R\to\infty$ gives
\[
 -\tfrac12(1+k^2)^2|d|^2=\omega k |d|^2 .
\]
As $\omega k>0$, this forces $d=0$, so $f,f',f''$ and $w$
decay exponentially at both ends. The identity $w'=i\omega f$
gives the same decay for $w',w'',w'''$ and implies
$Lw'=i\omega w$. With
$\phi=\tanh(2y)$ and $\rho=\operatorname{sech}(2y)$, the
multiplier $\phi\overline w$ yields the factorization
\begin{align*}
 0&=2\operatorname{Re}\int_{\R}\phi\,\overline w Lw'\,dy\\
  &=-3\int_{\R}\phi'|w'|^2\,dy
       +\int_{\R}\big(\phi'''-\phi'+(\phi V)'\big)|w|^2\,dy\\
  &=-3\int_{\R}\phi'\big(|w'|^2+(5-7\rho^2)|w|^2\big)\,dy\\
  &=-6\int_{\R}\big|(\partial_y+3\phi)(\rho w)\big|^2\,dy .
\end{align*}
Here we used integration by parts and the identities
$V=15\rho^2$, $\phi'=2\rho^2$ and $\rho'=-2\phi\rho$, which
give $\phi'''-\phi'+(\phi V)'=-30\rho^2+42\rho^4$. For the
last equality, expand the square as $\rho^2|w'+\phi w|^2$ and
integrate the cross term by parts, using
$\rho^2\phi^2-(\rho^2\phi)'=\rho^2(5-7\rho^2)$.

It follows that $w'+\phi w=0$, so $w$ is a multiple of
$\rho^{\frac12}$ and hence of $Q$. Consequently
$i\omega w=Lw'=0$ and $f=0$. Finally, if $z=0$, decay at
$+\infty$ gives $Lf=0$. The Wronskian with $Q'$ vanishes
at that end, so $f\in\mathbb C Q'$.

\stepinproof{Exponential decay on the invariant complement}
We first show that $W(1)$ is a compact perturbation of $W_0(1)$.
Since the kernel of $D_a W_0(t)V$ is a convolution kernel
multiplied by $V$ in the input variable, Plancherel's theorem
gives
\[
 \|D_a W_0(t)V\|_{\mathrm{HS}}^2
 \lesssim \|V\|_2^2\int_{\R}(\xi^2+a^2)e^{-6at\xi^2}\,d\xi
 \lesssim t^{-\frac{3}{2}} \quad(0<t\le1).
\]
Let $(e_j)_{j=1}^{\infty}$ be an orthonormal basis of $L^2$.
Applying Minkowski's inequality in \eqref{eq:weightedduhamel}
to finite sums and using boundedness of $W(s)$ on $[0,1]$,
we obtain in the limit
\[
 \|W(1)-W_0(1)\|_{\mathrm{HS}}
 =\left(\sum_{j=1}^{\infty}\|(W(1)-W_0(1))e_j\|_2^2\right)^{\frac12}
 \lesssim\int_0^1(1-s)^{-\frac34}\,ds<\infty .
\]

For $|z|\ge1$, $z-W_0(1)$ is invertible since $\|W_0(1)\|<1$.
Compact perturbation and conjugation thus show that $z-T(1)$
is Fredholm of index zero. As $\Pi$ preserves the domain and
commutes with $A$, it commutes with $T(t)$. Since $\mathcal Z$
is finite dimensional, the restriction of $z-T(1)$ to
$\ker\Pi$ is also Fredholm of index zero.

If this restriction were not invertible, its kernel would be a
nonzero finite-dimensional space invariant under every $T(t)$.
On this space strong continuity implies norm continuity, so
the operator $J_h=\int_0^hT(t)\,dt$ is invertible there
for small $h>0$ since $h^{-1}J_h\to1$. As $J_h$ takes values in the
domain of the generator and $AJ_h=T(h)-1$, this space lies in
$H^3_a$ and is $A$-invariant. An eigenvector of $A$ in this space
with eigenvalue $\mu$ would satisfy $e^\mu=z$, hence
$\operatorname{Re}\mu=\log|z|\ge0$. By Step~3 it would lie in
$\mathbb C Q'\cap\ker\Pi=\{0\}$, since $\Pi Q'=Q'$.

The spectrum of $T(1)$ on $\ker\Pi$ is therefore a compact
subset of the open unit disk. The spectral radius formula gives
\eqref{eq:weighteddecay} at integer times, and boundedness of
$T(t)$ on $[0,1]$ extends it to all $t\ge0$. The Laplace
transform gives the resolvent on $\ker\Pi$ for
$\operatorname{Re}z>-\nu$. Since $A$ is nilpotent on
$\mathcal Z$, zero is an isolated eigenvalue with spectral
projection $\Pi$.

For $0<t\le1$, \eqref{eq:weightedsource} follows from
\eqref{eq:weightedsmoothing} with $j=1$ and boundedness of
$\Pi$ on $H^1_a$. For $t\ge1$, write
\[
 T(t)(1-\Pi)=T(\tfrac12)T(\tfrac12)T(t-1)(1-\Pi).
\]
The last factor gives decay in $L^2_a$, and each of the two
preceding factors gains one derivative.
\end{proof}

\subsection{Modulation and the rate of concentration}\label{sec:ahead}\label{sec:exp}

To separate the mode $P$ from the two symmetry directions,
choose real $\psi_1,\psi_2\in\mathcal C_c^\infty(\R)$ such that
\[
 (P,\psi_i)=0\quad(i=1,2),\quad
 \begin{pmatrix}
  (\Lambda Q,\psi_1)&(Q',\psi_1)\\
  (\Lambda Q,\psi_2)&(Q',\psi_2)
 \end{pmatrix}=\operatorname{Id}_2 .
\]
Indeed, $\Lambda Q$ and $Q'$ are nonzero, have opposite parity
and decay at both ends, whereas $P(-\infty)\ne0$ by
Lemma~\ref{lem:weightedlinear}. Thus the three distributions
are linearly independent, so the map
$\psi\mapsto((P,\psi),(\Lambda Q,\psi),(Q',\psi))$ from real
test functions to $\R^3$ is surjective.

With $p=(P,Q)$ as in \eqref{eq:weightedP}, we choose the scale
$\lambda$ and center $z$ and introduce the rescaled time $s$ by
\begin{equation}\label{eq:params}
 \begin{aligned}
  \frac{dt}{ds}&=\lambda^3, \quad
  v(s,y)=(T_{\lambda,z}U(t))(y)=Q(y)+\varepsilon(s,y),\\
  b&=\frac{(\varepsilon,Q)}p, \quad h=\varepsilon-bP, \quad
  (h,\psi_1)=(h,\psi_2)=0 .
 \end{aligned}
\end{equation}
We write $\lambda(s),z(s)$ for $\lambda(t(s)),z(t(s))$ and
use a subscript $s$ for differentiation in rescaled time.

Although $h$ need not belong to $L^2$, the choice of $\psi_i$
gives
\[
 (h,\psi_i)=(\varepsilon,\psi_i)
   =(U(t),T_{\lambda,z}^{-1}\psi_i)-(Q,\psi_i).
\]
These pairings depend smoothly on the $L^2$ data and on
$(\lambda,z)$. At $(U,\lambda,z)=(Q,1,0)$ the parameter Jacobian
is $\operatorname{Id}_2$, so the implicit function theorem gives
locally unique parameters depending continuously on the data.

By \eqref{eq:qconv} and our choice of sign, we may first
translate and dilate $U(t)$ so that the resulting profiles
converge to $Q$ as $t\downarrow T_-$. We then apply the local
construction to these profiles and compose the two transformations.
Near $T_-$ the composite is independent of the preliminary
normalization. Indeed, if two normalized profiles of the same
data converge to $Q$, properness and the trivial stabilizer of
$Q$ force the relative parameters to converge to the identity,
where local uniqueness applies. Thus $\lambda,z$ are well defined
and $\|\varepsilon\|_2\to0$ as $t\downarrow T_-$. Conservation of
mass gives
\begin{equation}\label{eq:exactmass}
 b=-\frac{\|\varepsilon\|_2^2}{2p}<0 .
\end{equation}
Equality would make $U$ a solitary wave with two singular ends.

We first estimate the displacement of the center using only
continuity of the parameters. For $\bar t$ sufficiently close
to $T_-$, the profiles in \eqref{eq:params} have compact closure
in $L^2$ on $I_0=(T_-,\bar t]$ by convergence to $Q$. Hence
the local estimates in the proof of Lemma~\ref{lem:local-motion}
apply to $\lambda,z$ on $I_0$.
In particular, for some $\delta>0$ independent of $\tau\in I_0$,
the interval $J_\tau=[\tau-\delta\lambda(\tau)^3,\tau+\delta\lambda(\tau)^3]$
lies in the lifespan of $U$ and
\[
 \lambda(t)\asymp\lambda(\tau),\quad
 |z(t)-z(\tau)|\lesssim\lambda(\tau)
 \quad(t\in J_\tau\cap I_0).
\]
Moreover, \eqref{red:local} and \eqref{red:sixth-power} give
$\mathcal J_U(t_1,t_2)\lesssim |J_\tau|^{\frac13}\lesssim\lambda(\tau)$
whenever $[t_1,t_2]\subset J_\tau$.

For a full backward step from $t\in I_0$, put
$\lambda_0=\lambda(t)$ and $t_1=t-\delta\lambda_0^3>T_-$.
Continuous dependence and the
evenness of $Q$ give
\[
 \lambda_0^{\frac12}U(t-\lambda_0^3 r,z(t)-\lambda_0 x)
 \longrightarrow Q(x-r)
 \quad\text{in }\mathcal C([0,\delta];L^2_x)
 \quad(t\downarrow T_-).
\]
At $r=\delta$ the same profile, recentered and rescaled at
$t_1$, converges to $Q$. Comparing the two normalizations
as above yields
\[
 \left(\frac{\lambda(t_1)}{\lambda_0},
        \frac{z(t)-z(t_1)}{\lambda_0}\right)\longrightarrow(1,\delta).
\]
Consequently, after decreasing $\bar t$ if necessary, each
full step satisfies
\[
 z(t)-z(t_1)\ge\tfrac{\delta}{2}\lambda_0
       \gtrsim\mathcal J_U(t_1,t).
\]

Set $t_0=t$ and $t_{i+1}=t_i-\delta\lambda(t_i)^3$.
Since $\lambda$ is bounded away from zero on compact
subintervals, $t_i\downarrow T_-$. Local comparability gives
$\int_{t_{i+1}}^{t_i}\lambda(\tau)^{-3}\,d\tau\asymp1$ on each step,
so $s\to-\infty$ as $t\downarrow T_-$. For $\tau\in(T_-,t)$,
choose $m$ so that $t_{m+1}<\tau\le t_m$. Summing over the
full steps gives
\[
 z(t)-z(t_m)
 =\sum_{i=0}^{m-1}\big(z(t_i)-z(t_{i+1})\big)
 \ge c\sum_{i=0}^{m-1}\mathcal J_U(t_{i+1},t_i)
 =c\mathcal J_U(t_m,t).
\]
On the remaining interval, local comparability gives
$|z(t_m)-z(\tau)|+\mathcal J_U(\tau,t_m)\lesssim\lambda(\tau)$.
This proves the first of the two bounds
\begin{equation}\label{eq:backward-steps}
 \begin{aligned}
 z(t)-z(\tau)&\ge c\mathcal J_U(\tau,t)-C\lambda(\tau),\\
 \lambda(\tau)&\lesssim\lambda(t)+(t-\tau)^{\frac13}.
 \end{aligned}
\end{equation}
For the second bound, apply the forward comparison starting
at $\tau$ if $t-\tau\le\delta\lambda(\tau)^3$. Otherwise
$\lambda(\tau)\le\delta^{-\frac13}(t-\tau)^{\frac13}$.

We apply Corollary~\ref{cor:cone-reg} at two different scales.
For $\ell>0$, set $\tau=t-\ell^3\theta$ and
\[
 w(\theta,x)=\ell^{\frac12}U(\tau,z(t)-\ell x),\quad
 \mu(\theta)=\frac{\lambda(\tau)}{\ell},\quad
 Z(\theta)=\frac{z(t)-z(\tau)}{\ell}.
\]
Since the normalized profiles of $w$ are reflections of those
of $U$ and $\mathcal J_w(0,\theta)=\ell^{-1}\mathcal J_U(\tau,t)$,
\eqref{eq:backward-steps} gives
\[
 \mu(\theta)\lesssim\mu(0)+\theta^{\frac13},\quad
 Z(\theta)\ge c\mathcal J_w(0,\theta)-C\big(\mu(0)+\theta^{\frac13}\big).
\]
Thus \eqref{eq:cone-width} and \eqref{eq:cone-action} hold
uniformly in $\ell$, since $\theta^{\frac13}\le1+\theta$.
Moreover, $Z(0)=0$ and the local existence time forces
$\mu(\theta)\to0$ at a finite endpoint. Taking $\ell=\lambda(t)$
in part~2 of the corollary gives, for each integer $k\ge0$,
\begin{equation}\label{eq:localpoly}
 \|v(s)\|_{H^k(y>-R)}\le C_k(1+R)^{C_k}\quad(R\ge1).
\end{equation}
For a point at distance $r$ ahead of the wave, take instead
$\ell=\frac{r}{A_0}$, where $A_0>2C_1+1$ and $C_1$ is the
constant in part~1 for $k=1$. If $r\ge d_0\lambda(t)$ with
$d_0\ge A_0$, then $\mu(0)\le1$ and
$(-A_0-1,-A_0+1)\subset(-\infty,-C_1(1+\mu(0)))$.
The uniform $H^1$ bound on this interval and Sobolev embedding
give $\ell^{\frac12}|U(t,z(t)+r)|=|w(0,-A_0)|\lesssim1$, whence
\begin{equation}\label{eq:farbase}
 |U(t,z(t)+r)|\lesssim r^{-\frac12}\quad(r\ge d_0\lambda(t)).
\end{equation}

We can now differentiate the modulation conditions. On compact
subintervals of $I_0$, the quantities $\lambda,\lambda^{-1},z$
are bounded, so \eqref{eq:localpoly} bounds
$\|U(t)\|_{H^k([j,j+1])}$ by a polynomial in $1+|j|$, uniformly
in time. Interpolation between $L^2$ continuity and the bound
at order $k+1$ gives continuity at order $k$. Using three
additional derivatives gives the same continuity and polynomial
bounds for $-U_{xxx}-(U^5)_x$. The distributional equation
therefore yields $U\in\mathcal C^1_{\rm loc}(I_0;H^k_{\rm loc})$.

For $\phi\in\{\psi_1,\psi_2,Q\}$, write
\[
 (v,\phi)=\sum_{j\in\mathbb Z}\int_j^{j+1}U(t,x)\lambda^{-\frac{1}{2}}
             \phi\left(\frac{x-z}{\lambda}\right)\,dx .
\]
By exponential decay of $\phi$ and its derivatives, the series
converges locally uniformly even after one differentiation
in $t,\lambda$ or $z$. The pairings
are thus $\mathcal C^1$ in these independent variables. Since
the parameter Jacobian in normalized coordinates converges
to $\operatorname{Id}_2$, the implicit function theorem and the definition of
$b$ give $\lambda,z,b\in\mathcal C^1$.

Set $\alpha=\frac{\lambda_s}{\lambda}$ and
$\gamma=\frac{z_s}{\lambda}-1$. With $A=\partial_y L$ as in
Lemma~\ref{lem:weightedlinear}, the perturbation satisfies
\begin{equation}\label{eq:ve}
 \begin{aligned}
 \varepsilon_s&=A\varepsilon+\alpha\Lambda(Q+\varepsilon)
   +\gamma(Q+\varepsilon)'-\partial_y\mathcal N(\varepsilon),\\
 \mathcal N(\varepsilon)&=(Q+\varepsilon)^5-Q^5-5Q^4\varepsilon .
 \end{aligned}
\end{equation}
Testing \eqref{eq:ve} against $\psi_1,\psi_2$ and using
$(\varepsilon_s,\psi_i)=0$ gives a linear system for
$\alpha,\gamma$. Fix a bounded interval $K$ containing both
supports. After integration by parts, the coefficient matrix
is $\operatorname{Id}_2+O(\|\varepsilon\|_{L^2(K)})$ and the pairings with
$A\varepsilon$ are $O(\|\varepsilon\|_{L^2(K)})$. By
\eqref{eq:localpoly} and Sobolev embedding, $\varepsilon$ is
uniformly bounded on $K$, so
$|(\mathcal N(\varepsilon),\psi_i')|\lesssim\|\varepsilon\|_{L^2(K)}^2$.
Since $\|\varepsilon\|_2\to0$ as $s\to-\infty$, the system
is uniformly invertible for all sufficiently negative $s$, and
\[
 |\alpha|+|\gamma|\lesssim\|\varepsilon\|_{L^2(K)}
 \le\|\varepsilon\|_2 .
\]

For $s_*$ sufficiently negative, set
$D=\sup_{s\le s_*}\|\varepsilon(s)\|_2$, so $D\to0$ as
$s_*\to-\infty$. The
constants in \eqref{eq:backward-steps}--\eqref{eq:farbase}
are independent of $s_*$ since the compact set of profiles
is fixed. As $z_s=\lambda(1+\gamma)>0$ for $s\le s_*$,
we may use the center as an independent variable, with
\begin{equation}\label{eq:travel}
 \left|\frac{d\lambda}{dz}\right|\le CD, \quad
 \frac{dt}{dz}=\frac{\lambda^2}{1+\gamma}.
\end{equation}

\noindent\textbf{Exponential decay ahead of the solitary wave.}
To use the exponential weight in Lemma~\ref{lem:weightedlinear},
we need to improve \eqref{eq:farbase} up to distances of order
$\log(\frac1D)$ in the rescaled variable.
By \eqref{eq:travel}, the Airy kernel decays exponentially
between the core of the wave at earlier times and a point far
ahead of $z(t)$. To estimate the contribution of the right tail
to Duhamel's formula, put $t_*=t(s_*)$ and set
\[
 \mathfrak M(d)=
 \sup_{\substack{T_-<t\le t_*\\ r\ge d\lambda(t)}}
 r^{\frac12}|U(t,z(t)+r)|\quad(d\ge d_0).
\]
By \eqref{eq:farbase}, $\mathfrak M$ is uniformly bounded.
We claim that there are constants $c_0,c,C>0$ independent of
$s_*$ such that
\begin{equation}\label{eq:tail-recursion}
 \mathfrak M(d)\le Ce^{-cd}
      +Cd^{-\frac12}\mathfrak M\big(\tfrac d2\big)^5
 \quad\left(2d_0\le d\le\frac{c_0}{D}\right).
\end{equation}

Fix $x=z(t)+r$ with $r\ge d\lambda(t)$. For $T_-<\tau<t$,
write $q=x-z(\tau)\ge r$ and $\sigma=t-\tau$.
By \eqref{eq:travel}, taking $c_0$ sufficiently small gives
\[
 \lambda(\tau)\le\frac rd+CD(q-r)\le\frac qd,\quad
 \sigma\lesssim\int_r^q\frac{\xi^2}{d^2}\,d\xi
             \lesssim\frac{q^3}{d^2}.
\]
For $\rho=2^j r$, $j\ge0$, the set
$I_\rho=\{\tau\in(T_-,t):\rho\le x-z(\tau)<2\rho\}$ is an
interval by monotonicity of $z$, with $|I_\rho|\lesssim\rho^3d^{-2}$
by the bound on $\sigma$. On $I_\rho$ the displacement is at
most $\rho$ and the width at most $\frac{2\rho}{d}$. Applying
\eqref{eq:backward-steps} on compact subintervals and passing
to the limit, we obtain
\[
 \int_{I_\rho}\!\int_{\R}|U(\tau,y)|^6\,dy\,d\tau\lesssim\rho,\quad
 \int_{I_\rho}\!\int_{\R}|U(\tau,y)|^5\,dy\,d\tau\lesssim\rho^{\frac32}d^{-\frac12},
\]
where the second estimate follows from the first by H\"older's
inequality and mass conservation.

The kernel $K_\sigma$ of $\mathcal U(\sigma)$ satisfies, for
$\sigma>0$,
\[
 \begin{aligned}
 |K_\sigma'(X)|&\lesssim \sigma^{-\frac23}
   \exp\big(-cX^{\frac32}\sigma^{-\frac12}\big) &&(X\ge0),\\
 |K_\sigma'(X)|&\lesssim \sigma^{-\frac23}
                 +\sigma^{-\frac34}|X|^{\frac14} &&(X\in\R).
 \end{aligned}
\]
By scaling, it suffices to estimate the oscillatory integral
\[
 K_1'(X)=\frac1{2\pi}\lim_{R\to\infty}\int_{-R}^{R}i\xi e^{i(\xi^3+X\xi)}\,d\xi .
\]
For $X\ge1$ we shift the contour up by $i\sqrt{\frac X3}$.
The vertical integrals at $\pm R$ are $O_X(R^{-1})$, and
on the shifted line the exponential has modulus
$\exp(-\frac{2}{3\sqrt3}X^{\frac32}-\sqrt{3X}\,\xi^2)$.
For $X\le-1$ the substitution $\xi=|X|^{\frac12}\eta$ gives
a prefactor $|X|$ and phase $|X|^{\frac32}(\eta^3-\eta)$.
Stationary phase at the two nondegenerate critical points
and integration by parts elsewhere give $O(|X|^{\frac14})$.
For bounded $X$, integration by parts on the tails suffices.

To pass to the limit in Duhamel's formula at $T_-$, apply
the weak convergence \eqref{eq:cone-weak}, established in the
proof of Corollary~\ref{cor:cone-reg}, to the reflected solution
with $\ell=1$. For fixed $t$, the reflection
$\mathcal R f(x)=f(z(t)-x)$ satisfies
$\mathcal U(-\theta)\mathcal R=\mathcal R\mathcal U(\theta)$,
so $\mathcal U(t-a)U(a)\rightharpoonup0$ in $L^2$ as
$a\downarrow T_-$. For real
$\varphi\in\mathcal C_c^\infty(x-\frac r8,x+\frac r8)$, we have
\[
 \big(U(t)-\mathcal U(t-a)U(a),\varphi\big)
 =\int_a^t\big(U(\tau)^5,\partial_y\mathcal U(\tau-t)\varphi\big)\,d\tau .
\]
This identity follows by density since $U^5\in\mathcal Y([a,t])$
and \eqref{red:linear} places
$\partial_y\mathcal U(\tau-t)\varphi$ in
$L_y^\infty L_\tau^2([a,t])$. To identify the weak limit
pointwise, we estimate
\[
 -\int_{T_-}^t\!\int_{\R}K_{t-\tau}'(x-y)U(\tau,y)^5\,dy\,d\tau .
\]
For $\tau\in I_\rho$ split the spatial integral at
$y=z(\tau)+\frac q2$. To the left of this point we have
$x-y\ge\frac q2$ and $\sigma\lesssim\rho^3 d^{-2}$, so
$|K_\sigma'(x-y)|\lesssim\rho^{-2}e^{-cd}$. The fifth-power
bound on $I_\rho$ gives a contribution
$O(\rho^{-\frac12}e^{-cd})$.

On the remaining half-line put $\xi=y-z(\tau)$. Since
$\xi\ge\frac q2\ge\frac d2\lambda(\tau)$ and $|x-y|\le\xi$,
we have
\begin{align*}
 &\int_{z(\tau)+\frac q2}^\infty
       |K_\sigma'(x-y)|\,|U(\tau,y)|^5\,dy\\
 &\quad\lesssim\mathfrak M\big(\tfrac d2\big)^5
    \int_{\frac q2}^\infty
       \big(\sigma^{-\frac23}+\sigma^{-\frac34}\xi^{\frac14}\big)
        \xi^{-\frac52}\,d\xi\\
 &\quad\lesssim\mathfrak M\big(\tfrac d2\big)^5
       \big(\sigma^{-\frac23}\rho^{-\frac32}
           +\sigma^{-\frac34}\rho^{-\frac54}\big).
\end{align*}
Integrating over $0<\sigma\lesssim\rho^3d^{-2}$ gives at most
$C\rho^{-\frac12}d^{-\frac12}\mathfrak M(\frac d2)^5$.
Both contributions are summable since
$\sum_{j=0}^{\infty}(2^j r)^{-\frac12}\lesssim r^{-\frac12}$.

The same integrable majorants apply when $x$ in the kernel
is replaced by $x'$ with $|x'-x|<\frac r8$, keeping $q$ and
the splitting point fixed. Indeed, $x'-y\gtrsim q$ in the
first region and $|x'-y|\lesssim\xi$ in the second. Thus
we may substitute
\[
 \partial_y\mathcal U(\tau-t)\varphi(y)
 =-\int_{\R}K_{t-\tau}'(x'-y)\varphi(x')\,dx'
\]
in the tested formula, apply Fubini's theorem and let
$a\downarrow T_-$. Since the free term converges weakly to
zero, the double integral represents $U(t)$ in distributions
near $x$. Both sides are continuous there, by dominated
convergence for the integral and \eqref{eq:localpoly} for
$U(t)$. The identity therefore holds at $x$. Multiplying the
bound by $r^{\frac12}$ and taking the supremum proves
\eqref{eq:tail-recursion}.

Choose $M_0\ge1$ with $\mathfrak M(d)\le M_0$ for all
$d\ge d_0$ and all sufficiently negative $s_*$. Fix
$d_1\ge2d_0$ so large that
$Cd_1^{-\frac12}(2M_0)^4\le\frac12$ and
$Ce^{-\frac12 cd_1}\le M_0$. For
$0<c_1\le\min(\frac c2,\frac{\log 2}{d_1})$ we have
$\mathfrak M(d)\le2M_0e^{-c_1d}$ on $[d_0,d_1]$.
If this bound holds at $\frac d2$, then for
$d_1\le d\le\frac{c_0}{D}$ the two terms in
\eqref{eq:tail-recursion} are each at most $M_0e^{-c_1d}$.
Induction on dyadic intervals thus yields
\begin{equation}\label{eq:tail-exp}
 |v(s,y)|\lesssim y^{-\frac12}e^{-c_1y}
 \quad\left(s\le s_*,\ d_0\le y\le\frac{c_0}{D}\right).
\end{equation}

We can now truncate $\varepsilon$ at a distance of order
$\log(\frac1D)$ on either side of the center. On the right,
\eqref{eq:tail-exp} offsets the growth of the exponential
weight, while on the left the weight itself controls the
truncation error. This allows us to isolate the contribution
of $bP$ to the evolution of $\lambda$. Here and below we write
$\omega(y)=e^{-\frac{\langle y\rangle}{6}}$, where
$\langle y\rangle=(1+y^2)^{\frac12}$.

\begin{proposition}\label{prop:mod}
For the parameters in \eqref{eq:params}, there exists $\ell_\lambda>0$
such that, as $s\to-\infty$,
\begin{equation}\label{eq:law}
 b(s)=-\frac1{2|s|}+O(|s|^{-\frac74}), \quad
 \lambda(s)=\ell_\lambda |s|^{-\frac12}\big(1+O(|s|^{-\frac34})\big).
\end{equation}
Moreover,
\begin{equation}\label{eq:errors}
 \begin{aligned}
 |\alpha+b|+|\gamma|+\|\omega h\|_{H^2}
 &\lesssim |b|^{\frac74},\\
 b_s&=-2b^2+O(|b|^{\frac{11}{4}}).
 \end{aligned}
\end{equation}
\end{proposition}

\begin{proof}
We first estimate the remainder uniformly on $(-\infty,s_*]$
in terms of $D$. The equation for $b$ will then show that
$\|\varepsilon(s)\|_2$ attains its maximum on this interval at
$s_*$, allowing us to express the errors in terms of $|b(s_*)|$.

\stepinproof{Localization and commutator estimates}
Set $J=\log(\frac1D)$. With $c_0,c_1$ fixed as in
\eqref{eq:tail-exp}, choose first $K_+>\max(60,\frac{18}{c_1})$,
then $0<a<\frac{1}{8K_+}$ and $K_->\frac{20}{a}$.
These choices fix $C,\nu$ in Lemma~\ref{lem:weightedlinear}
independently of $s_*$. For $s_*$ sufficiently negative,
$[K_+J-2,K_+J+3]\subset[d_0,\frac{c_0}{D}]$. By
\eqref{eq:tail-exp} and the exponential decay of $Q$,
uniformly for $s\le s_*$ we have
\[
 \|\varepsilon\|_{L^2([K_+J-2,K_+J+3])}\lesssim D^9 .
\]
Choose a smooth cutoff $0\le\chi\le1$ equal to one on
$[-K_-J,K_+J]$ and zero outside the interval enlarged by one
at each end, with uniformly bounded derivatives. Keeping $\chi$
fixed for all $s\le s_*$, set
\[
 f=\chi\varepsilon, \quad H_*=\sup_{s\le s_*}\|f(s)\|_{H^2_a}.
\]
We have, uniformly on this time interval,
\begin{equation}\label{eq:cut}
 \begin{aligned}
 \|f\|_{H^2}+H_*&\lesssim D^{\frac12},\\
 \|[A,\chi]\varepsilon\|_{H^1_a}
   +\|\omega(1-\chi)\varepsilon\|_{H^2}
   &\lesssim D^4 .
 \end{aligned}
\end{equation}
Indeed, by \eqref{eq:localpoly}, $\|f\|_{H^6}\lesssim(1+J)^C$.
Interpolating with $\|f\|_2\le D$ and using
$e^{ay}\lesssim D^{-\frac18}$ on the support of $f$, we obtain
\[
 \|f\|_{H^2}\lesssim D^{\frac23}(1+J)^C, \quad
 H_*\lesssim D^{\frac23-\frac18}(1+J)^C .
\]
Since $\frac23-\frac18>\frac12$, this proves the first line
of \eqref{eq:cut}.

For the commutator we need three derivatives on each transition
interval. On $I_+=[K_+J,K_+J+1]$ we localize to the larger
interval above and interpolate between the $O(D^9)$ bound in
$L^2$ and the uniform $H^6$ bound from \eqref{eq:localpoly}
with $R=1$. This gives $O(D^{\frac92})$ in $H^3$. On
$I_-=[-K_-J-1,-K_-J]$ the $H^3$ norm grows at most polynomially
in $J$, while $e^{ay}\le D^{20}$. Hence
\[
 \|e^{ay}\varepsilon\|_{H^3(I_+)}\lesssim D^{\frac{35}{8}}, \quad
 \|e^{ay}\varepsilon\|_{H^3(I_-)}\lesssim D^{20}(1+J)^C.
\]
Since
\[
 [A,\chi]\varepsilon=-3\chi'\varepsilon''-3\chi''\varepsilon'
            +\big((1-5Q^4)\chi'-\chi'''\big)\varepsilon ,
\]
these bounds control the commutator in $H^1_a$. As $K_->K_+$,
the support of $1-\chi$ lies in $|y|\ge K_+J$.
Applying \eqref{eq:localpoly} on unit intervals bounds the
last term in \eqref{eq:cut} by
\[
 C\sum_{j=\lfloor K_+J\rfloor}^{\infty}(1+j)^C e^{-\frac j6}
 \lesssim (1+J)^C e^{-\frac{K_+J}{6}}\lesssim D^4 .
\]

For small $D$ we have $\chi=1$ on the fixed interval $K$
containing the supports of $\psi_1,\psi_2$. The local bound
obtained by testing \eqref{eq:ve} therefore gives
\begin{equation}\label{eq:modpre}
 |\alpha|+|\gamma|\lesssim\|f\|_{L^2(K)}\lesssim H_* .
\end{equation}

\stepinproof{Weighted estimates for the remainder}
To estimate $h$, we decompose $f$ into $\Pi f$ and $(1-\Pi)f$.
Since $\chi$ is fixed in time, \eqref{eq:ve} gives
\begin{equation}\label{eq:fe}
 f_s=Af+\alpha\Lambda Q+\gamma Q'+G_\chi ,
\end{equation}
where
\[
 G_\chi=-[A,\chi]\varepsilon+(\chi-1)(\alpha\Lambda Q+\gamma Q')
   +\chi(\alpha\Lambda\varepsilon+\gamma\varepsilon'
                            -\partial_y\mathcal N(\varepsilon)).
\]
Since \eqref{eq:weightedsource} gains one derivative, it
suffices to estimate the forcing in $H^1_a$. We claim that
\begin{equation}\label{eq:GG}
 \sup_{s\le s_*}\|G_\chi(s)\|_{H^1_a}
 \lesssim D^4+(1+J)H_*^2+D^2H_* .
\end{equation}
Replace $\chi\Lambda\varepsilon$, $\chi\varepsilon'$ and
$\chi\partial_y\mathcal N(\varepsilon)$ in $G_\chi$ by
$\Lambda f$, $f'$ and $\partial_y\mathcal N(f)$, respectively.
The differences are supported on $I_+\cup I_-$. Applying the
weighted bounds of Step~1 to one factor and \eqref{eq:localpoly}
to the others gives an error in $H^1_a$ of at most
$C(1+J)^C D^{\frac{35}{8}}\lesssim D^4$, including the factor
$y$ in $\Lambda$. The terms involving $[A,\chi]$ and $\chi-1$
satisfy the same bound by \eqref{eq:cut} and the decay of $Q$.
Since $|y|\lesssim1+J$ on the support of $f$, \eqref{eq:modpre}
bounds $\alpha\Lambda f+\gamma f'$ in $H^1_a$ by
$C(1+J)H_*^2$.

For $2\le j\le4$ we can place the weight on every factor of
$f$ since $Q^{5-j}e^{-(j-1)ay}$ is bounded in $W^{2,\infty}$,
whereas for the pure quintic we place it on just one factor.
The algebra property of $H^2$ then yields
\[
 \|e^{ay}Q^{5-j}f^j\|_{H^2}\lesssim H_*^j, \quad
 \|e^{ay} f^5\|_{H^2}\lesssim H_*\|f\|_{H^2}^4
                    \lesssim D^2H_* .
\]
Using $e^{ay}\partial_y=(\partial_y-a)e^{ay}$ and
$H_*\lesssim D^{\frac12}$ proves \eqref{eq:GG}.

By \eqref{eq:localpoly} and \eqref{eq:ve},
$f\in\mathcal C_{\rm loc}H^3_a\cap\mathcal C^1_{\rm loc}L^2_a$.
Since $1-\Pi$ annihilates $\Lambda Q,Q'$ and commutes with
$T(t)$, Duhamel's formula for \eqref{eq:fe} gives, for
$\sigma<s\le s_*$,
\[
 (1-\Pi)f(s)=T(s-\sigma)(1-\Pi)f(\sigma)
     +\int_\sigma^s T(s-r)(1-\Pi)G_\chi(r)\,dr .
\]
By \eqref{eq:weightedsource} and \eqref{eq:cut}, the initial
term tends to zero in $H^2_a$ as $\sigma\to-\infty$. Since
$(1+t^{-\frac12})e^{-\nu t}$ is integrable on $(0,\infty)$,
\eqref{eq:GG} gives absolute convergence in $H^2_a$ and
\[
 F_*=\sup_{s\le s_*}\|(1-\Pi)f(s)\|_{H^2_a}
 \lesssim D^4+(1+J)H_*^2+D^2H_* .
\]

By \eqref{eq:weighteddual}, the coefficient of $P$ in $\Pi f$
is $\frac{(f,Q)}p=b+O(D^4)$, since $\omega^{-1}Q\in L^2$
and \eqref{eq:cut} controls $\omega(1-\chi)\varepsilon$.
By the choice of $\psi_1,\psi_2$, the coefficients of
$\Lambda Q$ and $Q'$ are, respectively,
\[
 (\Pi f,\psi_i)=-((1-\Pi)f,\psi_i)=O(F_*)\quad(i=1,2),
\]
where we used $(f,\psi_i)=(\varepsilon,\psi_i)=0$.
Since all three modes belong to $H^2_a$ and
$|b|\lesssim D^2$ by \eqref{eq:exactmass}, we obtain
\begin{equation}\label{eq:Estar}
 \sup_{s\le s_*}\|f-bP\|_{H^2_a}\lesssim F_*+D^4, \quad
 H_*\lesssim D^2+F_* .
\end{equation}
Inserting the bound for $F_*$ into the second inequality,
we can absorb the terms containing $H_*$ since \eqref{eq:cut}
gives
\[
 (1+J)H_*+D^2\lesssim(1+J)D^{\frac12}+D^2=o(1)
 \quad(s_*\to-\infty).
\]
Hence $H_*\lesssim D^2$ and
$F_*\lesssim(1+J)D^4\lesssim D^{\frac72}$. As $a<\frac16$,
multiplication by $\omega(y)e^{-ay}$ is
bounded on $H^2$. Writing $h=f-bP+(1-\chi)\varepsilon$ and
using \eqref{eq:Estar} and \eqref{eq:cut}, we conclude that
\begin{equation}\label{eq:hweighted}
 \sup_{s\le s_*}\|\omega h(s)\|_{H^2}
 \lesssim D^{\frac72}.
\end{equation}

\stepinproof{The modulation equation and the concentration rate}
Since $|b|\lesssim D^2$ and $\omega P\in H^2$,
\eqref{eq:hweighted} gives $\|\omega\varepsilon\|_{H^2}\lesssim D^2$.
Testing \eqref{eq:ve} against $\psi_i$ and using
$AP=\Lambda Q$, we obtain
\[
 (\alpha+b)(\Lambda Q,\psi_i)+\gamma(Q',\psi_i)
 =-(Ah+\alpha\Lambda\varepsilon+\gamma\varepsilon'
                 -\partial_y\mathcal N(\varepsilon),\psi_i).
\]
Moving $A$ onto $\psi_i$ in the pairing, we bound the first
term on the right by $O(D^{\frac72})$ using \eqref{eq:hweighted}.
On the fixed supports of the test functions the remaining
terms are $O(D^4)$ by \eqref{eq:modpre} and $H_*\lesssim D^2$.
The left side equals $\alpha+b$ for $i=1$ and $\gamma$ for
$i=2$, whence
\[
 |\alpha+b|+|\gamma|\lesssim D^{\frac72}.
\]

Pairing \eqref{eq:ve} with $Q$ and using $A^*Q=0$ and
$Q\perp\Lambda Q,Q'$, we find
\[
 p b_s=\alpha(\Lambda\varepsilon,Q)+\gamma(\varepsilon',Q)
              +(\mathcal N(\varepsilon),Q').
\]
The bounds in \eqref{eq:localpoly} and the decay of $Q$
justify the integrations by parts. Substituting
$\varepsilon=bP+h$ and the estimates for $\alpha,\gamma$,
we retain the contributions of $-b^2\Lambda P$ and the
quadratic term $10b^2Q^3P^2$ in $\mathcal N(\varepsilon)$.
By \eqref{eq:weightedP},
\begin{equation}\label{eq:sign}
 p b_s=-b^2\big(\Lambda P+(10Q^3P^2)',Q\big)+O(D^{\frac{11}{2}})
       =-2p b^2+O(D^{\frac{11}{2}}).
\end{equation}
Indeed, $Q$ and its derivatives absorb up to five factors of
$\omega^{-1}$ as well as the factor $y$ in $\Lambda$. By
Sobolev embedding and \eqref{eq:hweighted}, the errors in the
quadratic terms are $O(D^2D^{\frac72})$, while the terms of
degree at least three are $O(D^6)$.

To express the errors in terms of $|b|$, choose a maximizer
$\sigma$ of $-b$ on $(-\infty,s_*]$. Such a point exists
since $-b$ is continuous, positive and tends to zero at
$-\infty$. By \eqref{eq:exactmass}, $-b(\sigma)=\frac{D^2}{2p}$,
so \eqref{eq:sign} gives $b_s(\sigma)<0$ for small $D$ since
$D^{\frac{11}{2}}=o(D^4)$. The maximum must therefore occur at
$s_*$, and $D^2=2p|b(s_*)|$. At $s=s_*$ the errors
$D^{\frac72}$ and $D^{\frac{11}{2}}$ are thus
$O(|b|^{\frac74})$ and $O(|b|^{\frac{11}{4}})$, respectively.
Since $s_*$ was arbitrary, this proves \eqref{eq:errors}.

Finally, integrating $(\frac1b)_s=2+O(|b|^{\frac34})=2+o(1)$
gives $b\sim\frac1{2s}$. Substitution into the error term
and a second integration yield $\frac1b=2s+O(|s|^{\frac14})$,
which proves the first asymptotic in \eqref{eq:law}. Since
$\alpha=-b+O(|b|^{\frac74})$, we have
$\partial_s\log(\lambda |s|^{\frac12})=O(|s|^{-\frac74})$.
The logarithm thus converges to a finite limit at $-\infty$
with error $O(|s|^{-\frac34})$, giving the second asymptotic
with $\ell_\lambda>0$.
\end{proof}

\subsection{Recovery of finite energy and classification}
\label{sec:recover-energy}

While \eqref{eq:errors} controls $h$ near the wave, the weight
degenerates at $-\infty$. To recover a derivative on the whole
line, we subtract the contribution of $bP$ in physical variables.
By $(LP)'=\Lambda Q$, this cancels the leading modulation term.
Although $P\notin L^2$, its spatial difference quotients
belong to $L^2$ since $P'\in L^2$.

\begin{proposition}\label{prop:recover-energy}
The left endpoint $T_-$ is finite, and $U$ belongs to $H^1$
throughout its lifespan, blows up at $T_-$ and coincides with
$S$ up to the symmetries of \eqref{intro:eq}.
\end{proposition}

\begin{proof}
Write $T=T_-$ and $\beta=|b|$. By \eqref{eq:law},
$\beta\asymp |s|^{-1}$ and $\lambda^3$ is integrable at $-\infty$.
Since $\frac{dt}{ds}=\lambda^3$, we have $T>-\infty$ and
\[
 t(s)-T=\int_{-\infty}^s\lambda(\sigma)^3\,d\sigma
       =2\ell_\lambda^3|s|^{-\frac12}\big(1+O(|s|^{-\frac34})\big).
\]
It follows that $\lambda(t)=\frac{t-T}{2\ell_\lambda^2}+O((t-T)^{\frac52})$.
To separate the solitary wave from the perturbation, we return
to physical variables by setting
\[
 (\mathcal T f)(t)=T_{\lambda(t),z(t)}^{-1}f(s(t),\cdot),\quad
 R=U-\mathcal T Q=\mathcal T\varepsilon,\quad B=\mathcal T(bP).
\]
On each time slice $\mathcal T$ preserves the spatial $L^2$ norm
and $\partial_x\mathcal T f=\lambda^{-1}\mathcal T(f_y)$.
Thus \eqref{eq:exactmass} and the decay of $P'$ give
\begin{equation}\label{eq:recover-trace}
 \|R(t)\|_2=(2p\beta)^{\frac12}\longrightarrow0,\quad
 \|B_x(t)\|_2=\frac{\beta}{\lambda}\|P'\|_2\longrightarrow0
 \quad(t\downarrow T).
\end{equation}

Fix a sufficiently negative integer $s_0$ and put $t_0=t(s_0)$
and $I=(T,t_0]$. To control the quintic term after taking
spatial difference quotients, we shall prove that
\begin{equation}\label{eq:recover-small}
 \|R\|_{\mathcal S(I)}+\|B_x\|_{\mathcal S(I)}
       \lesssim |s_0|^{-\frac3{10}} .
\end{equation}
We partition $I$ into the intervals $I_k=[t(k),t(k+1)]$,
$k<s_0$, and write $\lambda_k=\lambda(k)$ and $\beta_k=\beta(k)$.
By \eqref{eq:law} and \eqref{eq:errors}, on $[k,k+1]$ we have
$\lambda\asymp\lambda_k$, $\beta\asymp\beta_k$ and
$|z(s)-z(k)|\lesssim\lambda_k$, while $|I_k|\lesssim\lambda_k^3$.
The exponential decay of $Q$ and $P'$ therefore gives
\[
 |(\mathcal T Q)(t,x)|+\frac{\lambda_k}{\beta_k}|B_x(t,x)|
 \lesssim\lambda_k^{-\frac12}
    \exp\left(-c\frac{|x-z(k)|}{\lambda_k}\right)
 \quad(t\in I_k).
\]
Taking the $\mathcal S(I_k)$ norm gives
$\|\mathcal T Q\|_{\mathcal S(I_k)}\lesssim1$ and
$\|B_x\|_{\mathcal S(I_k)}\lesssim\frac{\beta_k}{\lambda_k}$.

The bound on $\mathcal T Q$ allows us to estimate $R$ by
stability on each $I_k$. Since $Q''+Q^5=Q$, the defect of
$\mathcal T Q$ as an approximate solution is
\[
 (\partial_t+\partial_x^3)\mathcal T Q+\partial_x(\mathcal T Q)^5
   =-\lambda^{-3}\mathcal T(\alpha\Lambda Q+\gamma Q').
\]
By \eqref{eq:errors}, the $L_t^1L_x^2(I_k)$ norm of this defect
is at most $C\int_k^{k+1}(|\alpha(s)|+|\gamma(s)|)\,ds\lesssim\beta_k$.
Since $\|R(t(k))\|_2\lesssim\beta_k^{\frac12}$,
Lemma~\ref{red:stab} with $\kappa=1$ yields
$\|R\|_{\mathcal S(I_k)}\lesssim\beta_k^{\frac12}$ uniformly
in $k<s_0$. Since $\beta_k^{\frac12}$ and
$\frac{\beta_k}{\lambda_k}$ are both $O(|k|^{-\frac12})$,
\eqref{red:subdivision} gives
\[
 \|R\|_{\mathcal S(I)}^5+\|B_x\|_{\mathcal S(I)}^5
 \le\sum_{k=-\infty}^{s_0-1}
 \left(\|R\|_{\mathcal S(I_k)}^5+\|B_x\|_{\mathcal S(I_k)}^5\right)
 \lesssim\sum_{k=-\infty}^{s_0-1}|k|^{-\frac52}
 \lesssim |s_0|^{-\frac32},
\]
which proves \eqref{eq:recover-small}.

By \eqref{eq:recover-small}, the difference quotient of $R^5$
will carry a small factor $\|R\|_{\mathcal S(I)}^4$. To handle
the mixed terms in $U^5$, we isolate the leading interaction
with $bP$ in rescaled variables by writing
\[
 \begin{aligned}
 \mathcal D&=(Q+\varepsilon)^5-Q^5-\varepsilon^5-5bQ^4P\\
           &=5Q^4h+\sum_{j=2}^4\binom5j Q^{5-j}\varepsilon^j .
 \end{aligned}
\]
Since $\omega P\in H^2$, \eqref{eq:errors} gives
$\|\omega h\|_{H^2}\lesssim\beta^{\frac74}$ and
$\|\omega\varepsilon\|_{H^2}\lesssim\beta$.
For $1\le j\le4$ we have $Q^{5-j}\omega^{-j}\in W^{2,\infty}$,
so the algebra property of $H^2(\R)$ yields
$\|\mathcal D\|_{H^2}\lesssim\beta^{\frac74}$.

On the other hand, differentiating $B=\mathcal T(bP)$ gives
\[
 (\partial_t+\partial_x^3)B
  =\lambda^{-3}\mathcal T
     \big[b(P^{(3)}-P')+b_sP-\alpha b\Lambda P-\gamma bP'\big].
\]
Since $P^{(3)}-P'=-\Lambda Q-5(Q^4P)'$, subtracting this
equation from that for $R$ cancels the derivative of $5bQ^4P$
and changes the coefficient of $\Lambda Q$ from $\alpha$ to
$\alpha+b$. Using the defect of $\mathcal T Q$, we obtain in
distributions
\begin{equation}\label{eq:recover-r}
 \begin{gathered}
 (\partial_t+\partial_x^3)(R-B)+\partial_x(R^5)
      =\mathcal G,\quad \mathcal G=\lambda^{-3}\mathcal T G,\\
 G=(\alpha+b)\Lambda Q+\gamma Q'-\partial_y\mathcal D
          -b_sP+\alpha b\Lambda P+\gamma bP'.
 \end{gathered}
\end{equation}
The terms involving $P$ and $\Lambda P$ may prevent $G$ from
belonging to $L^2$, but their derivatives decay exponentially.
Since $|b_s|+|\alpha b|+|\gamma b|\lesssim\beta^2$,
\eqref{eq:errors} and the bound on $\mathcal D$ give
$\|G_y\|_2\lesssim\beta^{\frac74}$. By local Sobolev continuity,
the restrictions of $G_y$ to bounded intervals are strongly
measurable, hence so is their $L^2$ limit on the line.
Returning to physical variables and using $dt=\lambda^3\,ds$,
we obtain
\begin{equation}\label{eq:recover-source}
 \int_T^{t_0}\|\partial_x\mathcal G(t)\|_2\,dt
 =\int_{-\infty}^{s_0}\lambda(s)^{-1}\|G_y(s)\|_2\,ds
 \lesssim\int_{-\infty}^{s_0}|s|^{-\frac54}\,ds
 \lesssim |s_0|^{-\frac14}.
\end{equation}

Since $B\notin L^2$, we apply spatial difference quotients
directly to \eqref{eq:recover-r}. For $\rho\ne0$ set
$D_\rho f(x)=\frac{f(x+\rho)-f(x)}{\rho}$ and
$Z_\rho=D_\rho(R-B)$. The identity
\[
 D_\rho B(t,x)=\int_0^1 B_x(t,x+\theta\rho)\,d\theta
\]
and its analogue for $\mathcal G$ give
$\|D_\rho B\|_{\mathcal S(I)}\le\|B_x\|_{\mathcal S(I)}$ and
$\|D_\rho\mathcal G\|_{L_t^1L_x^2(I)}
\le\|\partial_x\mathcal G\|_{L_t^1L_x^2(I)}$.
On each $J=[a,t_0]\subset I$ we have
$R,B_x\in\mathcal X(J)$, hence $Z_\rho\in\mathcal X(J)$
for fixed $\rho$. Factoring the difference of fifth powers
and applying \eqref{red:prod}, we obtain
\[
 \|D_\rho(R^5)\|_{\mathcal Y(J)}
 \lesssim\|R\|_{\mathcal S(J)}^4\|D_\rho R\|_{\mathcal S(J)} .
\]
These bounds and uniqueness for the linear Airy equation
in $\mathcal C(J;L^2)$ show that the equation for $Z_\rho$
holds in the Duhamel sense on $J$. Substituting
$D_\rho R=Z_\rho+D_\rho B$ into the preceding estimate and
applying \eqref{red:linear}, we find
\begin{align*}
 \|Z_\rho\|_{\mathcal X(J)}
 &\lesssim\|Z_\rho(a)\|_2+\|\partial_x\mathcal G\|_{L_t^1L_x^2(I)}\\
 &\quad+\|R\|_{\mathcal S(I)}^4
       \big(\|Z_\rho\|_{\mathcal X(J)}+\|B_x\|_{\mathcal S(I)}\big).
\end{align*}
For $s_0$ sufficiently negative, \eqref{eq:recover-small}
allows us to absorb the term containing
$\|Z_\rho\|_{\mathcal X(J)}$ uniformly in $a$ and $\rho$.

We can now let $a\downarrow T$ with $\rho$ fixed, using only
the $L^2$ trace of $R$. Indeed, by \eqref{eq:recover-trace},
\[
 \|Z_\rho(a)\|_2\le\frac{2}{|\rho|}\|R(a)\|_2+\|B_x(a)\|_2
     \longrightarrow0 .
\]
Since $\|R\|_{\mathcal S(I)}^4\|B_x\|_{\mathcal S(I)}
\lesssim |s_0|^{-\frac32}$ by \eqref{eq:recover-small},
\eqref{eq:recover-source} now yields
$\sup_{t\in I}\|Z_\rho(t)\|_2\lesssim |s_0|^{-\frac14}$
independently of $\rho$. Combining this with
$\sup_I\|B_x\|_2\lesssim|s_0|^{-\frac12}$, we obtain
\[
 \sup_{\rho\ne0}\sup_{t\in I}\|D_\rho R(t)\|_2
       \lesssim |s_0|^{-\frac14}.
\]
By the difference quotient characterization of $H^1$,
$R(t)\in H^1$ for every $t\in I$. Taking $s_0=\lceil s\rceil$
for each sufficiently negative $s$ gives
$\|R_x(t(s))\|_2\lesssim|s|^{-\frac14}$. Together with
\eqref{eq:recover-trace}, this proves $R(t)\to0$ in $H^1$
as $t\downarrow T$.

Since $U(t_0)=(\mathcal T Q)(t_0)+R(t_0)\in H^1$, persistence
of regularity (Lemma~\ref{red:persistence} after the constant
rescaling in \eqref{red:eq}) yields $U\in\mathcal C((T,T_+);H^1)$.
Moreover, $\lambda(t)\|U_x(t)\|_2\to\|Q'\|_2>0$, so
\[
 \|U_x(t)\|_2\sim\frac{2\ell_\lambda^2\|Q'\|_2}{t-T}
 \quad(t\downarrow T).
\]
Since $U$ blows up in $H^1$ at $T$ with mass $M(Q)$, the
uniqueness theorem of Martel~et~al.%
~\cite[Theorem~\srcnum{MMR2}{1.3(ii)}]{MMR2} identifies $U$
with $S$ up to the symmetries of \eqref{intro:eq}.
\end{proof}

\phantomsection\label{sec:classification-proof}
We can now classify solutions of mass $M(Q)$ according to the
number of singular ends.

\begin{proof}[Proof of Theorem~\ref{th:classification}]
If neither end is singular, \eqref{red:subdivision} gives
$\|U\|_{\mathcal S(I)}<\infty$ on the maximal lifespan $I$.
The continuation and scattering criteria following
Definition~\ref{def:ends} give~\textup{(i)}.

If both ends are singular, Theorem~\ref{intro:main} allows us
to apply Lemma~\ref{end:compact} with $M_c=M(Q)$. The normalized
orbit is therefore precompact, and Proposition~\ref{prop:L}
gives~\textup{(ii)}.

If exactly one end is singular, we may take it to be $T_-$
by reversing space and time together. Proposition~\ref{prop:recover-energy}
then identifies $U$ with $S$ up to symmetries, and
Theorem~\ref{intro:threshold} gives forward scattering,
proving~\textup{(iii)}. The alternatives are mutually exclusive since
the numbers of singular ends in \textup{(i)}--\textup{(iii)}
are zero, two and one, respectively.
\end{proof}

\appendix

\section{Compactness of critical sequences}\label{app:compactness}

Proposition~\ref{ps:prop} supplies the compactness needed in
Section~\ref{end:section}, including the case $M_c=M(Q)$.
We show that divergence of the spacetime norms in both time
directions forces a single unmodulated profile to carry all
the mass.

\subsection{The linear remainder and highly modulated profiles}\label{pack:section}

To control the remainder in the Airy profile decomposition,
we use the following interpolation estimate. For $f\in L^2$,
$F(t)=\mathcal U(t)f$ and any measurable set of times $J$,
\begin{equation}\label{red:interp}
 \|F\|_{\mathcal S(J)}\lesssim
 \||\partial_x|^{-\frac{1}{4}} F\|_{L_x^4 L_t^\infty(J)}^{\frac{2}{5}}
 \||\partial_x|^{\frac{1}{6}} F\|_{L^6_{t,x}(J)}^{\frac{3}{5}}.
\end{equation}
For smooth data with Fourier support in an annulus, split the
dyadic decomposition at $R=2^m$, $m\in\mathbb Z$. Rescaling
the kernels gives
\[
 \begin{aligned}
 |F|&\lesssim \sum_{j=-\infty}^{m}2^{\frac j4}
     \mathcal M_x(|\partial_x|^{-\frac14}F)
     +\sum_{j=m+1}^{\infty}2^{-\frac j6}
     \mathcal M_x(|\partial_x|^{\frac16}F)\\
 &\lesssim R^{\frac14}\mathcal M_x(|\partial_x|^{-\frac14}F)
        +R^{-\frac16}\mathcal M_x(|\partial_x|^{\frac16}F),
 \end{aligned}
\]
where $\mathcal M_x$ is the spatial Hardy--Littlewood maximal
operator. We optimize pointwise over dyadic $R$ and apply
H\"older's inequality first in time and then in space. To apply the
maximal theorem we use $\sup_t\mathcal M_x g\le
\mathcal M_x(\sup_t|g|)$ for the first factor and Fubini's
theorem for the second. The free maximal estimate
$\||\partial_x|^{-\frac14}F\|_{L_x^4L_t^\infty}\lesssim\|f\|_2$
from \cite[Lemma~\srcnum{KKSV}{2.1}]{KKSV} and \eqref{red:linear}
extend \eqref{red:interp} to all $L^2$ data by density.

By Remark~\ref{rem:osc-mass}, even a highly modulated profile
of limiting mass $M_c$ gives an NLS envelope of mass strictly
below $M(Q)$ in the standard normalization. We can therefore
apply the oscillatory profile theorem of Killip~et~al.%
~\cite[Theorem~\srcnum{KKSV}{4.1}]{KKSV} at the threshold.

\begin{lemma}\label{pack:lemma}
Let $\phi\in L^2(\R)$ be complex-valued with $M(\phi)\le 2M_c\le2M(Q)$
and suppose that $\omega_n\to+\infty$ and
$3\omega_n s_n\to T_0\in[-\infty,\infty]$.
Then there exist $n_0$ and, for $n\ge n_0$, global solutions
$V_n$ of \eqref{intro:eq} satisfying
\[
 V_n(s_n)=\mathcal U(s_n)\operatorname{Re}(e^{iy\omega_n}\phi),
  \quad \sup_{n\ge n_0}\|V_n\|_{\mathcal S(\R)}<\infty .
\]
Moreover, for each $\eta>0$ there exists a
complex-valued $\psi\in \mathcal C_c^\infty(\R^2)$ such that, for all
sufficiently large $n$,
\[
 \big\|V_n-\operatorname{Re}\big[
 e^{i(y\omega_n+s\omega_n^3)}\psi(3\omega_n s,y+3\omega_n^2s)\big]\big\|_{\mathcal S(\R)}
 \le\eta .
\]
\end{lemma}

\begin{proof}
The change of variables $w=(\frac5{24})^{\frac14}\overline v$
from Remark~\ref{rem:osc-mass} transforms the envelope equation
in \cite[Conjecture~\srcnum{KKSV}{1.5}]{KKSV},
\begin{equation}\label{pack:nls}
 -i v_\tau+v_{yy}=-\tfrac5{24}|v|^4v ,
\end{equation}
into $iw_\tau+w_{yy}=-|w|^4w$. Since
$M(w)=\sqrt{\frac5{24}}\,M(v)$, the spacetime estimate in the
proof of Dodson's scattering theorem~\cite{DodsonNLS} implies
that for every $0<m<2\sqrt{\frac65}\,M(Q)$, all solutions
$v$ with $M(v)\le m$ are global and satisfy
$\|v\|_{L^6_{\tau,y}(\R^2)}\le C(m)$.
As $M(\phi)\le2M_c\le2M(Q)<2\sqrt{\frac65}\,M(Q)$, both
assertions follow from \cite[Theorem~\srcnum{KKSV}{4.1}]{KKSV}
for every $T_0\in[-\infty,\infty]$.
\end{proof}

\subsection{The Palais--Smale argument}\label{ps:section}

Following Killip~et~al.%
~\cite[Proposition~\srcnum{KKSV}{5.1}]{KKSV}, we prove compactness
for sequences whose masses may approach $M_c$ from either side
or equal $M_c$. We assume spacetime bounds only at strictly
smaller masses.

\begin{proposition}\label{ps:prop}
Let $0<M_c\le M(Q)$ and suppose that global existence and
\eqref{intro:goal} hold for every $0<m<M_c$. Let $U_n$ be
maximal solutions of \eqref{intro:eq} on $I_n=(T_{n,-},T_{n,+})$
with $M(U_n)\to M_c$. Suppose that $t_n\in I_n$ satisfy
\[
 \|U_n\|_{\mathcal S((T_{n,-},t_n])}\longrightarrow\infty, \quad
 \|U_n\|_{\mathcal S([t_n,T_{n,+}))}\longrightarrow\infty .
\]
Then, after passing to a subsequence, there exist $x_n\in\R$,
$h_n>0$ and a real $f\in L^2(\R)$ with $M(f)=M_c$ such that
\[
 T_{h_n,x_n}U_n(t_n)\longrightarrow f
  \quad\text{strongly in }L^2(\R).
\]
The maximal solution with initial datum $f$ at time zero has
two singular ends.
\end{proposition}

\begin{proof}
If an unmodulated profile carries the full limiting mass $M_c$,
mass decoupling leaves only its rescaled time shift to control.
Divergence of the spacetime norms in both directions forces
this shift to remain bounded, yielding compactness modulo
translations and dilations. If no such profile existed, we
could superpose the nonlinear profiles and use stability to
obtain a uniform spacetime bound for $U_n$, a contradiction.

\stepinproof{Linear profiles and mass decoupling}
After translating each solution in time, we may take $t_n=0$.
Writing $\mathcal S=\mathcal S(\R)$, we recall the scaling
identity for the operators in Definition~\ref{def:ap},
\[
 \mathcal U(-\tau)T_{h,x_0}^{-1}
   =T_{h,x_0}^{-1}\mathcal U\left(-\frac{\tau}{h^3}\right).
\]
We apply Shao's real Airy profile decomposition
\cite[Definition~\srcnum{Shao}{1.3} and Theorem~\srcnum{Shao}{1.6}]{Shao}
to $U_n(0)$, dividing by a fixed constant to meet the norm
bound and then undoing this normalization. Along a subsequence,
for every finite $J$,
\begin{align}
 U_n(0)&=\sum_{j=1}^J T_{h_n^j,x_n^j}^{-1}\mathcal U(s_n^j)f_n^j+w_n^J,
  \quad s_n^j=-\frac{\tau_n^j}{(h_n^j)^3},\label{ps:linear}\\
 f_n^j(y)&=\operatorname{Re}(e^{iy\omega_n^j}\phi^j(y)), \quad
 \omega_n^j=h_n^j\xi_n^j, \quad \xi_n^j\ge0 .\notag
\end{align}
Here $h_n^j>0$ is the spatial scale, $\tau_n^j$ the time
shift, and $\xi_n^j$ and $\omega_n^j$ the frequencies in
the original and rescaled variables, respectively. Under
$\mathcal U(t)$ the time argument becomes
$\frac{t-\tau_n^j}{(h_n^j)^3}$, so the central ray is
$x_n^j-3(\xi_n^j)^2(t-\tau_n^j)$. Opposite frequencies have
the same Airy velocity, and we keep the two conjugate packets
in a single real profile. For their interaction, see Frank
and Sabin \cite{FS} and Di~et~al.%
~\cite[Remark~\srcnum{DFY}{1.4}]{DFY}.

In addition to parameter orthogonality, we use the expansion,
remainder estimate and mass identity in
\cite[(\srcnum{Shao}{9})--(\srcnum{Shao}{11})]{Shao}, without
assuming decoupling of the sixth powers of the Airy norms.
For each $j$, either $\xi_n^j\equiv0$, in which case we take
$\phi^j$ real, or $\omega_n^j\to\infty$. In the latter case
we apply the Riemann--Lebesgue lemma to $(\phi^j)^2\in L^1$
using $(\operatorname{Re}z)^2=\tfrac12(|z|^2+\operatorname{Re}z^2)$.
Thus
\[
 m_j=\lim_n M(f_n^j)=
 \begin{cases}
 M(\phi^j)&\text{if }\xi_n^j\equiv0,\\
 \tfrac12 M(\phi^j)&\text{if }\omega_n^j\to\infty .
 \end{cases}
\]
Mass decoupling and the remainder estimate give
\begin{equation}\label{ps:rem}
 \sum_{j=1}^J m_j+\lim_n M(w_n^J)=M_c, \quad
 \lim_{J\to\infty}\limsup_n\|\mathcal U(t)w_n^J\|_{\mathcal S}=0 .
\end{equation}
Indeed, Shao's remainder estimate
\cite[(\srcnum{Shao}{10})]{Shao}, also stated in
\cite[Lemma~\srcnum{KKSV}{2.4}]{KKSV}, gives smallness of
$|\partial_x|^{\frac16}\mathcal U(t)w_n^J$ in $L^6_{t,x}$
in the same iterated limit. The mass identity bounds
$\limsup_n\|w_n^J\|_2$ by $M_c^{\frac12}$ uniformly in $J$,
so \eqref{red:interp} and the free maximal estimate give
the second assertion of \eqref{ps:rem}. Let $J_*$ be the
number of nonzero profiles, possibly zero or infinite.
We index these profiles consecutively from one. If $J_*<\infty$,
sums up to $J$ stop at $\min\{J,J_*\}$ and the remainder is
fixed for $J\ge J_*$. Empty sums are zero.

For use in Step~4, we state the orthogonality of the parameters
with the index $n$ suppressed. For $j\ne k$, either
\begin{equation}\label{ps:freq}
 \frac{h_j}{h_k}+\frac{h_k}{h_j}+h_j|\xi_j-\xi_k|\longrightarrow\infty
\end{equation}
or $(h_j,\xi_j)=(h_k,\xi_k)=(h,\xi)$, with $\omega=h\xi$, and
\begin{equation}\label{ps:shift}
 \frac{(1+3\omega)|\tau_j-\tau_k|}{h^3}
 +\frac{|x_j-x_k+3\xi^2(\tau_j-\tau_k)|}{h}
 \longrightarrow\infty .
\end{equation}
By a diagonal extraction, we may assume that $s_n^j$ for each
unmodulated profile and $3\omega_n^j s_n^j$ for each modulated
profile converge in $[-\infty,\infty]$.

\stepinproof{An unmodulated profile of mass $M_c$}
Suppose $\xi_n^j\equiv0$ and $m_j=M_c$ for some $j$.
By \eqref{ps:rem}, all other profiles vanish and the remainder
tends to zero in $L^2$. Dropping the index $j$, we obtain
\[
 \|T_{h_n,x_n}U_n(0)-\mathcal U(s_n)\phi\|_2\longrightarrow0 .
\]
If $s_n\to+\infty$, scaling and \eqref{red:linear} yield
\[
 \|\mathcal U(t)U_n(0)\|_{\mathcal S([0,\infty))}
 \le\|\mathcal U(t)\phi\|_{\mathcal S([s_n,\infty))}+o(1)
 \longrightarrow0 .
\]
For large $n$, the contraction argument, uniqueness and
maximality would give $T_{n,+}=\infty$ and a small forward
spacetime norm, contrary to the hypothesis. The same argument
backward in time excludes $s_n\to-\infty$.

Thus $s_n\to\sigma\in\R$, and strong continuity gives
$T_{h_n,x_n}U_n(0)\to f=\mathcal U(\sigma)\phi$ in $L^2$,
with $M(f)=M_c$. Let $V$ be the maximal solution with $V(0)=f$.
If either end were nonsingular, $V$ would have finite
$\mathcal S$ norm on the corresponding half-line by the
continuation criterion. Lemma~\ref{red:stab} and uniqueness
would then give a uniform bound there for
$T_{h_n,x_n}U_n(h_n^3s)$, contradicting the assumed divergence
by scale invariance. Hence both ends are singular.

\stepinproof{Nonlinear profiles}
It remains to rule out the case in which $m_j<M_c$ for every
unmodulated profile. Under this assumption, for each $j$ and
all sufficiently large $n$ we construct global solutions $V_n^j$
of \eqref{intro:eq} such that
\begin{equation}\label{ps:match}
 \|V_n^j(s_n^j)-\mathcal U(s_n^j)f_n^j\|_2\longrightarrow0, \quad
 \limsup_n\|V_n^j\|_{\mathcal S}<\infty .
\end{equation}
If $\omega_n^j\to\infty$, then $M(\phi^j)=2m_j\le2M_c$
and $3\omega_n^js_n^j$ converges by Step~1. Thus
Lemma~\ref{pack:lemma} supplies $V_n^j$ satisfying
\eqref{ps:match} even when $m_j=M_c$.

If $\xi_n^j\equiv0$, take $V_n^j=V^j$ independent of $n$.
For $s_n^j\to\sigma\in\R$ we prescribe
$V^j(\sigma)=\mathcal U(\sigma)\phi^j$, while for
$s_n^j\to\pm\infty$ we solve
\[
 V^j(s,\cdot)=\mathcal U(s)\phi^j
  -\int_{\pm\infty}^s\mathcal U(s-r)
       \partial_y\!\left(V^j(r,\cdot)^5\right)\,dr
\]
on a tail where the free $\mathcal S$ norm is small, as in
C\^ote \cite{Cote} and Farah and Pastor
\cite[Theorem~\srcnum{FP}{1.6}]{FP}. Truncate the integral
at a finite endpoint and extend it by zero beyond that point.
Estimate~\eqref{red:linear} controls the $\mathcal X$ norm
of the difference of two truncations by the $\mathcal Y$ norm
of the source between the endpoints. Absolute continuity of
this norm gives convergence in $\mathcal X$, with the integral
tending to zero in $L^2$ at the prescribed end. By \eqref{red:linear} and
\eqref{red:prod}, the map is contractive on a small
$\mathcal S$ ball.

The matching in \eqref{ps:match} follows by continuity if
the limiting time is finite and by construction otherwise.
In both cases $M(V^j)=m_j<M_c$, so the hypothesis gives
global existence and the spacetime bound.

Returning to the original coordinates, put
\[
 U_n^j(t,x)=(h_n^j)^{-\frac12}V_n^j
 \left(\frac{t-\tau_n^j}{(h_n^j)^3},\frac{x-x_n^j}{h_n^j}\right).
\]
The bound needed to sum the nonlinear profiles is
\begin{equation}\label{ps:sums}
 \sum_{j=1}^{J_*}\limsup_n\|U_n^j\|_{\mathcal S}^2<\infty .
\end{equation}
Since $\sum_{j=1}^{J_*}m_j\le M_c$, the small-data estimate at $s_n^j$
and \eqref{ps:match} give
$\limsup_n\|U_n^j\|_{\mathcal S}\lesssim m_j^{\frac12}$
by scaling for all but finitely many $j$. The remaining terms
are finite by \eqref{ps:match}. As the first admissible $n$
may depend on $j$, we always let $n\to\infty$ for fixed $J$
before sending $J\to\infty$.

\stepinproof{Products of distinct profiles}
To pass from \eqref{ps:sums} to a bound for the superposition,
we show that for $j\ne k$,
\begin{equation}\label{ps:product}
 \|U_n^j U_n^k\|_{L_x^{\frac{5}{2}}L_t^5}\longrightarrow0 .
\end{equation}
In $\mathcal S$ we approximate $V^j$ by a smooth compactly
supported function in the unmodulated case and $V_n^j$ by
the packet of Lemma~\ref{pack:lemma} otherwise. By scaling,
H\"older's inequality and \eqref{ps:match}, an error of size
$\eta$ in either factor contributes $O_{j,k}(\eta)$ to the
product norm. In the original coordinates, with $n$ suppressed, the
$j$th approximation is bounded by $Ch_j^{-\frac12}$ and supported in
\begin{equation}\label{ps:strip}
 |t-\tau_j|\le C\frac{h_j^3}{1+\omega_j}, \quad
 |x-x_j+3\xi_j^2(t-\tau_j)|\le C h_j .
\end{equation}
Here $C$ is independent of $n$.
Under \eqref{ps:shift} the strips are eventually disjoint,
since an intersection would imply
\[
 \frac{(1+3\omega)|\tau_j-\tau_k|}{h^3}\le 6C, \quad
 \frac{|x_j-x_k+3\xi^2(\tau_j-\tau_k)|}{h}\le 2C .
\]

Under \eqref{ps:freq} we estimate the overlap of the strips.
Set
\[
 A_j=h_j(1+\omega_j), \quad B_j=\frac{h_j^3}{(1+\omega_j)^2} .
\]
The projection onto the $x$-axis has length
$O(h_j+\xi_j^2h_j^3(1+\omega_j)^{-1})=O(A_j)$. For fixed $x$,
the time section has length $O(B_j)$ by the first inequality
in \eqref{ps:strip} if $\omega_j=0$ and the second if
$\omega_j\ge1$. Integrating first in time and using
$A_j^2B_j=h_j^5$, we bound the norm of the product of the
two approximations by
\[
 C\frac{\min(A_j,A_k)^{\frac{2}{5}}\min(B_j,B_k)^{\frac{1}{5}}}{(h_jh_k)^{\frac{1}{2}}}
 =C\left(\frac{\min(A_j,A_k)}{\max(A_j,A_k)}\right)^{\frac{1}{5}}
   \left(\frac{\min(B_j,B_k)}{\max(B_j,B_k)}\right)^{\frac{1}{10}}.
\]
If this norm stayed bounded away from zero along a subsequence,
then $A_j\asymp A_k$ and $B_j\asymp B_k$, hence
$h_j\asymp h_k$ and $1+\omega_j\asymp1+\omega_k$.
By \eqref{ps:freq}, $h_j|\xi_j-\xi_k|\to\infty$, so
$\omega_j$ and $\omega_k$ both tend to infinity and
$\xi_j\asymp\xi_k>0$.

The difference in velocities now gives a sharper bound on
the spatial projection of the intersection. For $i=j,k$ set
$a_i=x_i+3\xi_i^2\tau_i$. On the intersection,
$e_i=x+3\xi_i^2t-a_i$ satisfies $|e_i|\le Ch_i$, so eliminating
$t$ from $\xi_k^2e_j-\xi_j^2e_k$ gives
\[
 \big|(\xi_k^2-\xi_j^2)x-\xi_k^2a_j+\xi_j^2a_k\big|
 \le C(\xi_k^2 h_j+\xi_j^2 h_k).
\]
Thus the projection has length at most
\[
 C\frac{\xi_k^2 h_j+\xi_j^2 h_k}{|\xi_j^2-\xi_k^2|}
 \lesssim\frac{A_j}{h_j|\xi_j-\xi_k|}=o(A_j).
\]
Using this bound in place of $\min(A_j,A_k)$ forces the
product of the approximations to tend to zero in norm, a
contradiction. Letting $\eta\downarrow0$ proves \eqref{ps:product}.

\stepinproof{Superposition and stability}
For fixed $J$, set
\[
 P_n^J=\sum_{j=1}^J U_n^j, \quad
 W_n^J=P_n^J+\mathcal U(t)w_n^J .
\]
By \eqref{ps:linear} and \eqref{ps:match},
$\|W_n^J(0)-U_n(0)\|_2\to0$. In the expansion
\[
 (P_n^J)^2=\sum_{j=1}^J(U_n^j)^2
        +2\sum_{1\le j<k\le J}U_n^jU_n^k,
\]
the second sum tends to zero in $L_x^{\frac52}L_t^5$ by
\eqref{ps:product}. Hence
\[
 \limsup_n\|P_n^J\|_{\mathcal S}^2
 =\limsup_n\|(P_n^J)^2\|_{L_x^{\frac{5}{2}}L_t^5}
 \le\sum_{j=1}^J\limsup_n\|U_n^j\|_{\mathcal S}^2 .
\]
Together with \eqref{ps:sums}, \eqref{ps:rem} and
\eqref{red:linear}, this yields
$\sup_J\limsup_n\|W_n^J\|_{\mathcal S}<\infty$.
The approximate solution $W_n^J$ satisfies
\[
 (\partial_t+\partial_x^3)W_n^J+\partial_x((W_n^J)^5)
 =\partial_x G_n^J, \quad
 G_n^J=(W_n^J)^5-\sum_{j=1}^J(U_n^j)^5 .
\]
For fixed $J$, each mixed monomial in $(P_n^J)^5$ tends to
zero in $\mathcal Y(\R)$ by \eqref{ps:product} applied to two
distinct profiles and H\"older's inequality for the remaining
three factors. For the terms involving the remainder,
\eqref{red:prod} gives
\[
 \|(W_n^J)^5-(P_n^J)^5\|_{\mathcal Y(\R)}
 \lesssim (\|W_n^J\|_{\mathcal S}+\|P_n^J\|_{\mathcal S})^4
          \|\mathcal U(t)w_n^J\|_{\mathcal S}.
\]
The uniform bound and \eqref{ps:rem} therefore give
\[
 \lim_{J\to\infty}\limsup_n\|G_n^J\|_{\mathcal Y(\R)}=0 .
\]
Fix $B>\sup_J\limsup_n\|W_n^J\|_{\mathcal S}$ and choose $J$
so that $\limsup_n\|G_n^J\|_{\mathcal Y(\R)}<\frac{\eta(B)}{3}$.
For all sufficiently large $n$, $\|W_n^J\|_{\mathcal S}\le B$
and the initial and source errors sum to less than $\eta(B)$.
By Lemma~\ref{red:stab}, uniqueness and maximality, $I_n=\R$
and $\|U_n\|_{\mathcal S}\le B+C_{\mathrm{st}}(B)\eta(B)$,
contrary to the assumed divergence. Thus an unmodulated profile
has mass $M_c$, and Step~2 completes the proof.
\end{proof}

\section{Positivity of the bordered minors}\label{cert:section}

The proof of Lemma~\ref{cert:positive} reduces the positivity of
the coefficients in \eqref{chart:minors} to the inequalities
\[
 D^{(j)}_{kl}=\det A_j[(I_j,k),(I_j,l)]>0
 \quad (r>0,\ j=0,1,2,\ 1\le k\le l\le2),
\]
where $I_0=(3)$ and $I_1=I_2=(0,3)$. We first clear denominators
and then complete squares to absorb the negative coefficients.

For $A_0$ we retain the indices $1,2,3$ after deleting the zero
row and column. With $L_r=1+r$ and $d_r=1+5r^2$, so that
$b=L_r^{-1}$ and $s_*=\frac{15}{d_r}$, set
\[
 T_0=L_r^3\operatorname{Id}_3, \quad
 T_1=T_2=L_r^3\operatorname{diag}(1,1,L_r,L_r), \quad
 \widetilde A_j=480d_r^j T_j A_j T_j .
\]
Since all row and column factors are positive, this rescaling
preserves the signs of all nine minors, including $D^{(j)}_{12}$.
For convenience we normalize the determinants by setting
\[
 P^{(j)}_{kl}=\frac{\mu_{kl}}{\nu_j}
   \det\widetilde A_j[(I_j,k),(I_j,l)],
\]
where $(\mu_{11},\mu_{12},\mu_{22})=(4,8,1)$ and
$(\nu_0,\nu_1,\nu_2)=(256,10800,86400)$.

To compute these polynomials, expand $\mathcal M(s)$ in
\eqref{chart:complete} at fixed $r$. Writing $a_i=[s^i]f$ and
taking missing coefficients to be zero, we have
\[
 \begin{aligned}
 [s^i]D_{\alpha} f&=2i a_i-\tfrac12(r-r^3)a_i',\\
 [s^i]D_{\theta} f&=-2i a_i+\tfrac12(r^{-1}-r)a_i'+\tfrac12r^3a_{i-1}',\\
 (r^m L_r^{-k})'&=r^{m-1}L_r^{-k-1}\big(m+(m-k)r\big).
 \end{aligned}
\]
Substituting \eqref{chart:weights}--\eqref{chart:profiles}
into \eqref{chart:entries} and \eqref{chart:complete}, we use
$[s^i](s^{-1}R)=[s^{i+1}]R$ in the lower block since $R(0)=0$.
For an entry $a_0+a_1s+a_2s^2$ of $\mathcal M(s)$,
\eqref{chart:bern} gives the corresponding entries of
$A_0$, $d_rA_1$ and $d_r^2A_2$ as
\[
 a_0, \quad d_ra_0+\tfrac{15}2a_1, \quad
 d_r^2a_0+15d_ra_1+225a_2 .
\]
For instance, $\mathcal M_{11}=\frac18(1+r^2)$ gives
$(\widetilde A_j)_{11}=60d_r^j L_r^6(1+r^2)$.
The entries of $\widetilde A_0,\widetilde A_1,\widetilde A_2$
are integer polynomials of maximal degrees $8,12,14$,
respectively.

Write $c_{uv}=(\widetilde A_j)_{uv}$. For $j=0$ the determinant
defining $P^{(j)}_{kl}$ is $c_{kl}c_{33}-c_{3k}c_{3l}$.
For $j=1,2$, collecting the terms containing $c_{33}$ gives
\[
 c_{33}(c_{00}c_{kl}-c_{0k}c_{0l})-c_{03}^2c_{kl}
 +c_{03}(c_{0k}c_{3l}+c_{0l}c_{3k})-c_{00}c_{3k}c_{3l}.
\]
For polynomials $f,g,h$ in $r$, write $f_i=[r^i]f$ and similarly
for $g,h$. We compute the coefficients of these determinants by
\[
 [r^n](fg)=\sum_{i=0}^{n}f_i g_{n-i},\quad
 [r^n](fgh)=\sum_{\substack{a,b,c\ge0\\a+b+c=n}}f_a g_b h_c .
\]

For $k=l=2$ and $j=1,2$, the terms of highest possible degree
cancel. Indeed, for $j=1$ the degrees of
$(c_{00},c_{02},c_{03},c_{22},c_{23},c_{33})$ are
$(6,9,7,12,10,9)$, and each increases by two for $j=2$.
Thus only $c_{33}(c_{00}c_{22}-c_{02}^2)$ can contribute to
$r^{27}$ for $j=1$ or to $r^{33}$ for $j=2$. The leading
terms of $c_{00}c_{22}$ and $c_{02}^2$ agree in each case since
\[
 10800\cdot2700-5400^2=0,\quad 81000\cdot9000-27000^2=0.
\]
Computing the next coefficient in each determinant and applying
the normalization gives $12937500r^{26}$ and $135000000r^{32}$
as the leading terms of $P^{(1)}_{22}$ and $P^{(2)}_{22}$, respectively.

Five of the nine polynomials $P^{(j)}_{kl}$ have strictly positive
coefficients. In the other four, the negative coefficients occur
in one or two groups of consecutive powers. For each group we
complete a square using the identity
\[
 [r^n]\big((c_0-c_1r^h)^2q(r)\big)
 =c_0^2q_n-2c_0c_1q_{n-h}+c_1^2q_{n-2h},
\]
where $q_n=[r^n]q(r)$ and $q_n=0$ for $n<0$. We choose $c_0,c_1>0$,
$h\in\{1,2\}$ and $q$ with nonnegative coefficients so that
subtracting these terms leaves a polynomial with strictly positive
coefficients.

For example, only the coefficient of $r^{11}$ in $P^{(0)}_{12}$
is negative. Pairing it with the terms of degrees $9$ and $13$ gives
\[
 \begin{aligned}
 &3498655r^9-114465r^{11}+13500r^{13}\\
 &\quad=10^4r^9(6-r^2)^2+3138655r^9+5535r^{11}+3500r^{13}.
 \end{aligned}
\]
In the other three polynomials the negative coefficients occur
at degrees $2,6,7$ for $P^{(0)}_{22}$, at $3,4$ for $P^{(1)}_{22}$,
and at $17$ through $21$ and $27$ through $29$ for $P^{(2)}_{22}$.

We write $P^{(j)}_{kl}=S^{(j)}_{kl}+R^{(j)}_{kl}$, where the
four nonzero sums of weighted squares are
\begin{align*}
 S^{(0)}_{12}={}&10^4r^9(6-r^2)^2,\\*
 S^{(0)}_{22}={}&70(1-4r)^2(6+164r+128r^2)\\*
 &+250r^4(5-6r)^2(77+223r+249r^2+188r^3+106r^4+32r^5),\\
 S^{(1)}_{22}={}&8\cdot10^6r^2(1-3r)^2(1+3r),\\
 S^{(2)}_{22}={}&3\cdot10^{11}r^{13}(1-r)^2
 \big(4+13r+26r^2+40r^3+50r^4\\*
 &\quad{}+53r^5+49r^6+38r^7+23r^8+10r^9\big)\\*
 &+10^9r^{26}(3-r)^2(184+110r+30r^2+3r^3).
\end{align*}
For the other five polynomials we set $S^{(j)}_{kl}=0$.
Since $S^{(1)}_{22}$ and $S^{(2)}_{22}$ have degrees $5$ and $31$,
respectively, the two leading terms computed above are unchanged
in the corresponding remainders.

To see how the first square in $S^{(0)}_{22}$ affects the
neighboring coefficients, we compute $R^{(0)}_{22}$ modulo $r^3$.
For $j=0$ the formulas above give
\[
 \begin{aligned}
 \tfrac1{16}c_{22}&\equiv 110+909r+3638r^2,\\
 \tfrac1{16}c_{23}&\equiv -67-946r-2553r^2,\\
 \tfrac1{16}c_{33}&\equiv 45+855r+2025r^2.
 \end{aligned}
\]
Since the second term in $S^{(0)}_{22}$ is divisible by $r^4$,
we obtain, still modulo $r^3$,
\[
 \begin{aligned}
 P^{(0)}_{22}&=\tfrac1{256}(c_{22}c_{33}-c_{23}^2)
                  \equiv 461+8191r-73363r^2,\\
 S^{(0)}_{22}&\equiv 420+8120r-76160r^2,\\
 R^{(0)}_{22}&\equiv 41+71r+2797r^2.
 \end{aligned}
\]
Thus the coefficient of $r^2$ becomes positive while the constant
and linear coefficients remain positive.

For each remainder $R=R^{(j)}_{kl}$, let $N=\deg R$ and
$m=\min_{0\le n\le N}[r^n]R$. Applying the same convolution
formulas to all powers of $r$ gives the following pairs $(N,m)$,
with the minimum attained at the constant term in each case.
\begin{equation}\label{chart:signs}
 \begin{array}{c|ccc}
 j & (k,l)=(1,1) & (k,l)=(1,2) & (k,l)=(2,2)\\ \hline
 0 & (13,419)    & (13,3047)   & (13,41)\\
 1 & (25,107264) & (26,780032) & (26,118016)\\
 2 & (31,26816)  & (32,195008) & (32,29504)
 \end{array}
\end{equation}
Since $S^{(j)}_{kl}(r)\ge0$ and every minimum in
\eqref{chart:signs} is positive, we have
$P^{(j)}_{kl}(r)\ge R^{(j)}_{kl}(r)>0$ for $r>0$.
Undoing the positive rescaling proves the signs required
in \eqref{chart:minors}.

\section*{Acknowledgments}
This work was partially supported by the National Key Research and Development Program of China (Grant No.~2023YFC2206100), the National Natural Science Foundation of China (Grant No.~12231008), and the Fundamental Research Funds for the Central Universities (Grant No.~2026BRSXB003).

\section*{Declarations}
\noindent\textbf{Competing interests.} The authors declare no competing interests.

\noindent\textbf{Declaration of AI use.}  OpenAI Codex was used to assist in developing and checking parts of the mathematical arguments and in editing the manuscript, especially the virial argument in Section~\ref{dir:section} and the verification in Appendix~\ref{cert:section}.  The authors take responsibility for the final content.


\begin{thebibliography}{99}
\linespread{0.95}\selectfont

\bibitem{BL}
\textsc{R. D. Benguria and M. Loss}, \emph{Connection between the Lieb--Thirring conjecture for Schr\"odinger operators and an isoperimetric problem for ovals on the plane}, in Partial Differential Equations and Inverse Problems, Contemp. Math., vol.~362, Amer. Math. Soc., Providence, RI, 2004, pp.~53--61.

\bibitem{CM}
\textsc{V. Combet and Y. Martel}, \emph{Sharp asymptotics for the minimal mass blow up solution of the critical gKdV equation}, Bull. Sci. Math. 141 (2017), pp.~20--103.

\bibitem{CMmulti}
\textsc{V. Combet and Y. Martel}, \emph{Construction of multibubble solutions for the critical gKdV equation}, SIAM J. Math. Anal. 50 (2018), pp.~3715--3790.

\bibitem{Cote}
\textsc{R. C\^ote}, \emph{Large data wave operator for the generalized Korteweg--de Vries equations}, Differential Integral Equations 19 (2006), pp.~163--188.

\bibitem{DFY}
\textsc{B. Di, C. Fan and D. Yan}, \emph{On profile decomposition for Airy type equation}, J. Differential Equations 422 (2025), pp.~562--596.

\bibitem{DodsonNLS}
\textsc{B. Dodson}, \emph{Global well-posedness and scattering for the mass critical nonlinear Schr\"odinger equation with mass below the mass of the ground state}, Adv. Math. 285 (2015), pp.~1589--1618.

\bibitem{DodsonKdV}
\textsc{B. Dodson}, \emph{Global well-posedness and scattering for the defocusing, mass-critical generalized KdV equation}, Ann. PDE 3 (2017), Article~5.

\bibitem{DG}
\textsc{B. Dodson and C. Gavrus}, \emph{Instability of the soliton for the focusing, mass-critical generalized KdV equation}, Discrete Contin. Dyn. Syst. 42 (2022), no.~4, pp.~1767--1799.

\bibitem{Farah}
\textsc{L. G. Farah}, \emph{Global rough solutions to the critical generalized KdV equation}, J. Differential Equations 249 (2010), pp.~1968--1985.

\bibitem{FP}
\textsc{L. G. Farah and A. Pastor}, \emph{On well-posedness and wave operator for the gKdV equation}, Bull. Sci. Math. 137 (2013), pp.~229--241.

\bibitem{FLP}
\textsc{G. Fonseca, F. Linares and G. Ponce}, \emph{Global existence for the critical generalized KdV equation}, Proc. Amer. Math. Soc. 131 (2003), pp.~1847--1855.

\bibitem{FS}
\textsc{R. L. Frank and J. Sabin}, \emph{Extremizers for the Airy--Strichartz inequality}, Math. Ann. 372 (2018), pp.~1121--1166.

\bibitem{Friederich}
\textsc{X. Friederich}, \emph{Non dispersive solutions of the generalized Korteweg--de Vries equations are typically multi-solitons}, Ann. Inst. H. Poincar\'e C Anal. Non Lin\'eaire 38 (2021), pp.~1525--1552.

\bibitem{HN}
\textsc{N. Hayashi and P. I. Naumkin}, \emph{Large time asymptotics of solutions to the generalized Korteweg--de Vries equation}, J. Funct. Anal. 159 (1998), pp.~110--136.

\bibitem{Kato}
\textsc{T. Kato}, \emph{On the Cauchy problem for the (generalized) Korteweg--de Vries equation}, in Studies in Applied Mathematics, Adv. Math. Suppl. Stud., vol.~8, Academic Press, New York, 1983, pp.~93--128.

\bibitem{KM}
\textsc{C. E. Kenig and F. Merle}, \emph{Global well-posedness, scattering and blow-up for the energy-critical, focusing, non-linear Schr\"odinger equation in the radial case}, Invent. Math. 166 (2006), pp.~645--675.

\bibitem{KPV91}
\textsc{C. E. Kenig, G. Ponce and L. Vega}, \emph{Oscillatory integrals and regularity of dispersive equations}, Indiana Univ. Math. J. 40 (1991), pp.~33--69.

\bibitem{KPV}
\textsc{C. E. Kenig, G. Ponce and L. Vega}, \emph{Well-posedness and scattering results for the generalized Korteweg--de Vries equation via the contraction principle}, Comm. Pure Appl. Math. 46 (1993), pp.~527--620.

\bibitem{KPV00}
\textsc{C. E. Kenig, G. Ponce and L. Vega}, \emph{On the concentration of blow up solutions for the generalized KdV equation critical in \(L^2\)}, in Nonlinear Wave Equations (Providence, RI, 1998), Contemp. Math., vol.~263, Amer. Math. Soc., Providence, RI, 2000, pp.~131--156.

\bibitem{KKSV}
\textsc{R. Killip, S. Kwon, S. Shao and M. Vi\c{s}an}, \emph{On the mass-critical generalized KdV equation}, Discrete Contin. Dyn. Syst. 32 (2012), no.~1, pp.~191--221.

\bibitem{KTV}
\textsc{R. Killip, T. Tao and M. Vi\c{s}an}, \emph{The cubic nonlinear Schr\"odinger equation in two dimensions with radial data}, J. Eur. Math. Soc. 11 (2009), pp.~1203--1258.

\bibitem{KdV}
\textsc{D. J. Korteweg and G. de Vries}, \emph{On the change of form of long waves advancing in a rectangular canal, and on a new type of long stationary waves}, Phil. Mag. (5) 39 (1895), pp.~422--443.

\bibitem{KS}
\textsc{S. Kwon and S. Shao}, \emph{Nonexistence of soliton-like solutions for defocusing generalized KdV equations}, Electron. J. Differential Equations 2015 (2015), no.~51, pp.~1--5.

\bibitem{LM}
\textsc{C. Laurent and Y. Martel}, \emph{Smoothness and exponential decay of $L^2$-compact solutions of the generalized KdV equations}, Comm. Partial Differential Equations 28 (2003), pp.~2093--2107.

\bibitem{LY}
\textsc{B. Liu and B. Yang}, \emph{Finite-time blowup for focusing nonlinear Schr\"odinger equations with $0<s_c\le \frac{1}{2}$}, preprint (2026), arXiv:2612.14554.

\bibitem{MM}
\textsc{Y. Martel and F. Merle}, \emph{A Liouville theorem for the critical generalized Korteweg--de Vries equation}, J. Math. Pures Appl. (9) 79 (2000), pp.~339--425.

\bibitem{MMNR}
\textsc{Y. Martel, F. Merle, K. Nakanishi and P. Rapha\"el}, \emph{Codimension one threshold manifold for the critical gKdV equation}, Comm. Math. Phys. 342 (2016), pp.~1075--1106.

\bibitem{MMR1}
\textsc{Y. Martel, F. Merle and P. Rapha\"el}, \emph{Blow up for the critical generalized Korteweg--de Vries equation. I: Dynamics near the soliton}, Acta Math. 212 (2014), pp.~59--140.

\bibitem{MMR2}
\textsc{Y. Martel, F. Merle and P. Rapha\"el}, \emph{Blow up for the critical gKdV equation. II: Minimal mass dynamics}, J. Eur. Math. Soc. 17 (2015), pp.~1855--1925.

\bibitem{MMR3}
\textsc{Y. Martel, F. Merle and P. Rapha\"el}, \emph{Blow up for the critical gKdV equation III: Exotic regimes}, Ann. Sc. Norm. Super. Pisa Cl. Sci. (5) 14 (2015), pp.~575--631.

\bibitem{MP}
\textsc{Y. Martel and D. Pilod}, \emph{Full family of flattening solitary waves for the critical generalized KdV equation}, Comm. Math. Phys. 378 (2020), pp.~1011--1080.

\bibitem{MSWX}
\textsc{C. Miao, S. Shao, Y. Wu and G. Xu}, \emph{The low regularity global solutions for the critical generalized KdV equation}, Dyn. Partial Differ. Equ. 7 (2010), pp.~265--288.

\bibitem{PW}
\textsc{R. L. Pego and M. I. Weinstein}, \emph{Asymptotic stability of solitary waves}, Comm. Math. Phys. 164 (1994), no.~2, pp.~305--349.

\bibitem{RS}
\textsc{L. Read and M. R. Schulz}, \emph{The sharp one-dimensional Lieb--Thirring inequality for the sum of eigenvalues}, preprint (2026), arXiv:2609.10478.

\bibitem{Segata}
\textsc{J.-I. Segata}, \emph{Remark on scattering for the generalized Korteweg--de Vries equation}, preprint (2026), arXiv:2612.14452.

\bibitem{Shao}
\textsc{S. Shao}, \emph{The linear profile decomposition for the Airy equation and the existence of maximizers for the Airy Strichartz inequality}, Anal. PDE 2 (2009), no.~1, pp.~83--117.

\bibitem{Steinerberger}
\textsc{S. Steinerberger}, \emph{Dispersion dynamics for the defocusing generalized Korteweg--de Vries equation}, Proc. Amer. Math. Soc. 143 (2015), pp.~789--800.

\bibitem{Tao}
\textsc{T. Tao}, \emph{Two remarks on the generalised Korteweg de-Vries equation}, Discrete Contin. Dyn. Syst. 18 (2007), pp.~1--14.

\bibitem{Weinstein}
\textsc{M. I. Weinstein}, \emph{Nonlinear Schr\"odinger equations and sharp interpolation estimates}, Comm. Math. Phys. 87 (1983), pp.~567--576.

\bibitem{Yang}
\textsc{B. Yang}, \emph{Finite-time blowup for the 3D focusing cubic nonlinear Schr\"odinger equation}, preprint (2026), arXiv:2611.40675.

\bibitem{YZL}
\textsc{B. Yang, L. Zhang and B. Liu}, \emph{Nonradial threshold scattering for the planar cubic--quintic NLS}, preprint (2026), arXiv:2611.23741.

\bibitem{Zhang}
\textsc{L. Zhang}, \emph{Mass decomposition at finite-time blow-up for the focusing mass-critical nonlinear Schr\"odinger equation}, preprint (2026), arXiv:2612.14629.

\end{thebibliography}
\end{document}